\documentclass[msom,sglanonrev]{informs4}

\usepackage{mathtools}          

\usepackage{microtype}          

\usepackage{booktabs}           
\usepackage{multirow}           

\usepackage{caption}
\usepackage{subcaption}         

\usepackage{algorithm}
\usepackage{algpseudocode}      

\usepackage{enumitem}           

\newcommand{\E}{\mathbb{E}}     
\newcommand{\Var}{\mathrm{Var}} 
\newcommand{\pr}{\mathbb{P}}    

\newcommand{\abs}[1]{\left|#1\right|}           

\usepackage[normalem]{ulem}
\definecolor{tc-del}{RGB}{180, 40, 40}    
\definecolor{tc-ins}{RGB}{0, 90, 160}     
\definecolor{tc-cmt}{RGB}{0, 120, 100}    

\usepackage{tikz}
\usetikzlibrary{shapes,shapes.arrows,arrows,arrows.meta,positioning,calc,patterns,decorations.pathreplacing,decorations.markings,topaths,automata}
\usepackage{pgfplots}
\usepgfplotslibrary{groupplots,dateplot}
\usepackage{pgfplotstable}
\pgfplotsset{compat=1.18}

\OneAndAHalfSpacedXI
\EquationsNumberedThrough
\TheoremsNumberedThrough
\ECRepeatTheorems

\begin{document}

\TITLE{Proportional Fairness at Departure: Asymptotically Optimal Electric Vehicle Charging}

\ARTICLEAUTHORS{
\AUTHOR{Jie Liu}
\AFF{Department of Industrial Engineering \& Decision Analytics, The Hong Kong University of
Science and Technology, Clear Water Bay, Hong Kong S.A.R., China,
\EMAIL{iejialiu@ust.hk}}
\AUTHOR{Hailun Zhang}
\AFF{School of Economics and Business Administration, Chongqing University, Chongqing, China,
\EMAIL{zhanghailun@cqu.edu.cn}}
\AUTHOR{Jiheng Zhang}
\AFF{Department of Industrial Engineering \& Decision Analytics, The Hong Kong University of
Science and Technology, Clear Water Bay, Hong Kong S.A.R., China,
\EMAIL{jiheng@ust.hk}}
}

\ABSTRACT{%
\textbf{Problem definition:}
When charging demand exceeds station capacity, how should an operator share the shortfall among electric vehicles (EVs) departing at different times?
Because EVs with longer stays can continue charging after others depart, sharing power fairly at each instant need not yield fair outcomes at departure. We study how to achieve proportional fairness in the fraction of each request met by departure under diverse fairness preferences.
\textbf{Methodology/results:}
We model an overloaded station where arriving EVs report energy requests and parking durations. Given operator-chosen fairness weights, we derive service targets and a welfare benchmark that even a scheduler knowing future arrivals cannot exceed. The Target Rate Policy (TRP) paces each target evenly, but requires demand estimates and can leave capacity idle. Removing both limitations, we develop two real-time policies representing rate sharing and dynamic priority. Weighted Processor Sharing (WPS) shares power immediately among active EVs using fairness weights divided by parking durations. The Fairness Index Policy (FIP) instead updates priorities from remaining energy needs and time to departure, letting lower-priority EVs wait while preventing zero-service outcomes. Under stationary overload, as arrivals and capacity scale by \(n\), we prove \(O(n^{-1/2})\) convergence to the targets and benchmark for all three policies, establishing the finite-scale bounds for WPS and FIP via direct comparison with a decoupled reference system. In simulations, WPS roughly halves target deviations relative to FIP under stationary overload, whereas FIP raises utilization by 3.44 percentage points and achieves higher welfare under the tested daily demand cycle.
\textbf{Managerial implications:}
Operators can change how shortages are shared by adjusting fairness weights without redesigning the scheduling rule. WPS offers a simple choice under stationary overload. When stays span peak and off-peak periods, FIP can shift flexible charging off-peak without demand forecasts.
}


\maketitle

\section{Introduction}
\label{sec:introduction}

As electric vehicles (EVs) become mainstream, charging increasingly shifts from dedicated refueling stops to places where cars already sit parked for hours, including workplaces, apartment garages, commercial complexes, and transit hubs. Unlike a gas station where vehicles queue for a pump and depart only once their tanks are full, a modern charging lot installs individual chargers at many or all parking spaces, each limited by its maximum power rating, while a shared building transformer, local feeder, or grid demand-response signal caps aggregate station power. At the same time, drivers' parking durations and physical departure times are determined exogenously by work, residential, or travel schedules. During peak hours or as EV adoption outpaces grid upgrades, aggregate charging demand routinely exceeds total station capacity, placing the facility in strict overload. Because the station cannot satisfy every request in full, the operator faces the recurring real-time problem of allocating scarce power fairly across parked EVs with heterogeneous energy requests and departure times.

In such a charging facility, fairness is naturally evaluated on service outcomes rather than instantaneous power shares. A driver who plugs in at an office or residential garage does not care whether charging power fluctuates from minute to minute while the vehicle sits parked. What matters is the \emph{terminal service fraction}, the proportion of requested energy delivered by physical departure. To formalize fairness on these outcomes, we adopt proportional fairness (PF), which compares allocations through relative percentage changes and corresponds to maximizing weighted logarithmic utility. Evaluating PF on final outcomes is well established in the literature on static and online fair resource allocation \citep{bertsimas2011price,bertsimas2012efficiency,bateni2022fair,balseiro2025regularized,jalota2025stochastic}. In queueing and stochastic network models, however, PF is primarily evaluated on instantaneous rates, following bandwidth sharing in communication networks \citep{kelly1997charging} and its extension to fluid models of EV charging networks \citep{aveklouris2022fluid}. Proportional fairness in instantaneous rates and proportional fairness at departure evaluate different objects, and when remaining parking windows differ, they generally select different schedules. If an EV leaving in one hour and an EV parked for several hours share power equally right now, the earlier departure permanently loses any unmet energy once it leaves, whereas the longer stay can continue charging afterward. Reallocating early power toward the earlier departure can raise its terminal service fraction by a larger percentage than the percentage reduction imposed on the longer stay, so a schedule that is proportionally fair in instantaneous rates need not be proportionally fair at departure.

Moreover, no single shortage-sharing rule fits every charging venue. Depending on its users and service obligations, an operator may wish to guarantee every vehicle a common baseline of energy, share shortfalls in equal proportion to requests, reward drivers who commit to longer stays, or grant priority multipliers to emergency, fleet, or subscription vehicles. Deciding how to share shortages is thus a managerial choice rather than a fixed engineering constraint. Yet existing studies of overloaded EV charging largely analyze fixed heuristic disciplines or specific sharing rules at a fluid scale \citep{xu2016dynamic,zeballos2019proportional,ferragut2025last,goldsztajn2026partial}, leaving open how to support flexible fairness weights chosen by the operator in a stochastic system with provable optimality.

Even after an operator specifies how shortages should be shared, a distinct scheduling trade-off remains regarding when each EV's work should be delivered. A station can share power immediately among all active EVs, or it can allow vehicles that remain parked longer to wait at rate zero so scarce power concentrates on imminent departures. Two efficient policies can both exhaust station capacity today yet leave different sets of active EVs to absorb capacity later. Under strict overload, however, letting active EVs wait introduces the risk that repeated preemption leaves some drivers with zero service, a failure mode common among classical priority heuristics.

Motivated by these operational realities, we study real-time charging control at an overloaded station with Poisson arrivals in which each arriving EV reveals its requested work, parking duration, and any observable user or priority attributes, and the operator encodes its shortage-sharing objective through fairness weights. We evaluate admissible dynamic policies by the long-run weighted logarithmic utility of terminal service fractions, the direct objective counterpart of weighted PF at departure. Three research questions organize our investigation:
\begin{enumerate}
\item Given the operator's fairness weights, what service fractions should EVs target, and what is the best long-run welfare any dynamic policy can achieve?
\item Can simple real-time policies approach these targets and this benchmark asymptotically across general weight rules without knowing the arrival rate or type distribution?
\item Can a dynamic-priority policy postpone charging without causing starvation or sacrificing asymptotic optimality, and how does such flexibility affect performance compared with immediate rate sharing?
\end{enumerate}

We address these questions by decoupling the operator's fairness objective from real-time scheduling and contrasting two work-conserving control paradigms, immediate rate sharing and dynamic priority deferral. Our main contributions span four areas.

\paragraph{Model and static benchmark.}
We embed weighted PF on terminal service fractions within a stochastic overloaded queueing model of EV charging, separating the operator's normative choice of how shortages are shared from real-time scheduling. Under strict overload, a unique shadow price of capacity translates any admissible fairness weight rule into explicit PF targets, and the resulting static PF welfare benchmark bounds the long-run welfare of every admissible dynamic policy at every finite station size. Because this bound relies only on cumulative station capacity rather than nonanticipativity, even an offline scheduler knowing all future arrivals and types cannot surpass it.

\paragraph{Operational and policy design.}
We develop three policies that progress from benchmark attainability to contrasting immediate rate sharing with dynamic priority deferral. First, the Target Rate Policy (TRP) uses the shadow price to pace each EV's target work evenly across its stay, proving that the static PF welfare benchmark is asymptotically tight at rate \(O(n^{-1/2})\) as arrival rate and station capacity scale by \(n\), though TRP requires the shadow price and can leave capacity idle during arrival lulls. Second, Weighted Processor Sharing (WPS) removes both limitations by fixing each EV's rate weight at arrival to \(q_i=W_i/T_i\), achieving the same convergence and showing that dividing departure weights by parking duration bridges instantaneous-rate PF with departure PF at large scale. Because WPS allocates positive power to every active EV, however, it cannot defer charging for longer stays to concentrate power on imminent departures or preserve active work for off-peak hours. Third, we introduce the Fairness Index Policy (FIP), which starts from the same arrival weight \(W_i/T_i\), updates priority continuously from residual work and remaining parking time, and lets lower-priority active EVs wait at rate zero while avoiding starvation as waiting raises the index. Across all admissible weight rules, FIP retains the same \(O(n^{-1/2})\) guarantees on target deviations and the welfare gap. Our proposed policies allow an operator to change how shortages are shared simply by adjusting fairness weights without redesigning the scheduling rule.

\paragraph{Methodological contributions.}
This paper develops a direct stochastic comparison framework for overloaded partial-service queues with heterogeneous, possibly correlated service requirements and exogenous deadlines. Existing analyses typically derive measure-valued fluid limits, which are technically demanding under state-dependent priorities. Instead, our framework unifies the analysis of WPS and FIP by comparing the finite-scale fixed-capacity station directly with a decoupled reference system that relaxes the fixed capacity constraint and holds the congestion threshold at the static shadow price, so each EV evolves independently and receives its exact PF target. Bounding the sum of absolute differences in residual work by cumulative capacity fluctuations yields finite-scale \(O(n^{-1/2})\) guarantees on both the mean absolute deviation from PF targets and the welfare gap, providing a reusable analytical method for overloaded partial-service systems.

\paragraph{Numerical and managerial insights.}
Our simulations across station sizes, weight rules, and arrival patterns show that the value of dynamic state information depends on the demand regime. Under stationary overload, both WPS and FIP closely approach the static PF benchmark across all four tested weight rules. Moreover, simpler WPS outperforms FIP at every tested station size under stationary overload, cutting the sample mean absolute deviation from PF targets roughly in half and achieving slightly higher weighted logarithmic welfare. Under the tested 24-hour diurnal arrival cycle, however, FIP reverses this ranking: without observing the time-varying arrival rate, FIP raises capacity utilization by \(3.44\) percentage points and achieves higher overall weighted logarithmic welfare than WPS, generating substantial gains on high-volume daytime departures by deferring flexible charging into underloaded overnight hours.

The remainder of the paper proceeds as follows. Section~\ref{sec:literature-review} reviews related literature. Section~\ref{sec:model} formulates the stochastic charging model and welfare objective. Section~\ref{sec:benchmark} characterizes the static PF targets and proves the universal welfare upper bound. Section~\ref{sec:target-rate} develops TRP and WPS, and Section~\ref{sec:ualr-analysis} introduces FIP, establishes its properties, and proves its asymptotic optimality. Section~\ref{sec:numerics} evaluates policy performance through simulation under both stationary overload and time-varying arrivals, and Section~\ref{sec:conclusion} concludes. All formal proofs appear in the electronic companion.

\section{Literature Review}
\label{sec:literature-review}

Our paper relates to three streams of literature covering EV charging operations, fair resource allocation, and queueing systems with deadlines and abandonment.

\subsection{Electric Vehicle Charging Operations}
\label{subsec:lit-charging}

A broad literature in operations management studies EV charging planning, pricing, and power management, including fleet and charger deployment \citep{varma2026fleet}, shared-fleet recharging \citep{he2021charging}, managed home charging \citep{fattahi2025managed}, menus of prices and completion times \citep{wu2022smart}, and demand-charge control under uncertain arrivals \citep{chen2024exponential}, as well as real-time scheduling to minimize convex power costs \citep{winschermann2025speed} or aggregate load variance \citep{nakahira2022generalized}. These studies focus on capacity design, cost minimization, load smoothing, or revenue management, whereas we study fair allocation of partial service under persistent overload.

Closer to our setting is research on power allocation under congestion. With convex penalties for unmet demand, \citet{xu2016dynamic} derive a priority rule favoring EVs with smaller slack and larger residual work. Under individual charger and station power limits, \citet{aveklouris2019bounds} analyze equal-rate sharing and derive bounds and limit theorems on the fraction of EVs that fully charge. Incorporating grid constraints, \citet{aveklouris2019network} model EV charging with voltage limits, and \citet{aveklouris2022fluid} establish a measure-valued fluid limit for a network applying weighted PF to instantaneous charging rates. In the engineering literature, \citet{panayiotou2021fair} study fair scheduling of served demand fractions under advance reservations, while \citet{zeballos2019proportional} propose a least-laxity-ratio policy that equalizes terminal service fractions in fluid equilibrium under overload. In contrast to equal-rate sharing, instantaneous-rate formulations, and steady-state fluid approximations, we optimize weighted logarithmic welfare of terminal service fractions directly in the stochastic system under general operator-chosen weights.

\subsection{Fair Resource Allocation}
\label{subsec:lit-pf}

Unlike service-system routing studies that balance workloads across servers or hospital wards \citep{armony2010fair,mandelbaum2012fair}, we evaluate fairness across customer service outcomes. In static allocation, weighted PF is equivalent to maximizing weighted logarithmic utility and corresponds to the generalized Nash bargaining solution within weighted \(\alpha\)-fairness \citep{kelly1997charging,mo2000fair}. For fixed feasible sets, \citet{bertsimas2011price,bertsimas2012efficiency} quantify the efficiency loss of PF relative to utilitarian allocation. \citet{zhang2026rationalizing} use aggregate demand data to approximate PF allocations when individual utilities are unknown. Given the operator's weights, we ask how closely real-time schedules can approach the static PF benchmark in a stochastic queue.

Studies of online allocation and dynamic rationing evaluate PF and related equity criteria on final allocations in online Fisher markets and regularized online allocation \citep{bateni2022fair,balseiro2025regularized,jalota2025stochastic}, sequential fill-rate rationing \citep{lien2014sequential,manshadi2023rationing}, and envy-efficiency analyses with or without perishability \citep{sinclair2023sequential,banerjee2026online}. These models allocate goods irrevocably at arrival or among persistent buyers. In the online allocation model of \citet{aminian2026online}, preempted jobs earn partial rewards but cannot resume service. In our model, the operator allocates nonstorable power over finite, overlapping stays and can adjust, interrupt, or resume charging for each EV.

In continuous-time queueing models of communication networks, proportional fairness is naturally formulated on instantaneous transmission rates \citep{kelly1997charging}. Building on this framework, the stochastic bandwidth-sharing literature characterizes the fluid invariant manifold \citep{kelly2004fluid}, state space collapse and diffusion limits under weighted PF \citep{kang2009state}, insensitivity of the diffusion limit's invariant distribution beyond mean job sizes for phase-type distributions \citep{vlasiou2026insensitivity}, and heavy-traffic optimality of utility-maximizing rate control \citep{ye2008heavy,ye2010utility}. In related processor-sharing queues, \citet{verloop2011heavy} analyze multiple-phase networks under discriminatory processor sharing in heavy traffic. Under individual rate caps, bandwidth-sharing models also allow flows to leave before completion, with fluid and diffusion approximations derived for Markovian networks \citep{reed2014limit} and fluid limits established for dependent flow sizes and patience times \citep{remerova2014fluid}. Across these rate-sharing models, however, weights or utilities govern instantaneous rates, whereas EVs value cumulative energy delivered by departure, leading to a different static benchmark and dynamic control problem.

\subsection{Queueing Systems with Deadlines and Abandonment}
\label{subsec:lit-impatience}

Studies of queues with deadlines examine Earliest Deadline First with and without reneging \citep{doytchinov2001realtime,kruk2011heavy}, abandonment before service \citep{atar2015fluid}, and processor sharing with impatient customers \citep{gromoll2008fluid}. Closest to our model are overloaded partial-service queues in which customers retain the work delivered by departure. \citet{ferragut2025last} show that Earliest Deadline First, Least Attained Service, and Last Come First Served yield the same distribution of attained service in fluid equilibrium. \citet{goldsztajn2026partial} establish a measure-valued fluid limit for preemptive Last Come First Served with correlated patience and service times. In contrast, we derive PF targets for general operator-chosen weights and design real-time policies that asymptotically approach these targets in the stochastic system.

In overloaded many-server queues with abandonment, asymptotically optimal scheduling rules include \(c\mu/\theta\) \citep{atar2010rule}, generalized \(c\mu/h\) \citep{long2020dynamic}, and rules based on elapsed waiting time \citep{bassamboo2016scheduling}. Related multiserver studies examine capacity rationing in nonpreemptive priority queues \citep{baron2025capacity}, look-ahead routing using future arrival rates during demand surges \citep{chen2025optimal}, and robust or learning-based scheduling under parameter uncertainty \citep{chai2025customer,zhong2025learning}. Methods for analyzing large-scale queueing systems include measure-valued fluid limits \citep{gromoll2002fluid,kang2010fluid,kaspi2011law,atar2014priority} and Stein's method for steady-state diffusion approximations \citep{braverman2017stein}. While fluid limits capture large-scale limiting behavior under fixed scheduling disciplines, they do not directly yield finite-scale accuracy bounds or control an unbounded logarithmic welfare objective. We instead compare the finite-scale stochastic system directly with a decoupled reference system held at the static shadow price, obtaining explicit \(O(n^{-1/2})\) bounds on both target deviations and the welfare gap across rate-sharing and dynamic-priority policies.

\section{The Stochastic Charging Model}
\label{sec:model}

This section formulates the stochastic charging model and the fairness criterion at departure. We first describe the physical station, arrival process, and EV attributes, then specify the class of admissible real-time scheduling policies, and finally introduce weighted proportional fairness for terminal service fractions together with the operator's long-run welfare objective.

\subsection{Charging System and EV Types}
\label{subsec:system}

Consider a charging station in which every parking space has a charger with maximum power \(r_{\max}>0\), with enough spaces for each arriving EV to plug in immediately. The building transformer or local distribution grid limits the station's aggregate power to \(C_{\mathrm{pow}}>0\). Normalizing power by \(r_{\max}\) places each EV's charging rate in \([0,1]\) and gives the station a normalized capacity of
\begin{equation}
 C=\frac{C_{\mathrm{pow}}}{r_{\max}}>0.
 \label{eq:normalized-capacity}
\end{equation}

Vehicles arrive according to a Poisson process \(\{A(t)\}_{t\ge0}\) with rate \(\lambda>0\), where \(A(t)\) counts arrivals in \((0,t]\) and \(a_i\) denotes the arrival time of EV \(i\). Upon arrival, EV \(i\) reveals its type
\begin{equation}
 Z_i=(B_i,T_i,W_i).
 \label{eq:ev-type}
\end{equation}
Here \(B_i\) is the \emph{requested work}, measured in hours of charging at full power. We obtain \(B_i\) by dividing the energy requested in kWh by the charger's maximum power \(r_{\max}\) in kW. The user's schedule determines the parking duration \(T_i\) and hence the physical departure time
\begin{equation}
 d_i=a_i+T_i.
 \label{eq:departure-time}
\end{equation}
The operator assigns each EV an exogenous fairness weight \(W_i>0\) to specify how to share a shortage. 

\begin{assumption}[Arrivals and EV types]
\label{ass:primitives}
The types \(\{Z_i\}_{i\ge1}\) are independent and identically distributed with
joint law \(F\), and are independent of the arrival process. Write
\(Z=(B,T,W)\sim F\) for a generic arriving type. There are finite
constants
$
0<b_{\min}\le b_{\max}<\infty,
0<w_{\min}\le w_{\max}<\infty,
t_{\max}<\infty
$
such that
\begin{equation}
 b_{\min}\le B\le b_{\max},
 \qquad
 B\le T\le t_{\max},
 \qquad
 w_{\min}\le W\le w_{\max}
 \quad F\text{-almost surely}.
 \label{eq:type-support}
\end{equation}
\end{assumption}

Assumption~\ref{ass:primitives} allows arbitrary dependence among \(B\), \(T\), and \(W\), accommodating realistic patterns such as drivers with larger energy requests staying longer or priority classes having distinct request distributions. The bounded support reflects physical and operational limits, as battery capacity caps maximum requests, a positive lower bound excludes trivial plug-in sessions, and daily travel or facility rules bound parking durations. The individual feasibility condition \(B\le T\) states that every EV stays long enough to complete its request if served at full power, so any unmet demand at departure arises solely from station-wide capacity scarcity rather than an impossibly short stay. Because one charger can deliver at most \(T_i\) full-power hours under any policy, an EV whose desired energy exceeds \(T_i\) is naturally modeled by setting \(B_i\) to the physically deliverable portion capped at \(T_i\). We write \(\mathcal Z=\{(b,\vartheta,w): b_{\min}\le b\le b_{\max},\ b\le\vartheta\le t_{\max},\ w_{\min}\le w\le w_{\max}\}\) for the compact type domain, \(z=(b,\vartheta,w)\) for a realization of \(Z\), and \(\E_F[\cdot]\) for expectation under the type distribution \(F\). We define the station's traffic intensity by
\begin{equation}
 \rho=\frac{\lambda\E_F[B]}{C}.
 \label{eq:offered-load}
\end{equation}

For the theoretical results we impose Assumption~\ref{ass:primitives} and strict overload, \(\rho>1\). Thus the mean work requested per unit time, \(\lambda\E_F[B]\), exceeds station capacity \(C\).

\subsection{Scheduling Decisions and Departure Outcomes}
\label{subsec:stochastic-system}

Under policy \(\pi\), let \(\sigma_i^\pi(t)\) denote EV \(i\)'s residual work at time \(t\) and \(\tau_i(t)\) its remaining parking time. Charging decisions reduce \(\sigma_i^\pi(t)\) until charging completes at \(\sigma_i^\pi(t)=0\), while the physical departure time \(d_i\) is fixed at arrival. The station starts empty at \(t=0\) unless stated otherwise.

Let \(\{\mathcal F_t\}_{t\ge0}\) be the filtration generated by any initial state, arrival times, and revealed EV types up to time \(t\). At each time \(t\), a scheduling policy \(\pi\) assigns a normalized charging rate \(u_i^\pi(t)\) to each EV using information available up to \(t\). A policy \(\pi\) is \emph{admissible} if its rate processes are progressively measurable with respect to \(\{\mathcal F_t\}_{t\ge0}\), vanish before arrival and at or after charging completion or physical departure, and satisfy, for almost every \(t\),
\begin{align}
 0\le u_i^\pi(t)&\le1,\label{eq:individual-rate}\\
 \sum_i u_i^\pi(t)&\le C.\label{eq:aggregate-rate}
\end{align}
The operator may interrupt charging, use fractional rates, and adjust rates instantaneously.

Let \(Y_i^\pi(t)\) denote the cumulative work delivered to EV \(i\) by time \(t\). Set \(Y_i^\pi(0)=0\) for new arrivals and \(Y_i^\pi(0)=B_i-\sigma_i^\pi(0)\) for EVs initially parked. Then
\begin{equation}
 Y_i^\pi(t)=Y_i^\pi(0)+\int_0^t u_i^\pi(v)\,dv.
 \label{eq:cumulative-service}
\end{equation}
While EV \(i\) is parked, its residual state satisfies
\begin{equation}
 \sigma_i^\pi(t)=B_i-Y_i^\pi(t),\qquad \tau_i(t)=d_i-t,
 \label{eq:residual-state}
\end{equation}
and evolves according to
\begin{equation}
 \dot\sigma_i^\pi(t)=-u_i^\pi(t),\qquad \dot\tau_i(t)=-1
 \quad\text{for almost every }t\in(a_i,d_i).
 \label{eq:residual-dynamics}
\end{equation}
Let \(\mathcal B(t)=\{i:a_i\le t<d_i\}\) denote the set of physically parked EVs at time \(t\). Only vehicles with positive residual work remain eligible for power, forming the active set
\begin{equation}
 \mathcal A^\pi(t)=\{i\in\mathcal B(t):\sigma_i^\pi(t)>0\}.
 \label{eq:active-set}
\end{equation}
At time \(t\), the operator observes \((\sigma_i^\pi(t),\tau_i(t),Z_i)\) for every \(i\in\mathcal A^\pi(t)\). An EV that finishes its request early leaves \(\mathcal A^\pi(t)\) while remaining in \(\mathcal B(t)\) until \(d_i\). An admissible policy is \emph{work-conserving} if its total charging rate satisfies \(\sum_{i\in\mathcal A^\pi(t)}u_i^\pi(t)=\min\{\abs{\mathcal A^\pi(t)},C\}\) for almost every \(t\), using all station capacity whenever at least \(C\) EVs are active and charging every active EV at rate one otherwise. At physical departure, EV \(i\) has received \(Y_i^\pi(d_i)\) units of work. Its terminal service fraction is
\begin{equation}
 X_i^\pi=\frac{Y_i^\pi(d_i)}{B_i}\in[0,1].
 \label{eq:attained-fraction}
\end{equation}
For an EV arriving after time zero, \(X_i^\pi=B_i^{-1}\int_{a_i}^{d_i}u_i^\pi(t)\,dt\). Figure~\ref{fig:ev-state-dynamics} illustrates how an EV's residual work \(\sigma_i^\pi(t)\) and remaining parking time \(\tau_i(t)\) evolve under different admissible schedules. Under Assumption~\ref{ass:primitives}, EV \(i\) arrives with nonnegative \emph{initial slack} \(T_i-B_i\ge0\), and while parked its \emph{slack} at time \(t\) is \(\tau_i(t)-\sigma_i^\pi(t)\). At zero slack, the EV can finish only if it charges at full power for all remaining time, whereas at negative slack, completion is impossible.

\begin{figure}[!htbp]
\definecolor{fipblue}{RGB}{15,76,129}
\definecolor{fipamber}{RGB}{217,119,6}
\definecolor{fipteal}{RGB}{46,133,85}
\definecolor{fipred}{RGB}{184,59,59}
\definecolor{fipslate}{RGB}{100,116,139}
\FIGURE
{\centering
\begin{tikzpicture}[
  >=Stealth,
  axis/.style={->, thick, black!80},
  zeroslack/.style={thick, fipslate, dashed},
  guide/.style={thin, fipslate!70, densely dotted},
  midarrow/.style={postaction={decorate},
    decoration={markings, mark=at position 0.52 with {\arrow{Stealth[length=5pt,width=4pt]}}}},
  lbl/.style={font=\scriptsize}
]
  \fill[fipred!7] (0,0) -- (4.05, 4.05) -- (0, 4.05) -- cycle;
  \draw[axis] (0,0) -- (6.35,0);
  \node[lbl] at (3.18, -0.64) {Remaining parking time \(\tau_i(t)\)};
  \draw[axis] (0,0) -- (0,4.15) node[above, lbl] {Residual work \(\sigma_i^\pi(t)\)};
  \draw[zeroslack] (0,0) -- (4.05, 4.05);
  \path (2.75, 2.75) -- (4.05, 4.05) node[pos=0.58, sloped, above=1.5pt, lbl, fipslate!90!black] {\(\sigma = \tau\) (zero slack)};
  \node[lbl, fipred!85!black, align=center] at (1.52, 3.52) {Negative slack (\(\sigma > \tau\))\\[0.5pt]{\tiny completion impossible}};
  \draw[guide] (0, 2.55) -- (5.4, 2.55);
  \draw[guide] (5.4, 0) -- (5.4, 2.55);
  \draw (5.4, 0.06) -- (5.4, -0.06) node[below, lbl] {\(T_i\)};
  \draw (2.85, 0.06) -- (2.85, -0.06) node[below, lbl] {\(T_i - B_i\)};
  \draw (0.06, 2.55) -- (-0.06, 2.55) node[left, lbl] {\(B_i\)};
  \draw (0.06, 1.05) -- (-0.06, 1.05) node[left, lbl] {\(B_i(1 - X_i^\pi)\)};
  \node[lbl, below left] at (0,0) {\(0\)};
  \draw[very thick, fipblue, midarrow] (5.4, 2.55) -- (2.85, 0);
  \draw[very thick, fipblue, densely dashed, midarrow] (2.85, 0) -- (0, 0);
  \path (2.85, 0) -- (5.4, 2.55) node[midway, sloped, below=2pt, lbl, fipblue] {Early completion (\(u = 1\))};
  \node[font=\tiny, fipblue, above] at (1.82, 0.06) {completed (\(i\in\mathcal B\setminus\mathcal A^\pi\))};
  \draw[very thick, fipteal, midarrow] (5.4, 2.55) -- (0, 0);
  \path (0, 0) -- (5.4, 2.55) node[pos=0.53, sloped, above=1.5pt, lbl, fipteal!90!black] {Constant rate (\(X_i^\pi = 1\))};
  \draw[very thick, fipamber, midarrow] (5.4, 2.55) -- (1.5, 2.55);
  \draw[very thick, fipamber, midarrow] (1.5, 2.55) -- (0, 1.05);
  \node[lbl, fipamber!90!black, above] at (4.15, 2.61) {Partial service (\(u = 0\))};
  \node[lbl, fipamber!90!black, above left] at (0.76, 1.82) {\(u = 1\)};
  \fill[black!85] (5.4, 2.55) circle (2.2pt);
  \node[lbl, above right] at (5.38, 2.58) {\((T_i, B_i)\)};
  \fill[white] (2.85, 0) circle (2.1pt);
  \draw[thick, fipblue] (2.85, 0) circle (2.1pt);
  \fill[white] (1.5, 2.55) circle (2.1pt);
  \draw[thick, fipamber] (1.5, 2.55) circle (2.1pt);
  \fill[fipamber] (0, 1.05) circle (2.1pt);
  \fill[fipblue] (0, 0) circle (2.1pt);
  \draw[decorate, decoration={brace, amplitude=3.5pt, mirror}, thin, fipamber!90!black] (-0.12, 2.48) -- (-0.12, 1.12)
    node[midway, left=4pt, lbl, fipamber!90!black, align=right] {delivered\\[-1pt]\(Y_i^\pi(d_i)\)};
  \draw[->, thin, black!55] (5.95, 0.36) -- (5.05, 0.36) node[midway, above, font=\tiny, black!65] {time};
\end{tikzpicture}}
{Evolution of an EV's residual work \(\sigma_i^\pi(t)\) and remaining parking time \(\tau_i(t)\) during its stay
\label{fig:ev-state-dynamics}}
{Three admissible charging schedules starting from \((T_i,B_i)\) in the \((\tau_i(t),\sigma_i^\pi(t))\) plane, with time advancing from right to left and charging rates \(u_i^\pi(t)\in[0,1]\) corresponding to slopes \(d\sigma/d\tau\in[0,1]\). The dashed line \(\sigma=\tau\) marks zero slack, above which full completion is impossible even at full power.}
\end{figure}

\paragraph{System scaling.}
To evaluate how dynamic policies perform across station sizes, we consider a sequence of systems indexed by \(n\in\mathbb N\) with arrival rate \(n\lambda\) and aggregate capacity \(nC\), while keeping the individual rate limit of one and the parameters \((\lambda,C,F)\) fixed. Setting \(n=1\) recovers the original finite-scale station, whereas increasing \(n\) scales parking demand and aggregate transformer capacity proportionally, such as when moving from a small garage to a large campus facility, without changing the maximum power \(r_{\max}\) of a single charger. This scaling holds the traffic intensity \(\rho\) constant as the station grows. Superscripts \(n\) and \(n,\pi\) indicate system \(n\) and system \(n\) under policy \(\pi\), such as \(\mathcal B^n(t)\), \(\mathcal A^{n,\pi}(t)\), \(u_i^{n,\pi}\), and \(X_i^{n,\pi}\).

\subsection{Fairness at Departure and Welfare Objective}
\label{subsec:welfare-objective}

Following the fair resource allocation literature \citep{kelly1997charging,bertsimas2011price,bertsimas2012efficiency}, we apply \emph{weighted proportional fairness} to terminal service fractions. For \(m\) vehicles with weights \(w_1,\ldots,w_m>0\), a feasible vector of terminal service fractions \((x_1,\ldots,x_m)\) with \(x_i>0\) for all \(i\) is weighted proportionally fair if every feasible alternative \((\tilde x_1,\ldots,\tilde x_m)\) satisfies
\[
 \sum_{i=1}^{m} w_i\,\frac{\tilde x_i-x_i}{x_i}\le 0.
\]
Under any feasible reallocation, the weighted sum of percentage gains cannot exceed the weighted sum of percentage losses. When the feasible set of terminal service fractions is convex, this condition characterizes the maximizer of weighted logarithmic welfare \(\sum_{i=1}^{m} w_i\log x_i\), corresponding to the generalized Nash bargaining solution on service outcomes.

Because parking durations differ, proportional fairness in instantaneous rates and proportional fairness at departure generally select different schedules, as the following example illustrates.

\begin{example}[PF in rates versus at departure]
\label{ex:rate-vs-departure}
Consider two EVs arriving at \(t=0\) with requested work \(B_1=1\) and \(B_2=2\), equal weights \(W_1=W_2=1\), and physical departure times \(d_1=1\) and \(d_2=2\), sharing capacity \(C=1\). Under proportional fairness in instantaneous rates, both EVs charge at rate \(1/2\) on \([0,1)\) and EV~2 charges at rate \(1\) on \([1,2)\), delivering work \((1/2,3/2)\) and terminal service fractions \((X_1,X_2)=(1/2,3/4)\). Assigning rates \((1,0)\) on \([0,1)\) and rate \(1\) to EV~2 on \([1,2)\) instead delivers work \((1,1)\) and terminal service fractions \((X_1,X_2)=(1,1/2)\), doubling EV~1's terminal service fraction while reducing EV~2's by one third, so the sum of proportional changes is \(1-1/3=2/3>0\). Because total delivered work over \([0,2)\) satisfies \(X_1+2X_2\le 2\) with \(X_1\le 1\), \((X_1,X_2)=(1,1/2)\) uniquely maximizes \(\log X_1+\log X_2\) and is therefore the unique proportionally fair allocation at departure for these weights. The two criteria select different schedules because EV~2 can continue charging after EV~1 departs, whereas EV~1 loses any unmet work at \(d_1=1\).
\end{example}

In the stochastic system, we assign utility \(W_i\log X_i^\pi\) to EV \(i\), with \(\log 0=-\infty\). Since \(Y_i^\pi(d_i)=B_iX_i^\pi\), we have
$W_i\log X_i^\pi = W_i\log Y_i^\pi(d_i) - W_i\log B_i$.
The term \(W_i\log B_i\) is fixed at arrival. Thus, using delivered work or terminal service fractions gives the same policy ranking. Fractions let us compare requests of different sizes on a common scale from zero to one.

For \(H>0\), we count all EVs arriving in \((0,H]\) and evaluate each at departure, which may occur as late as \(H+t_{\max}\). Because the expected number of arrivals in \((0,H]\) is \(n\lambda H\), dividing expected total utility by \(nH\) measures expected weighted logarithmic utility per unit time and per unit of system scale, matching the per-unit-time normalization of the static benchmark in Section~\ref{sec:benchmark}. We define
\begin{align}
 J_{n,H}(\pi)
 &=\frac1{nH}\E\left[
       \sum_{i:0<a_i^n\le H}W_i^n\log X_i^{n,\pi}\right],
 \label{eq:finite-horizon-welfare}\\
 J_n(\pi)&=\liminf_{H\to\infty}J_{n,H}(\pi).
 \label{eq:long-run-welfare}
\end{align}
Both quantities lie in \([-\infty,0]\). We compare policies starting from an empty station. The upper bound in Theorem~\ref{thm:universal-upper-bound} also holds for any admissible finite initial population.

The operator seeks to maximize \(J_n(\pi)\) over all admissible policies \(\pi\) in system \(n\). Because overlapping parking intervals couple current charging rates with the capacity that parked and future EVs will share later, solving this stochastic control problem directly is intractable in general. We therefore begin in Section~\ref{sec:benchmark} by establishing a tractable static benchmark that identifies the target terminal service fraction for each EV type and bounds the long-run welfare of every admissible policy.

\section{Static Benchmark and Welfare Upper Bound}
\label{sec:benchmark}

To determine what terminal service fraction each EV type should target, we first relax the instantaneous power constraints and individual deadlines into a single constraint on long-run average capacity. This static allocation problem yields a unique \emph{PF target} for each EV type and a \emph{static PF welfare benchmark} that bounds the long-run welfare of every admissible dynamic policy at every station size.

\subsection{Static Service Allocation and PF Targets}
\label{subsec:pf-benchmark}

A measurable allocation rule \(x:\mathcal Z\to[0,1]\) assigns each arriving type \(Z=(B,T,W)\sim F\) a target service fraction \(x(Z)\) and target work \(Bx(Z)\). The rule is feasible if the average target work per unit time does not exceed station capacity \(C\). The static problem leaves the timing of service unspecified and maximizes expected weighted logarithmic utility per unit time,
\begin{equation}
 V^{\mathrm{PF}}(C)
 =\sup_x\ \lambda\E_F[W\log x(Z)]
 \quad\text{subject to}\quad
 \lambda\E_F[Bx(Z)]\le C.
 \label{eq:pf-primal}
\end{equation}
A single equation determines the shadow price of capacity and hence all PF targets.

\begin{proposition}[PF targets and the shadow price of capacity]
\label{prop:pf-solution}
Under Assumption~\ref{ass:primitives} and strict overload \(\rho>1\), there is a unique scalar \(\eta^\star>0\) satisfying
\begin{equation}
 \lambda\E_F\left[\min\left\{B,\frac W{\eta^\star}\right\}\right]=C.
 \label{eq:eta-capacity-equation}
\end{equation}
The optimizer of \eqref{eq:pf-primal} is unique up to sets of \(F\)-measure zero and is given by
\begin{equation}
 x^{\mathrm{PF}}(Z)
 =\min\left\{1,\frac{W}{\eta^\star B}\right\}.
 \label{eq:pf-optimal-target}
\end{equation}
Moreover, for every feasible allocation rule \(x\),
\begin{equation}
 \E_F\left[
 W\frac{x(Z)-x^{\mathrm{PF}}(Z)}{x^{\mathrm{PF}}(Z)}
 \right]\le0.
 \label{eq:pf-proportional-change}
\end{equation}
\end{proposition}

Proposition~\ref{prop:pf-solution} shows how the shadow price of capacity \(\eta^\star\) determines the PF target for each EV type. We call the weight per unit of requested work, \(\Omega=W/B\), the \emph{priority multiplier}. For types with \(\Omega\ge\eta^\star\), the PF target is one. For types with \(\Omega<\eta^\star\), the PF target is \(\Omega/\eta^\star<1\) and target work is \(Bx^{\mathrm{PF}}(Z)=W/\eta^\star\). At their PF targets, all types in this second group have the same marginal weighted logarithmic utility per unit of work, \(W/(Bx^{\mathrm{PF}}(Z))=\eta^\star\).

Equation~\eqref{eq:eta-capacity-equation} sets \(\eta^\star\) so that average target work per unit time equals station capacity \(C\). Under strict overload, raising the arrival rate \(\lambda\) or reducing station capacity \(C\) strictly increases \(\eta^\star\). Panel~(b) of Figure~\ref{fig:static-pf-benchmark} illustrates an increase from \(\eta_1^\star\) to \(\eta_2^\star\), showing how tighter capacity is absorbed across priority multipliers. Types with \(\Omega\ge\eta_2^\star\) keep a PF target of one, whereas the reduction falls entirely on types with \(\Omega<\eta_2^\star\). Types in the shaded band \(\eta_1^\star\le\Omega<\eta_2^\star\) drop from one to \(\Omega/\eta_2^\star\), and those with \(\Omega<\eta_1^\star\) see their PF targets fall proportionally from \(\Omega/\eta_1^\star\) to \(\Omega/\eta_2^\star\).

\begin{table}[!htbp]
\TABLE
{Examples of fairness weights and PF targets
\label{tab:weight-special-cases}}
{\setlength{\tabcolsep}{16pt}
\begin{tabular}{@{}lll@{}}
\toprule
Weight rule & PF target \(x^{\mathrm{PF}}(Z)\) & Target work \(Bx^{\mathrm{PF}}(Z)\) \\
\midrule
\(W=1\)
& \(\min\{1,1/(\eta^\star B)\}\)
& \(\min\{B,1/\eta^\star\}\) \\
\(W=B\)
& \(1/\eta^\star=1/\rho<1\)
& \(B/\rho\) \\
\(W=T\)
& \(\min\{1,T/(\eta^\star B)\}\)
& \(\min\{B,T/\eta^\star\}\) \\
\(W=B\Omega\)
& \(\min\{1,\Omega/\eta^\star\}\)
& \(B\min\{1,\Omega/\eta^\star\}\) \\
\bottomrule
\end{tabular}}
{}
\end{table}

Proposition~\ref{prop:pf-solution} accommodates any bounded distribution of fairness weights satisfying Assumption~\ref{ass:primitives}, including weights that depend arbitrarily on requested work, parking duration, or exogenous vehicle and user attributes. Table~\ref{tab:weight-special-cases} summarizes four concrete examples once \eqref{eq:eta-capacity-equation} is solved for \(\eta^\star\), and panel~(a) of Figure~\ref{fig:static-pf-benchmark} plots target work against requested work for the three rules whose targets do not vary with \(T\). Comparing the first two rows highlights a basic operational contrast. At a residential facility, choosing equal weights (\(W=1\)) gives every EV the same cap \(1/\eta^\star\) on target work, so requests up to this cap have a PF target of one and larger requests all have the same target work \(1/\eta^\star\). At a workplace, choosing weights proportional to requests (\(W=B\)) yields \(\eta^\star=\rho\) and assigns every employee the same PF target \(1/\rho\), spreading the shortage proportionally across all request sizes. At a park-and-ride lot, setting \(W=T\) makes the cap on target work proportional to parking duration, rewarding drivers who stay longer. Finally, a fleet depot or commercial hub can assign each priority class a multiplier \(\Omega\) and set \(W=B\Omega\). Classes with \(\Omega\ge\eta^\star\) have a PF target of one. For classes with \(\Omega<\eta^\star\), the PF target is \(\Omega/\eta^\star\).

\begin{figure}[!htbp]
\definecolor{fipblue}{RGB}{15,76,129}
\definecolor{fipamber}{RGB}{217,119,6}
\definecolor{fippurple}{RGB}{123,82,171}
\definecolor{fipslate}{RGB}{100,116,139}
\FIGURE
{\centering
\begin{tikzpicture}[
  >=Stealth,
  axis/.style={->, thick, black!80},
  guide/.style={thin, fipslate!70, densely dotted},
  lbl/.style={font=\scriptsize},
  paneltitle/.style={font=\footnotesize\bfseries}
]
\begin{scope}[xshift=0cm]
  \node[paneltitle] at (2.45, 4.24) {(a) Target work for example weight rules};
  \draw[axis] (0,0) -- (4.35,0);
  \node[lbl] at (2.18, -0.72) {Requested work \(B\)};
  \draw[axis] (0,0) -- (0,3.58) node[above, lbl] {Target work \(B x^{\mathrm{PF}}(Z)\)};
  \node[lbl, below left] at (0,0) {\(0\)};
  \draw[very thick, fippurple, densely dashed] (0,0) -- (3.25, 3.25);
  \path (1.35, 1.35) -- (3.20, 3.20) node[midway, sloped, above=2pt, lbl, fippurple!90!black] {\(W=B\Omega\) (\(\Omega \ge \eta^\star\))};
  \node[font=\tiny, fipslate!90!black, right] at (3.27, 3.25) {\(x^{\mathrm{PF}}=1\)};
  \draw[very thick, fipamber] (0,0) -- (3.95, 2.37);
  \node[lbl, fipamber!90!black, right, align=left] at (3.98, 2.37) {\(W = B\)\\[-1pt]{\tiny (slope \(1/\rho\))}};
  \draw[guide] (0, 1.55) -- (1.55, 1.55);
  \draw[guide] (1.55, 0) -- (1.55, 1.55);
  \draw (1.55, 0.06) -- (1.55, -0.06) node[below, lbl] {\(1/\eta^\star\)};
  \draw (0.06, 1.55) -- (-0.06, 1.55) node[left, lbl] {\(1/\eta^\star\)};
  \draw[very thick, fipblue] (0,0) -- (1.55, 1.55) -- (3.95, 1.55);
  \fill[white] (1.55, 1.55) circle (2.1pt);
  \draw[thick, fipblue] (1.55, 1.55) circle (2.1pt);
  \node[lbl, fipblue, right, align=left] at (3.98, 1.55) {\(W = 1\)\\[-1pt]{\tiny (cap \(1/\eta^\star\))}};
  \draw[very thick, fippurple] (0,0) -- (3.95, 0.87);
  \node[lbl, fippurple!90!black, right, align=left] at (3.98, 0.85) {\(W = B\Omega\)\\[-1pt]{\tiny (\(\Omega < \eta^\star\))}};
\end{scope}
\begin{scope}[xshift=7.55cm]
  \node[paneltitle] at (2.4, 4.24) {(b) PF target and shadow-price shift};
  \fill[fipamber!12] (1.75, 0) rectangle (3.15, 2.65);
  \draw[axis] (0,0) -- (4.85,0);
  \node[lbl] at (2.42, -0.72) {Priority multiplier \(\Omega = W/B\)};
  \draw[axis] (0,0) -- (0,3.58) node[above, lbl] {PF target \(x^{\mathrm{PF}}\)};
  \node[lbl, below left] at (0,0) {\(0\)};
  \draw[guide] (0, 2.65) -- (1.75, 2.65);
  \draw[guide] (1.75, 0) -- (1.75, 2.65);
  \draw[guide] (3.15, 0) -- (3.15, 2.65);
  \draw (1.75, 0.06) -- (1.75, -0.06) node[below, lbl, fipblue] {\(\eta_1^\star\)};
  \draw (3.15, 0.06) -- (3.15, -0.06) node[below, lbl, fipamber!90!black] {\(\eta_2^\star\)};
  \draw (0.06, 2.65) -- (-0.06, 2.65) node[left, lbl] {\(1\)};
  \draw[very thick, fipblue] (0,0) -- (1.75, 2.65) -- (4.55, 2.65);
  \fill[fipblue] (1.75, 2.65) circle (2.1pt);
  \draw[very thick, fipamber, dashed] (0,0) -- (3.15, 2.65) -- (4.55, 2.65);
  \fill[fipamber] (3.15, 2.65) circle (2.1pt);
  \draw[->, thick, fipamber!90!black] (1.85, 2.95) -- (3.05, 2.95)
    node[midway, above=1pt, font=\tiny, fipamber!90!black] {higher \(\lambda\) or lower \(C\)};
  \path (0,0) -- (1.75, 2.65) node[pos=0.48, sloped, above=2pt, lbl, fipblue] {\(\Omega/\eta_1^\star\)};
  \path (0,0) -- (3.15, 2.65) node[pos=0.72, sloped, above=1.5pt, lbl, fipamber!90!black] {\(\Omega/\eta_2^\star\)};
  \node[lbl, black!75] at (0.68, 2.33) {\(x^{\mathrm{PF}}<1\)};
  \node[lbl, fipamber!75!black, align=center] at (2.45, 0.72) {Falls below\\[1pt]one};
  \node[lbl, black!75] at (3.94, 2.18) {\(x^{\mathrm{PF}}=1\)};
\end{scope}
\end{tikzpicture}}
{Examples of static PF targets and comparative statics of the shadow price \(\eta^\star\)
\label{fig:static-pf-benchmark}}
{Panel~(a) plots target work \(Bx^{\mathrm{PF}}(Z)\) against requested work \(B\) for three example weight rules from Table~\ref{tab:weight-special-cases}, each evaluated at its own shadow price \(\eta^\star\) from \eqref{eq:eta-capacity-equation}. Panel~(b) plots the PF target \(x^{\mathrm{PF}}=\min\{1,\Omega/\eta^\star\}\) against \(\Omega=W/B\) before and after an increase in \(\eta^\star\) from \(\eta_1^\star\) to \(\eta_2^\star\). The shaded band marks the types with \(\eta_1^\star\le\Omega<\eta_2^\star\), whose PF targets fall from one to below one.}
\end{figure}

\subsection{Universal Welfare Upper Bound}
\label{subsec:stochastic-upper-bound}

Theorem~\ref{thm:universal-upper-bound} shows that no admissible dynamic policy can surpass the static PF welfare benchmark \(V^{\mathrm{PF}}(C)\) in the long run, at any finite station size.

\begin{theorem}[Upper bound on welfare under any admissible policy]
\label{thm:universal-upper-bound}
Under Assumption~\ref{ass:primitives} and strict overload \(\rho>1\), for every \(n\in\mathbb N\), every admissible finite initial population, every \(H>0\), and every admissible policy \(\pi\) in system \(n\),
\begin{equation}
 J_{n,H}(\pi)\le V^{\mathrm{PF}}(C)+
                       \frac{\eta^\star C t_{\max}}{H}.
 \label{eq:finite-horizon-upper-bound}
\end{equation}
In particular,
\(\limsup_{H\to\infty}J_{n,H}(\pi)\le V^{\mathrm{PF}}(C)\).
Taking the supremum over all admissible policies in system \(n\) gives
\begin{equation}
 \sup_{\pi}J_n(\pi)\le V^{\mathrm{PF}}(C).
 \label{eq:universal-upper-bound}
\end{equation}
\end{theorem}

The economic intuition behind Theorem~\ref{thm:universal-upper-bound} follows from how the shadow price \(\eta^\star\) values capacity in Section~\ref{subsec:pf-benchmark}. For each EV type with a PF target below one, the marginal weighted logarithmic utility per unit of work at the target equals \(\eta^\star\). For types with a PF target of one, this marginal utility is at least \(\eta^\star\), and target work already equals requested work. By concavity of the logarithm, no reallocation across EVs arriving in \((0,H]\) can raise total weighted utility above the target level by more than \(\eta^\star\) times the net extra work delivered above their total target work. In expectation, these arrivals have total target work \(nCH\) and all depart by \(H+t_{\max}\), so only the station capacity available during \((H,H+t_{\max}]\) can supply net extra work. That contribution is at most \(\eta^\star Ct_{\max}/H\) per unit of \(nH\) and vanishes as \(H\to\infty\), and the same bound holds for any admissible finite initial population because initially parked EVs draw from the same capacity budget.

Because this argument relies only on the aggregate capacity budget over \([0,H+t_{\max}]\) and never uses nonanticipativity, even an offline scheduler knowing all future arrivals and EV types cannot surpass \(V^{\mathrm{PF}}(C)\) in the long run. Forecasting individual arrivals therefore cannot raise long-run welfare beyond the pooled-capacity benchmark. Instead, the operational task is to prevent instantaneous limits and exogenous departures from wasting capacity or misallocating service relative to the PF targets.

\paragraph{Performance measures.}
We evaluate any admissible policy \(\pi\) in system \(n\) against the static PF welfare benchmark using two measures. For \(n\in\mathbb N\) and \(H>0\), the \emph{mean absolute deviation from PF targets} is
\begin{equation}
 \mathcal E_{n,H}(\pi)
 =\frac{1}{n\lambda H}\E\!\left[
   \sum_{i:\,0<a_i^n\le H}
   \abs{X_i^{n,\pi}-x^{\mathrm{PF}}(Z_i^n)}\right],
 \label{eq:cohort-target-deviation}
\end{equation}
where \(n\lambda H\) is the expected number of arrivals, and its long-run value is \(\limsup_{H\to\infty}\mathcal E_{n,H}(\pi)\). Our second measure is the \emph{long-run welfare gap} \(V^{\mathrm{PF}}(C)-J_n(\pi)\). For any admissible policy \(\pi\) with finite welfare, this gap bounds the potential gain from switching to any admissible policy \(\tilde\pi\) in system \(n\). By Theorem~\ref{thm:universal-upper-bound},
\begin{equation}
 0\le \sup_{\tilde\pi}J_n(\tilde\pi)-J_n(\pi)
 \le V^{\mathrm{PF}}(C)-J_n(\pi).
 \label{eq:policy-optimality-gap}
\end{equation}
A dynamic policy is asymptotically optimal if its long-run welfare gap vanishes as \(n\to\infty\), and it attains the static allocation asymptotically if its long-run mean absolute deviation from PF targets also vanishes. In Sections~\ref{sec:target-rate} and~\ref{sec:ualr-analysis}, we construct admissible policies that drive both measures to zero at rate \(O(n^{-1/2})\).

\section{Achieving the Benchmark with Immediate Rate Sharing}
\label{sec:target-rate}

We first study TRP, which uses the shadow price
\(\eta^\star\) to spread target work evenly over each stay and shows that
the static PF welfare benchmark is asymptotically tight. We then study
WPS, which divides each EV's fairness weight
by its parking duration to form a fixed rate weight. WPS is
work-conserving and achieves the same \(O(n^{-1/2})\) convergence
without requiring \(\eta^\star\).

\subsection{The Target Rate Policy}
\label{subsec:target-rate-definition}

When the operator knows the shadow price of capacity \(\eta^\star\), each arriving EV of type \(z=(b,\vartheta,w)\) has a known target work \(b\,x^{\mathrm{PF}}(z)=\min\{b,w/\eta^\star\}\). The most direct way to deliver this work over the EV's stay is to spread it evenly across the parking duration \(\vartheta\), yielding the \emph{target charging rate}
\begin{equation}
 v(z)=\frac{b\,x^{\mathrm{PF}}(z)}{\vartheta}
     =\frac{\min\{b,w/\eta^\star\}}{\vartheta}.
 \label{eq:target-charging-rate}
\end{equation}
Individual feasibility guarantees \(0<v(z)\le1\). Define the aggregate target load \(L^n(t)\) of all parked EVs and the scaling factor \(h^n(t)\) by
\begin{equation}
 L^n(t)=\sum_{i\in\mathcal B^n(t)}v(Z_i^n),\qquad
 h^n(t)=
 \begin{cases}
 \min\{1,nC/L^n(t)\},&L^n(t)>0,\\
 1,&L^n(t)=0.
 \end{cases}
 \label{eq:target-load-and-factor}
\end{equation}
The \emph{Target Rate Policy}, denoted by \(\pi^{\mathrm{TRP}}\), allocates
\begin{equation}
 u_i^{n,\mathrm{TRP}}(t)
 =\mathbf1_{\{i\in\mathcal B^n(t)\}}\,v(Z_i^n)\,h^n(t).
 \label{eq:target-rate-policy}
\end{equation}

\begin{proposition}[Properties of TRP]
\label{prop:target-rate-feasibility}
Under Assumption~\ref{ass:primitives} and strict overload \(\rho>1\), the Target Rate Policy is admissible for every \(n\in\mathbb N\).
For every arriving EV,
\begin{equation}
 0<X_i^{n,\mathrm{TRP}}\le x^{\mathrm{PF}}(Z_i^n)\le1,
 \qquad
 \frac{X_i^{n,\mathrm{TRP}}}{x^{\mathrm{PF}}(Z_i^n)}
 =\frac1{T_i^n}\int_{a_i^n}^{d_i^n}h^n(t)\,dt.
 \label{eq:target-outcome-ratio}
\end{equation}
No EV completes charging before its physical departure.
\end{proposition}

Proposition~\ref{prop:target-rate-feasibility} highlights the simplicity of pacing each EV evenly across its stay. By scaling all parked EVs' target charging rates down together during surges, TRP shares temporary congestion uniformly, requires no tracking of residual work once \(v(Z_i^n)\) is set at arrival, and ensures strictly positive service for every vehicle. Because charging rates never exceed \(v(Z_i^n)\), however, no EV finishes early or surpasses its PF target.

To bound the congestion faced by an arriving EV, define
\begin{equation}
 M_2=\lambda\E_F[T\,v(Z)^2],\qquad
 \varepsilon_n=\frac{\sqrt{nM_2}+1}{nC}.
 \label{eq:target-error-constant}
\end{equation}
For an initially empty station, the aggregate target load from the
other EVs has mean at most \(nC\) and variance at most \(nM_2\).
Both bounds hold with equality once \(t\ge t_{\max}\). The term
\(\sqrt{nM_2}\) bounds the standard deviation of this load, and the
additional unit bounds the arriving EV's own target charging rate.

\begin{theorem}[Convergence to PF targets and asymptotic optimality of TRP]
\label{thm:target-rate-optimality}
Under Assumption~\ref{ass:primitives} and strict overload \(\rho>1\), starting from an empty station, TRP satisfies the bounds below.
\begin{itemize}
  \item[(i)] The long-run mean absolute
  deviation of terminal service fractions from their PF targets converges
  to zero as \(n\to\infty\).
  For every \(n\in\mathbb N\) and \(H>0\),
  \begin{equation}
  \mathcal E_{n,H}(\pi^{\mathrm{TRP}})\le\varepsilon_n=O(n^{-1/2}).
  \label{eq:target-cohort-error-bound}
  \end{equation}
  \item[(ii)] TRP is asymptotically optimal
  among admissible policies for long-run weighted logarithmic welfare.
  For every \(n\in\mathbb N\),
  \begin{equation}
  0\le V^{\mathrm{PF}}(C)-J_n(\pi^{\mathrm{TRP}})
  \le\lambda w_{\max}\varepsilon_n=O(n^{-1/2}).
  \label{eq:target-welfare-gap}
  \end{equation}
  For arrivals in \((0,H]\), the same nonnegative bound \(0\le V^{\mathrm{PF}}(C)-J_{n,H}(\pi^{\mathrm{TRP}})\le \lambda w_{\max}\varepsilon_n=O(n^{-1/2})\) holds uniformly over \(H>0\).
\end{itemize}
\end{theorem}

Combined with Theorem~\ref{thm:universal-upper-bound} and \eqref{eq:policy-optimality-gap}, Theorem~\ref{thm:target-rate-optimality} establishes that \(V^{\mathrm{PF}}(C)\) is asymptotically tight. Even without energy storage and with hard departure deadlines, overlapping stays smooth demand when each EV spreads its target work evenly across its stay. Aggregate target load concentrates around \(nC\) with \(O(n^{-1/2})\) relative fluctuations, and continuous throttling prevents zero-service outcomes, allowing average congestion fluctuations to bound both target deviations and the welfare gap directly.

In practice, however, TRP suffers from two operational limitations. First, capping each EV's rate at \(v(Z_i^n)\) leaves capacity idle whenever temporary arrival lulls push \(L^n(t)\) below \(nC\), even while parked EVs still have positive residual work. Second, computing \(v(Z_i^n)\) requires knowing the shadow price \(\eta^\star\), and hence the arrival rate \(\lambda\) and joint type distribution \(F\). We next resolve both limitations with a simple work-conserving rate-sharing rule.

\subsection{Weighted Processor Sharing}
\label{subsec:wps}

In TRP's target charging rate \eqref{eq:target-charging-rate}, \(\eta^\star\) both truncates target work against \(B_i^n\) at arrival and scales the ratio \(W_i^n/T_i^n\) by the common factor \(1/\eta^\star\). Real-time execution handles both without knowing \(\eta^\star\). Letting each EV charge until completion enforces the request limit \(B_i^n\) automatically, and replacing the fixed unknown factor \(1/\eta^\star\) with a real-time capacity-clearing multiplier eliminates idle capacity. Motivated by this observation, we define each EV's \emph{rate weight} at arrival by
\begin{equation}
 q_i^n=\frac{W_i^n}{T_i^n}
 \label{eq:wps-weight}
\end{equation}
and keep it fixed throughout the stay. Weighted Processor Sharing,
denoted by \(\pi^{\mathrm{WPS}}\), assigns zero rate to inactive EVs and
sets the rates of active EVs \(i\in\mathcal A^{n,\mathrm{WPS}}(t)\) by
\begin{align}
 u_i^{n,\mathrm{WPS}}(t)
 &=\min\{1,\alpha^n(t)q_i^n\},
 \qquad i\in\mathcal A^{n,\mathrm{WPS}}(t),\label{eq:wps-policy}\\
 \sum_{i\in\mathcal A^{n,\mathrm{WPS}}(t)}u_i^{n,\mathrm{WPS}}(t)
 &=\min\{nC,\lvert\mathcal A^{n,\mathrm{WPS}}(t)\rvert\}.
 \label{eq:wps-clearing}
\end{align}
Whenever at most \(nC\) EVs are active, we set \(\alpha^n(t)=+\infty\) and
charge every active EV at rate one. Otherwise, \eqref{eq:wps-clearing}
uniquely determines the capacity-clearing multiplier \(\alpha^n(t)\). In
operation, WPS uses only the rate weights, station capacity, and changes in
the active set, without estimating \(\lambda\), \(F\), or \(\eta^\star\).

\begin{proposition}[Properties of WPS]
\label{prop:wps-properties}
WPS is admissible, well-defined, and work-conserving.
\end{proposition}

Because each EV's rate weight is fixed at arrival, WPS keeps charging rates
constant between arrivals, charging completions, and physical departures,
requiring updates only at discrete events. When no individual rate cap
binds, \eqref{eq:wps-policy}--\eqref{eq:wps-clearing} divides station
capacity in proportion to active EVs' rate weights, as in discriminatory
processor sharing \citep{verloop2011heavy}. Structurally, the duration
adjustment \(q_i^n=W_i^n/T_i^n\) bridges proportional fairness in
instantaneous rates and proportional fairness at departure. At every
instant, WPS maximizes the weighted logarithmic utility of active EVs'
instantaneous charging rates using the duration-adjusted weights
\(W_i^n/T_i^n\) rather than the departure weights \(W_i^n\), compensating
for the different stay lengths over which vehicles accumulate energy. The
four rules in Table~\ref{tab:weight-special-cases} illustrate this
adjustment. Under duration weights (\(W=T\)), every EV has rate weight one,
so WPS coincides with the equal-rate Processor Sharing (PS) rule studied by
\citet{aveklouris2019bounds} and reveals that PS implicitly targets
duration-weighted PF at departure. Under equal weights (\(W=1\)), shorter
stays receive larger rate weights and larger instantaneous power shares.
Whenever \(W_i^n\) does not depend on requested work, WPS needs only each
arriving EV's parking duration and its completion or departure events,
without requiring requested work at arrival. Under request weights
(\(W=B\)) or priority weights (\(W=B\Omega\)), the rate weight is
proportional to the initial average rate needed for full service.

For the performance bounds, consider a reference system that fixes
the multiplier at \(1/\eta^\star\), so an active EV of type
\(z=(b,\vartheta,w)\) charges at rate
\(r(z)=\min\{1,w/(\eta^\star\vartheta)\}\). Define
\begin{equation}
 C_r=\lambda\E_F[r(Z)B x^{\mathrm{PF}}(Z)],
 \qquad
 \delta=\min\left\{1,\frac{w_{\min}}{\eta^\star b_{\max}},
        \frac{C b_{\min} w_{\min}}{2\bigl(1+(e-1)\lambda t_{\max}\bigr) b_{\max} w_{\max}}\right\}.
 \label{eq:wps-constants}
\end{equation}
Here \(C_r\le C\) by \eqref{eq:eta-capacity-equation}, and \(\delta>0\)
is a lower bound on every PF target.

\begin{theorem}[Convergence to PF targets and asymptotic optimality of WPS]
\label{thm:wps-optimality}
Under Assumption~\ref{ass:primitives} and strict overload \(\rho>1\),
starting from an empty station, WPS satisfies the following bounds.
\begin{itemize}
 \item[(i)] The long-run mean absolute deviation of terminal service
 fractions from their PF targets converges to zero as \(n\to\infty\).
 For every \(n\in\mathbb N\) and \(H>0\),
 \begin{equation}
  \mathcal E_{n,H}(\pi^{\mathrm{WPS}})
  \le\frac{Ct_{\max}}{\lambda b_{\min}H}
      +\frac{1+t_{\max}/H}{\lambda b_{\min}}\sqrt{\frac{C_r}{n}}
  =O(n^{-1/2}+H^{-1}).
  \label{eq:wps-error-bound}
 \end{equation}
 \item[(ii)] WPS attains the static PF welfare benchmark asymptotically
 and is therefore asymptotically optimal among admissible policies.
 For every \(n\in\mathbb N\),
 \begin{equation}
  0\le V^{\mathrm{PF}}(C)-J_n(\pi^{\mathrm{WPS}})
  \le\frac{w_{\max}}{b_{\min}\delta}\sqrt{\frac{C_r}{n}}
      +\lambda w_{\max}e^{-n}=O(n^{-1/2}).
  \label{eq:wps-welfare-gap}
 \end{equation}
 For the same \(n\) and every \(H>0\), the absolute difference in welfare satisfies
 \begin{equation}
  \abs{J_{n,H}(\pi^{\mathrm{WPS}})-V^{\mathrm{PF}}(C)}
  \le\frac{w_{\max}}{b_{\min}\delta}
     \left[\frac{Ct_{\max}}H+
     \left(1+\frac{t_{\max}}H\right)\sqrt{\frac{C_r}{n}}\right]
      +\lambda w_{\max}e^{-n}=O(n^{-1/2}+H^{-1}).
  \label{eq:wps-window-welfare}
 \end{equation}
\end{itemize}
\end{theorem}

Theorem~\ref{thm:wps-optimality} shows that WPS matches TRP's
\(O(n^{-1/2})\) convergence and asymptotic welfare optimality while
using all station capacity whenever at least \(nC\) EVs are active.
The proof couples the actual station with a
decoupled reference system facing the same arrivals and types under a fixed
multiplier \(1/\eta^\star\). There, each EV of type \(z=(b,\vartheta,w)\)
charges at rate \(r(z)=\min\{1,w/(\eta^\star\vartheta)\}\) until completion
or departure, delivering
\(\min\{b,\vartheta r(z)\}=\min\{b,w/\eta^\star\}\) units of work (its
exact target work, since \(b\le\vartheta\)). Summing these reference rates
over parked EVs defines a reference capacity with mean \(nC\) for
\(t\ge t_{\max}\) and variance at most \(nC_r\). Because a larger multiplier
gives any parked EV with less delivered work at least its reference rate
unless it has already finished in the other system, the sum of absolute
differences in residual work across all EVs grows no faster than the
instantaneous capacity mismatch, yielding \eqref{eq:wps-error-bound}. To
pass to logarithmic welfare, note that because WPS gives every active EV a
strictly positive rate, a service fraction falls below \(\delta\) only when
unusually many overlapping arrivals compete during the stay. Under Poisson
arrivals, that surge probability decays exponentially in \(n\), bounding the
expected tail contribution by \(\lambda w_{\max}e^{-n}\) in
\eqref{eq:wps-welfare-gap}--\eqref{eq:wps-window-welfare}.

WPS shares power among all active EVs using rate weights fixed at arrival.
Returning to 
Example~\ref{ex:rate-vs-departure}, where EV~1 requests one hour over a
one-hour stay and EV~2 requests two hours over a two-hour stay with equal
weights and \(C=1\), both arrive with zero initial slack while EV~2 remains
parked for another hour after EV~1 leaves. Fixing rate weights at \(1\) and
\(1/2\), WPS assigns rates \(2/3\) and \(1/3\) during the first hour and
rate one to EV~2 during the second, yielding terminal service fractions
\((2/3,2/3)\). This improves upon the \((1/2,3/4)\) outcome under unweighted
instantaneous PF, yet diverting one third of first-hour power to EV~2
prevents WPS from reaching the unique departure PF allocation \((1,1/2)\).
Attaining that allocation on a finite sample path requires letting
lower-priority active EVs wait at rate zero. 
More generally, current charging decisions affect which EVs remain active
and thus how much capacity the station can use later.

Under strict overload, however,
naive priority rules fail. Ranking by fixed arrival-based weights lets newly
arriving higher-weight EVs preempt lower-weight vehicles until they depart
with zero service, and ranking by slack \(\tau_i(t)-\sigma_i^\pi(t)\)
causes any EV whose slack turns negative to retain negative slack even at
full power and permanently outrank every EV with nonnegative slack.
Rather than replacing rate sharing, Section~\ref{sec:ualr-analysis} develops a classical dynamic-priority counterpart, showing how to let some active EVs wait at rate zero while retaining WPS's \(O(n^{-1/2})\) convergence to PF targets and asymptotic welfare optimality.

\section{Dynamic Priority Scheduling: The Fairness Index Policy}
\label{sec:ualr-analysis}

This section introduces the Fairness Index Policy, a state-dependent policy that updates each active EV's priority dynamically from its residual work, remaining parking time, and weight per unit of requested work \(W_i^n/B_i^n\). Section~\ref{subsec:ualr} defines the index, explains why it naturally produces the static PF targets against a fixed cutoff, and specifies the tie rule that makes FIP well-defined. Section~\ref{subsec:ualr-departure-pf} then establishes \(O(n^{-1/2})\) convergence to PF targets and asymptotic welfare optimality.

\subsection{The Fairness Index Policy}
\label{subsec:ualr}

Under FIP, denoted by \(\pi^{\mathrm{FIP}}\), define the \emph{fairness index} of each active EV \(i\in\mathcal A^{n,\mathrm{FIP}}(t)\) by
\begin{equation}
 I_i^{n,\mathrm{FIP}}(t)=\frac{W_i^n}{\tau_i^n(t)}\frac{\sigma_i^{n,\mathrm{FIP}}(t)}{B_i^n}
           =\frac{W_i^n}{B_i^n}\frac{\sigma_i^{n,\mathrm{FIP}}(t)}{\tau_i^n(t)}.
 \label{eq:ualr-index}
\end{equation}
An EV with a higher index has higher priority. The fairness index measures the weighted fraction of the request still unmet per unit of remaining parking time. Equivalently, it is the product of the fairness weight per unit of requested work, \(W_i^n/B_i^n\), and the average charging rate required to complete the request by departure, \(\sigma_i^{n,\mathrm{FIP}}(t)/\tau_i^n(t)\). If this required rate exceeds one, even continuous charging at full power cannot complete the request. In the special case \(W_i^n=B_i^n\), the index reduces to \(\sigma_i^{n,\mathrm{FIP}}(t)/\tau_i^n(t)\), recovering the priority order of the least-laxity-ratio rule in \citet{zeballos2019proportional}.

At arrival (\(t=a_i^n\)), residual work equals \(B_i^n\) and remaining parking time equals \(T_i^n\), so the initial fairness index coincides with the WPS rate weight, \(I_i^{n,\mathrm{FIP}}(a_i^n)=W_i^n/T_i^n=q_i^n\). During the stay, \eqref{eq:ualr-index} updates this initial weight dynamically by the ratio of the unmet request fraction to the remaining fraction of the stay,
\[
 I_i^{n,\mathrm{FIP}}(t)=\frac{W_i^n}{T_i^n}\,\frac{\sigma_i^{n,\mathrm{FIP}}(t)/B_i^n}{\tau_i^n(t)/T_i^n}.
\]
Because remaining parking time enters the denominator, waiting at rate zero causes the index to grow without bound as departure approaches. Returning to Example~\ref{ex:rate-vs-departure}, where \((B_1,T_1,W_1)=(1,1,1)\) and \((B_2,T_2,W_2)=(2,2,1)\) share capacity \(C=1\), the two EVs start with \(I_1(0)=1>1/2=I_2(0)\). While EV~1 charges at rate one and EV~2 waits on \([0,1)\), their indices evolve as \(I_1(t)=(1-t)/(1-t)=1\) and \(I_2(t)=1/(2-t)<1\) for all \(t\in[0,1)\). Although EV~2 enters negative slack immediately upon waiting, its index remains strictly below EV~1's until EV~1 completes charging at \(t=1\). FIP therefore devotes full capacity to EV~1 on \([0,1)\) and then serves EV~2 at rate one on \([1,2)\), recovering the unique departure PF allocation \((1,1/2)\) without knowing that no further EVs will arrive.

To see why this index is useful, consider one EV of type \((B,T,W)\) facing a fixed cutoff \(\eta>0\). Suppose it charges at rate one when \(I>\eta\) and waits when \(I<\eta\). In the \((\tau,\sigma)\) plane, illustrated in Figure~\ref{fig:fip-fixed-cutoff}, \(I=\eta\) corresponds to the line \(\sigma=(\eta B/W)\tau\). Since \(\tau\) decreases at rate one, keeping the index at \(\eta\) requires a charging rate of \(\eta B/W\). Whether this rate is feasible determines how much work the EV receives.
\begin{itemize}
\item \emph{If \(W/\eta<B\)}, the required rate exceeds one. The EV arrives with \(I=W/T\le W/B<\eta\) and waits until \(\tau=W/\eta\). From then on, even at rate one, residual work decreases more slowly than \((\eta B/W)\tau\). The index therefore stays above the cutoff for the rest of the parking interval. The EV receives \(W/\eta\) units of work.
\item \emph{If \(W/\eta\ge B\)}, the required rate is feasible. When \(T\ge W/\eta\), the EV waits until \(\tau=W/\eta\). When \(T<W/\eta\), it charges at rate one until its residual work reaches \((\eta B/W)\tau\). In either case, it charges at rate \(\eta B/W\) for any remaining time and completes its request at departure. If \(T=B<W/\eta\), it charges at rate one throughout its stay and reaches the line only at departure.
\end{itemize}
Thus an EV facing a fixed cutoff \(\eta\) receives \(\min\{B,W/\eta\}\) units of work automatically, without being classified in advance into full or partial service. Choosing \(\eta=\eta^\star\) reproduces the exact target work in Proposition~\ref{prop:pf-solution} for every EV type. At the actual station, total capacity is fixed rather than the cutoff, so competition among active EVs determines an endogenous cutoff \(\eta^{n,\mathrm{FIP}}(t)\) that serves as a real-time priority threshold.

\begin{figure}[!htbp]
\definecolor{fipblue}{RGB}{15,76,129}
\definecolor{fipamber}{RGB}{217,119,6}
\definecolor{fipslate}{RGB}{100,116,139}
\FIGURE
{\centering
\begin{tikzpicture}[
  >=Stealth,
  axis/.style={->, thick, black!80},
  cutoff/.style={thick, fipslate, dashed},
  guide/.style={thin, fipslate!70, densely dotted},
  pathblue/.style={very thick, fipblue},
  pathamber/.style={very thick, fipamber},
  midarrow/.style={postaction={decorate},
    decoration={markings, mark=at position 0.52 with {\arrow{Stealth[length=5pt,width=4pt]}}}},
  lbl/.style={font=\scriptsize},
  paneltitle/.style={font=\footnotesize\bfseries}
]
\begin{scope}[xshift=0cm]
  \node[paneltitle] at (2.4, 4.28) {(a) Partial service (\(W/\eta < B\))};
  \fill[fipblue!7] (0,0) -- (2.05, 3.46) -- (0, 3.46) -- cycle;
  \draw[axis] (0,0) -- (4.85,0);
  \node[lbl] at (2.42, -0.62) {Remaining parking time \(\tau\)};
  \draw[axis] (0,0) -- (0,3.58) node[above, lbl] {Residual work \(\sigma\)};
  \draw[cutoff] (0,0) -- (2.05, 3.46);
  \node[lbl, fipslate!90!black, right, align=left] at (2.04, 3.28) {\(\sigma = (\eta B/W)\tau\)\\[-1pt]{\tiny (slope \(> 1\))}};
  \node[lbl, fipblue!85!black] at (0.68, 3.12) {\(I > \eta\)};
  \node[lbl, black!65] at (3.72, 1.00) {\(I < \eta\)};
  \draw[guide] (0, 2.7) -- (1.6, 2.7);
  \draw[guide] (1.6, 0) -- (1.6, 2.7);
  \draw[guide] (4.2, 0) -- (4.2, 2.7);
  \draw (1.6, 0.06) -- (1.6, -0.06) node[below, lbl] {\(W/\eta\)};
  \draw (4.2, 0.06) -- (4.2, -0.06) node[below, lbl] {\(T\)};
  \draw (0.06, 2.7) -- (-0.06, 2.7) node[left, lbl] {\(B\)};
  \draw (0.06, 1.1) -- (-0.06, 1.1) node[left, lbl] {\(B - W/\eta\)};
  \node[lbl, below left] at (0,0) {\(0\)};
  \draw[pathblue, midarrow] (4.2, 2.7) -- (1.6, 2.7);
  \draw[pathblue, midarrow] (1.6, 2.7) -- (0, 1.1);
  \node[lbl, fipblue, above] at (3.22, 2.74) {\(u = 0\)};
  \node[lbl, fipblue, above left] at (0.85, 1.94) {\(u = 1\)};
  \fill[fipblue] (4.2, 2.7) circle (2.1pt);
  \node[lbl, above] at (4.2, 2.76) {\((T, B)\)};
  \fill[white] (1.6, 2.7) circle (2.1pt);
  \draw[thick, fipblue] (1.6, 2.7) circle (2.1pt);
  \fill[fipblue] (0, 1.1) circle (2.1pt);
  \draw[decorate, decoration={brace, amplitude=3.5pt, mirror}, thin, fipblue] (-0.12, 2.62) -- (-0.12, 1.18)
    node[midway, left=4pt, lbl, fipblue, align=right] {delivered\\[-1pt]\(W/\eta\)};
  \draw[->, thin, black!55] (4.45, 0.36) -- (3.55, 0.36) node[midway, above, font=\tiny, black!65] {time};
\end{scope}
\begin{scope}[xshift=7.45cm]
  \node[paneltitle] at (2.4, 4.28) {(b) Full service (\(W/\eta \ge B\))};
  \fill[fipblue!7] (0,0) -- (4.55, 2.9575) -- (4.55, 3.46) -- (0, 3.46) -- cycle;
  \draw[axis] (0,0) -- (4.85,0);
  \node[lbl] at (2.42, -0.62) {Remaining parking time \(\tau\)};
  \draw[axis] (0,0) -- (0,3.58) node[above, lbl] {Residual work \(\sigma\)};
  \draw[cutoff] (0,0) -- (4.55, 2.9575);
  \node[lbl, fipslate!90!black, above left, align=right] at (4.65, 2.96) {\(\sigma = (\eta B/W)\tau\)\\[-1pt]{\tiny (slope \(\le 1\))}};
  \node[lbl, fipblue!85!black] at (0.68, 3.12) {\(I > \eta\)};
  \node[lbl, black!65] at (4.18, 0.88) {\(I < \eta\)};
  \draw[guide] (0, 1.95) -- (2.30, 1.95);
  \draw[guide] (3.0, 0) -- (3.0, 1.95);
  \draw (3.0, 0.06) -- (3.0, -0.06) node[below, lbl] {\(W/\eta\)};
  \draw (0.06, 1.95) -- (-0.06, 1.95) node[left, lbl] {\(B\)};
  \node[lbl, below left] at (0,0) {\(0\)};
  \draw[pathblue, midarrow] (4.55, 1.95) -- (3.0, 1.95);
  \draw[pathblue, midarrow] (3.0, 1.95) -- (1.0, 0.65);
  \draw[pathblue, midarrow] (1.0, 0.65) -- (0, 0);
  \node[lbl, fipblue, above] at (3.86, 1.99) {\(u = 0\)};
  \path (1.0, 0.65) -- (3.0, 1.95) node[pos=0.68, sloped, below=1pt, font=\tiny, fipblue] {\(u = \eta B/W\)};
  \draw[pathamber, midarrow] (2.30, 1.95) -- (1.0, 0.65);
  \draw[pathamber, dashed, very thick] (1.0, 0.65) -- (0, 0);
  \node[lbl, fipamber!90!black, above left] at (1.68, 1.32) {\(u = 1\)};
  \fill[fipblue] (4.55, 1.95) circle (2.1pt);
  \node[lbl, fipblue, below] at (4.76, 1.86) {\(T > W/\eta\)};
  \fill[white] (3.0, 1.95) circle (2.1pt);
  \draw[thick, fipblue] (3.0, 1.95) circle (2.1pt);
  \fill[fipamber] (2.30, 1.95) circle (2.1pt);
  \node[lbl, fipamber!90!black, above] at (2.05, 2.03) {\(B < T < W/\eta\)};
  \fill[white] (1.0, 0.65) circle (2.1pt);
  \draw[thick, fipamber] (1.0, 0.65) circle (2.1pt);
  \fill[fipblue] (0, 0) circle (2.1pt);
  \draw[decorate, decoration={brace, amplitude=3.5pt, mirror}, thin, fipblue] (-0.12, 1.87) -- (-0.12, 0.08)
    node[midway, left=4pt, lbl, fipblue, align=right] {delivered\\[-1pt]\(B\)};
  \draw[->, thin, black!55] (4.45, 0.36) -- (3.55, 0.36) node[midway, above, font=\tiny, black!65] {time};
\end{scope}
\end{tikzpicture}}
{Evolution of residual work \(\sigma\) and remaining parking time \(\tau\) against a fixed cutoff \(\eta\)
\label{fig:fip-fixed-cutoff}}
{Residual work \(\sigma\) versus remaining parking time \(\tau\) (decreasing from right to left) for a single EV facing a fixed cutoff \(\eta\) under partial service (panel~a) and full service (panel~b).}
\end{figure}

In system \(n\), FIP assigns zero rate to inactive EVs. When \(\abs{\mathcal A^{n,\mathrm{FIP}}(t)}\le nC\), FIP charges every active EV at rate one and sets \(\eta^{n,\mathrm{FIP}}(t)=0\). When \(\abs{\mathcal A^{n,\mathrm{FIP}}(t)}>nC\), FIP selects a cutoff \(\eta^{n,\mathrm{FIP}}(t)>0\), so that for \(i\in\mathcal A^{n,\mathrm{FIP}}(t)\),
\begin{equation}
 u_i^{n,\mathrm{FIP}}(t)=
 \begin{cases}
  1,&I_i^{n,\mathrm{FIP}}(t)>\eta^{n,\mathrm{FIP}}(t),\\
  0,&I_i^{n,\mathrm{FIP}}(t)<\eta^{n,\mathrm{FIP}}(t),
 \end{cases}
 \qquad
 0\le u_i^{n,\mathrm{FIP}}(t)\le1,\quad
 \sum_{i\in\mathcal A^{n,\mathrm{FIP}}(t)}u_i^{n,\mathrm{FIP}}(t)=nC.
 \label{eq:ualr-priority-constraints}
\end{equation}
The residual dynamics \eqref{eq:residual-dynamics} and priority rule \eqref{eq:ualr-priority-constraints} hold for almost every \(t\).

Several EVs can reach the same index at the cutoff, and \eqref{eq:ualr-priority-constraints} specifies only the total power they share. Differentiating \eqref{eq:ualr-index} using \eqref{eq:residual-dynamics} gives the time derivative of the index,
\begin{equation}
 \dot I_i^{n,\mathrm{FIP}}(t)
 =\frac{1}{\tau_i^n(t)}\left(I_i^{n,\mathrm{FIP}}(t)-\frac{W_i^n}{B_i^n}u_i^{n,\mathrm{FIP}}(t)\right).
 \label{eq:ualr-index-drift}
\end{equation}
Waiting raises the index, whereas charging lowers it only when \(u_i^{n,\mathrm{FIP}}(t)>\sigma_i^{n,\mathrm{FIP}}(t)/\tau_i^n(t)\); if \(\sigma_i^{n,\mathrm{FIP}}(t)>\tau_i^n(t)\), the index rises even at full power. As panel~(b) of Figure~\ref{fig:fip-fixed-cutoff} illustrates for a fixed cutoff, EVs approaching the cutoff from opposite sides can meet at the same index. At the actual station, several EVs can likewise meet at \(\eta^{n,\mathrm{FIP}}(t)\) and remain tied over a positive time interval even as the cutoff evolves, in which case their indices share the same derivative almost everywhere on that interval. Setting \(\dot I_i^{n,\mathrm{FIP}}(t)=s_t^n\) in \eqref{eq:ualr-index-drift} for \(I_i^{n,\mathrm{FIP}}(t)=\eta^{n,\mathrm{FIP}}(t)\) yields \(u_i^{n,\mathrm{FIP}}(t)=(B_i^n/W_i^n)(\eta^{n,\mathrm{FIP}}(t)-\tau_i^n(t)s_t^n)\), which generally differs across tied EVs whenever their remaining parking times or ratios \(W_i^n/B_i^n\) differ. Equal indices alone therefore do not call for equal charging rates.

When \(\abs{\mathcal A^{n,\mathrm{FIP}}(t)}>nC\), let \(G_t^n=\{i\in\mathcal A^{n,\mathrm{FIP}}(t):I_i^{n,\mathrm{FIP}}(t)=\eta^{n,\mathrm{FIP}}(t)\}\) be the EVs tied at the cutoff and \(R_t^n=nC-\lvert\{i\in\mathcal A^{n,\mathrm{FIP}}(t):I_i^{n,\mathrm{FIP}}(t)>\eta^{n,\mathrm{FIP}}(t)\}\rvert\) be the remaining capacity they share. Because charger limits may prevent all tied EVs from maintaining the same index derivative, FIP clips the implied charging rates to \([0,1]\) and selects a scalar \(s_t^n\in\mathbb R\) to exhaust the remaining capacity:
\begin{equation}
 u_i^{n,\mathrm{FIP}}(t)=
 \min\biggl\{1,\max\Bigl\{0,
   \frac{B_i^n}{W_i^n}\bigl(\eta^{n,\mathrm{FIP}}(t)-\tau_i^n(t)s_t^n\bigr)
 \Bigr\}\biggr\}
 \quad(i\in G_t^n),
 \qquad \sum_{i\in G_t^n}u_i^{n,\mathrm{FIP}}(t)=R_t^n.
 \label{eq:ualr-clipped-tie}
\end{equation}
All tied EVs receiving rates strictly between zero and one then share the common index derivative \(s_t^n\). Because each rate in \eqref{eq:ualr-clipped-tie} is continuous and nonincreasing in \(s_t^n\) and ranges from one to zero, \eqref{eq:ualr-clipped-tie} uniquely determines the tied EVs' charging rates for every \(R_t^n\in[0,\abs{G_t^n}]\) via a one-dimensional search, as with WPS. 
Example~\ref{ex:ualr-tie} illustrates why equal splitting can immediately break a tie and how FIP allows tied EVs to continue sharing capacity.

\begin{example}[How the tie rule affects charging rates]
\label{ex:ualr-tie}
Consider two EVs arriving at \(t=0\) with \(Z_1=(1,3,1)\) and \(Z_2=(1,6,2)\), sharing capacity \(C=1\) with no further arrivals. Both start tied at \(I_1(0)=I_2(0)=1/3\), with \(W_1/B_1=1\) and \(W_2/B_2=2\). If remaining capacity were divided equally at \((1/2,1/2)\), EV~2's index would fall faster than EV~1's by \eqref{eq:ualr-index-drift}, immediately breaking the tie in favor of EV~1 rather than keeping both EVs sharing capacity.

By contrast, \eqref{eq:ualr-clipped-tie} assigns initial rates \((7/12,5/12)\), giving more power to EV~1 because its shorter remaining stay requires a larger charging rate for its index to decline at the same pace as EV~2's. Both EVs then remain tied with smoothly varying rates in \((0,1)\) until they finish charging together at \(t=2\).
\end{example}

Together, \eqref{eq:ualr-priority-constraints} and \eqref{eq:ualr-clipped-tie} define the policy \(\pi^{\mathrm{FIP}}\). Unlike TRP and WPS, where charging rates change only at discrete arrival, completion, and departure events, FIP updates priorities continuously from evolving residual work and remaining parking time. Whenever two EVs' indices cross, charging rates can jump discontinuously, and multiple EVs can remain tied over intervals of time. It is therefore not immediate that the priority and tie rules uniquely determine how the station evolves. Proposition~\ref{prop:fip-properties} resolves this question.

\begin{proposition}[Properties of FIP]
\label{prop:fip-properties}
FIP is admissible, well-defined, and work-conserving.
\end{proposition}

Specifically, given station capacity, a feasible finite initial state, locally finite arrival times, and EV types, FIP uniquely determines each EV's residual work at every time and its charging rate almost everywhere.

\subsection{Convergence to PF Targets and Asymptotic Optimality}
\label{subsec:ualr-departure-pf}

To account for the effect of very small terminal service fractions on logarithmic welfare under FIP, define
\begin{equation}
 x_0=\frac12\min\left\{
   \frac{b_{\min}}{b_{\max}},
   \frac{w_{\min}}{\eta^\star b_{\max}},
   \frac{C}{4e\lambda b_{\max}(1+2w_{\max}/w_{\min})}
 \right\},
 \qquad
 R_n^{\log}=\left(-\log x_0+\frac{2}{nC}\right)2^{-nC/2}.
 \label{eq:ualr-log-cutoff}
\end{equation}
The threshold \(x_0\) lies below every PF target. For \(nC\ge1\), \(R_n^{\log}\) bounds the expected contribution of service fractions below \(x_0\) to \(-\log X\) per arrival under FIP.

\begin{theorem}[Convergence to PF targets and asymptotic optimality of FIP]
\label{thm:ualr-optimality}
Under Assumption~\ref{ass:primitives} and strict overload \(\rho>1\), starting from an empty station, FIP satisfies the bounds below.
\begin{itemize}
  \item[(i)] The long-run mean absolute
  deviation of terminal service fractions from their PF targets converges
  to zero as \(n\to\infty\). For every \(n\in\mathbb N\) and \(H>0\),
  \begin{equation}
   \mathcal E_{n,H}(\pi^{\mathrm{FIP}})
   \le\frac{Ct_{\max}}{\lambda b_{\min}H}
         +\frac{1+t_{\max}/H}{\lambda b_{\min}}\sqrt{\frac Cn}
   =O(n^{-1/2}+H^{-1}).
   \label{eq:ualr-cohort-error-bound}
  \end{equation}
  \item[(ii)] FIP attains the static PF welfare benchmark asymptotically and is therefore asymptotically optimal among admissible policies.
  For every \(n\) with \(nC\ge1\),
  \begin{equation}
   0\le V^{\mathrm{PF}}(C)-J_n(\pi^{\mathrm{FIP}})
   \le\frac{w_{\max}}{b_{\min}x_0}\sqrt{\frac Cn}
                           +\lambda w_{\max}R_n^{\log}=O(n^{-1/2}).
   \label{eq:ualr-welfare-gap}
  \end{equation}
  For the same \(n\) and every \(H>0\), the absolute difference in welfare satisfies
  \[
    \abs{J_{n,H}(\pi^{\mathrm{FIP}})-V^{\mathrm{PF}}(C)}
    \le\frac{w_{\max}}{b_{\min}x_0}
       \left[\frac{Ct_{\max}}{H}
       +\left(1+\frac{t_{\max}}{H}\right)\sqrt{\frac Cn}\right]
       +\lambda w_{\max}R_n^{\log}=O(n^{-1/2}+H^{-1}).
  \]
\end{itemize}
\end{theorem}

Even though FIP concentrates power on higher-index EVs and lets lower-index active EVs wait at rate zero, Theorem~\ref{thm:ualr-optimality} shows that it achieves the same \(O(n^{-1/2})\) convergence to PF targets and asymptotic welfare optimality as WPS. Together, Theorems~\ref{thm:wps-optimality} and~\ref{thm:ualr-optimality} establish the same finite-scale convergence order for two classical, intuitive control paradigms: fixed-weight rate sharing under WPS and state-dependent dynamic priority under FIP. At a fixed traffic intensity, the long-run bound in \eqref{eq:ualr-cohort-error-bound} shrinks on the order of \((nC)^{-1/2}\) and the tail term \(R_n^{\log}\) decays exponentially in \(nC\), so finite-scale accuracy is governed directly by total station capacity \(nC\). Below we sketch the three-step proof of Theorem~\ref{thm:ualr-optimality}, highlighting the mechanisms behind FIP's real-time behavior. As developed in Section~\ref{sec:ec-comparison} of the electronic companion, the same reference-system comparison yields Theorem~\ref{thm:wps-optimality} for WPS when the capacity-clearing multiplier is fixed at \(1/\eta^\star\).

\paragraph{The reference system.}
Analyzing FIP directly at the actual station is challenging because active EVs compete for a fixed capacity \(nC\), causing the priority cutoff to fluctuate over time and coupling current charging rates with past congestion across vehicles. To decouple the vehicles, we compare the actual station with a reference system that faces the exact same arrival times and EV types, but holds the priority cutoff fixed at the static shadow price \(\eta^\star\) while letting total power vary to meet the resulting demand.

Fixing the cutoff at \(\eta^\star\) yields three properties that anchor the analysis. First, as shown in Section~\ref{subsec:ualr} and Figure~\ref{fig:fip-fixed-cutoff}, each EV's reference charging rate and residual work are deterministic functions of its own type and time since arrival, and every EV departs with its exact target work. Second, defining the reference capacity \(L_{\mathrm{ref}}^n(t)\) as the sum of these individual reference charging rates over all parked EVs makes the reference rates themselves satisfy FIP, including its tie rule. Both systems therefore apply the exact same FIP rule to the same arriving EVs and differ only in their instantaneous capacities, \(nC\) versus \(L_{\mathrm{ref}}^n(t)\). Third, because Poisson arrivals evolve independently in the reference system with individual rates in \([0,1]\), the reference capacity concentrates around \(nC\), with expectation equal to \(nC\) after the initial \(t_{\max}\) startup period and standard deviation at most \(\sqrt{nC}\) at all times.

\paragraph{From capacity differences to target deviations.}
Because both systems apply FIP to the same EVs, FIP's state-dependent priority order prevents discrepancies between them from compounding over time. Any parked EV that has received less work at the actual station than in the reference system carries more residual work and hence a higher fairness index at the actual station, whereas an EV that has received more work has a lower index. By serving higher indices first, FIP automatically prioritizes EVs that have received less work than in the reference system, so the sum of absolute differences in residual work across all EVs cannot increase when the two capacities agree, which also establishes uniqueness in Proposition~\ref{prop:fip-properties}, and grows no faster than the capacity difference \(\abs{nC-L_{\mathrm{ref}}^n(t)}\). Integrating up to \(H+t_{\max}\), when all EVs arriving in \((0,H]\) have departed with exact target work in the reference system, gives the sample-path bound
\begin{equation}
 \sum_{i:\,0<a_i^n\le H} B_i^n
   \abs{X_i^{n,\mathrm{FIP}}-x^{\mathrm{PF}}(Z_i^n)}
 \le \int_0^{H+t_{\max}}\abs{nC-L_{\mathrm{ref}}^n(t)}\,dt.
 \label{eq:ualr-pathwise-cohort-bound}
\end{equation}
Equation~\eqref{eq:ualr-pathwise-cohort-bound} shows that every unit of cumulative mismatch between fixed station capacity and reference capacity creates at most one unit of total absolute difference between work delivered by departure and target work across all departing EVs, counting both shortfalls and excesses. Taking expectations and normalizing by the expected arrival volume translates the \(\sqrt{nC}\) fluctuations of \(L_{\mathrm{ref}}^n(t)\) and the initial \(t_{\max}\) startup difference directly into part~\textup{(i)}.

\paragraph{From target deviations to welfare.}
Small average deviations from PF targets do not automatically imply high logarithmic welfare because FIP makes lower-priority EVs wait early on and \(\log X\) diverges to \(-\infty\) near zero. We therefore split terminal service fractions at the threshold \(x_0\), which lies strictly below every type's PF target. For outcomes of at least \(x_0\), the logarithm has bounded slope, so the deviation bound in part~\textup{(i)} directly controls the absolute difference in log utility and produces the leading \(O(n^{-1/2})\) term in \eqref{eq:ualr-welfare-gap}. Outcomes below \(x_0\) form a low-probability tail event. Because remaining parking time enters the denominator of the fairness index, an EV nearing departure with most of its request still unmet attains a very high index and can be denied full power near the end of its stay only if many other EVs physically depart within a narrow window around its departure time. Under Poisson arrivals, the probability of such near-departure bunching decays rapidly with station capacity \(nC\), bounding the contribution of outcomes below \(x_0\) by the exponentially small tail term \(\lambda w_{\max}R_n^{\log}\) in \eqref{eq:ualr-welfare-gap}.

\section{Numerical Experiments}
\label{sec:numerics}

In this section, we evaluate policy performance by simulation at finite-capacity stations. Section~\ref{subsec:exp-design} describes the experimental design and evaluation measures. Section~\ref{subsec:exp-stationary} examines how TRP, WPS, and FIP approach the static PF benchmark across station sizes under stationary overload. Section~\ref{subsec:exp-weights} compares these three policies with classical scheduling heuristics across the four weight rules in Table~\ref{tab:weight-special-cases}. Section~\ref{subsec:exp-time-varying} extends the comparison to a 24-hour cycle of time-varying arrival rates.

\subsection{Experimental Design}
\label{subsec:exp-design}

The baseline station has normalized capacity \(C=80\), arrival rate \(\lambda=160\), and a maximum rate of one per charger. To evaluate our policies under a bounded and correlated type distribution satisfying Assumption~\ref{ass:primitives}, arriving EVs are drawn from a two-class bounded uniform mixture. With probability \(0.6\), an EV represents a short-stay, light-demand session with requested work \(B\sim\mathrm{Unif}[0.2,0.8]\) and independent initial slack \(T-B\sim\mathrm{Unif}[0.5,2.5]\), and with probability \(0.4\), an EV represents a long-stay, heavy-demand session with \(B\sim\mathrm{Unif}[1.0,2.5]\) and independent initial slack \(T-B\sim\mathrm{Unif}[0.5,5.0]\). Overall, requested work and initial slack have means of one and two hours of full-power charging, respectively, so parking duration \(T=B+(T-B)\) has mean three hours and the baseline traffic intensity is \(\rho=\lambda\E_F[B]/C=2\). For the baseline priority weights, we adopt the fourth example in Table~\ref{tab:weight-special-cases}, setting \(W_i=B_i\Omega_i\), where \(\Omega_i\) is independent of \((B_i,T_i)\) and takes values \(0.5\), \(1\), and \(2\) with probabilities \(0.5\), \(0.3\), and \(0.2\). Under stationary overload, all EVs in a given priority class share the same PF target regardless of request size.

We simulate 50 independent replications at each station capacity. Within each replication, all evaluated policies face the same arrival times and EV types. Each run begins with a 48-hour warm-up followed by a 120-hour measurement period. All policies are simulated in exact continuous time by event-driven stepping, updating rates at arrivals, charging completions, physical departures, exact internal priority transitions for LLF and FIP, and half-hourly arrival-rate changes for TRP in Section~\ref{subsec:exp-time-varying}.

For any measurement window, let \(\mathcal C\) denote the set of EVs whose physical departures \(d_i=a_i+T_i\) fall in that window. An EV that completes charging before \(d_i\) remains parked and enters \(\mathcal C\) at \(d_i\) with \(X_i=1\), so we evaluate every policy on the same EVs, requests, and weights. We measure performance by the \emph{weighted geometric mean of terminal service fractions},
\begin{equation}
 G=\exp\!\left(
   \frac{\sum_{i\in\mathcal C}W_i\log X_i}
        {\sum_{i\in\mathcal C}W_i}
 \right).
 \label{eq:reg-geometric-metric}
\end{equation}
For a fixed set of EVs and weights, \(G\) preserves the exact ranking induced by weighted logarithmic utility while placing performance on the \([0,1]\) scale. To test convergence to the static PF targets directly, we compute the sample \emph{mean absolute deviation from PF targets},
\begin{equation}
 \hat{\mathcal E}=\frac{1}{\abs{\mathcal C}}\sum_{i\in\mathcal C}\abs{X_i-x^{\mathrm{PF}}(Z_i)},
 \label{eq:emp-mad}
\end{equation}
as the empirical counterpart of \(\mathcal E_{n,H}(\pi)\) in \eqref{eq:cohort-target-deviation}. We also track the \emph{zero-service rate}, defined as the share of departing EVs with \(X_i=0\), and \emph{capacity utilization}, defined as total work delivered during the measurement period divided by station capacity times the interval length. Throughout the section, we report replication means and two-sided \(95\%\) confidence intervals (CIs) based on the \(t\) distribution across replications, using paired differences within each replication when comparing two policies.

\subsection{Convergence across Station Sizes}
\label{subsec:exp-stationary}

We first examine finite-scale performance across station sizes in light of the \(O(n^{-1/2})\) bounds in Theorems~\ref{thm:target-rate-optimality}--\ref{thm:ualr-optimality}. Under the baseline priority weights, we scale capacity across \(C\in\{10,20,40,80,160,320\}\) with arrival rate \(\lambda=2C\), keeping \(\rho=2\) fixed (corresponding to scale factors \(n\in\{1,2,4,8,16,32\}\) relative to \(C=10\)). Solving \eqref{eq:eta-capacity-equation} yields \(\eta^\star=11/6\), giving PF targets of \(27.27\%\), \(54.55\%\), and \(100\%\) for \(\Omega=0.5,1,\) and \(2\), and a population value of \(G\) at the PF targets of \(58.66\%\).

\begin{figure}[!htbp]
\FIGURE
{\includegraphics[width=\textwidth]{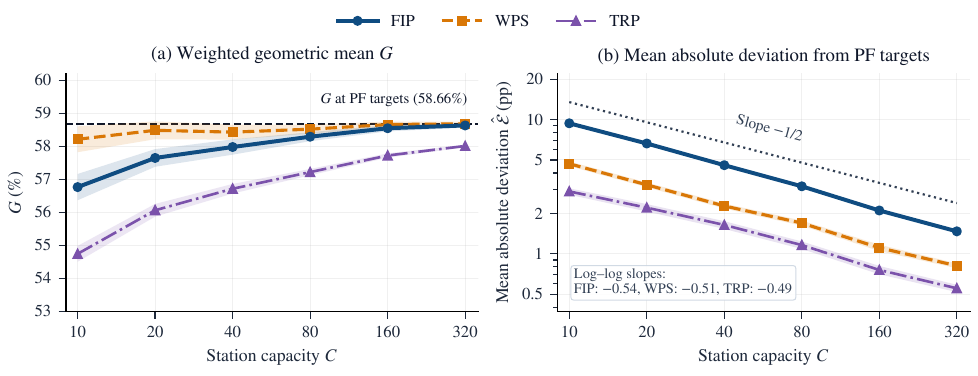}}
{Convergence of FIP, WPS, and TRP across station capacities under stationary overload (\(\rho=2\))
\label{fig:stationary-scaling}}
{Means and shaded \(95\%\) pointwise CIs across 50 replications with \(\lambda=2C\) and \(W_i=B_i\Omega_i\), evaluated on EVs departing during the 120-hour measurement period. Panel~(a) plots the weighted geometric mean \(G\) alongside the population value of \(G\) at the PF targets. Panel~(b) plots the sample mean absolute deviation from PF targets \(\hat{\mathcal E}\) on log--log axes with a reference line of slope \(-1/2\).}
\end{figure}

Figure~\ref{fig:stationary-scaling} displays the finite-scale convergence of all three proposed policies. In panel~(a), both work-conserving rules stay close to the population value of \(G\) at the PF targets while using \(100\%\) of station capacity across all tested sizes. Under stationary overload, WPS holds a consistent finite-scale advantage over FIP. WPS reaches \(G=58.21\%\) already at \(C=10\) and \(58.52\%\) at \(C=80\), whereas FIP approaches the benchmark more gradually from below, rising from \(56.76\%\) at \(C=10\) to \(58.29\%\) at \(C=80\). The gap of WPS over FIP narrows rapidly as the station grows, shrinking from \(1.45\) percentage points at \(C=10\) to \(0.23\) at \(C=80\) and \(0.05\) at \(C=320\), where both policies essentially match the benchmark. By contrast, TRP trails both work-conserving policies across all capacities because capping each EV's charging rate at \(v(Z_i)\) leaves capacity idle during temporary lulls in aggregate target load. As capacity grows from \(C=10\) to \(C=320\), TRP's unused capacity declines from \(6.57\%\) to \(1.17\%\), narrowing its gap to the benchmark from \(3.93\) to \(0.66\) percentage points.

Panel~(b) plots \(\hat{\mathcal E}\) on log--log axes and confirms that all three policies decay at rates consistent with the \(O(n^{-1/2})\) bounds in Theorems~\ref{thm:target-rate-optimality}--\ref{thm:ualr-optimality}, with ordinary least-squares log--log slopes of \(-0.54\) for FIP, \(-0.51\) for WPS, and \(-0.49\) for TRP. Comparing panels~(a) and (b) clarifies two structural trade-offs under stationary overload. First, TRP achieves the smallest two-sided deviation \(\hat{\mathcal E}\) yet the lowest \(G\) because its rate cap prevents positive excesses above the PF targets, whereas WPS and FIP convert temporary capacity surpluses into extra delivered work that raises \(G\) while adding to two-sided deviations. Second, between the two work-conserving rules, WPS reduces \(\hat{\mathcal E}\) by roughly half relative to FIP across every tested station size. Under this baseline distribution, the two partial-service classes account for \(80\%\) of arrivals. In the reference system, WPS spreads those EVs' charging evenly over their entire stays, whereas FIP defers their charging to full-power bursts near departure. Smoothing individual charging rates over longer windows reduces fluctuations in reference capacity around station capacity, which aligns with the smaller finite-scale deviations observed under WPS.

\subsection{Fairness Weight Rules and Classical Heuristics}
\label{subsec:exp-weights}

To test flexibility across the four weight rules in Table~\ref{tab:weight-special-cases}, we evaluate them on the baseline stationary arrival streams (\(C=80\), \(\lambda=160\)). Solving \eqref{eq:eta-capacity-equation} gives the shadow prices and targets for the three additional rules:
\begin{itemize}
\item \emph{Equal weights (\(W_i=1\)).} The shadow price is \(\eta^\star\approx1.762\), giving every EV a common cap of \(1/\eta^\star\approx0.568\) full-power hours on target work.
\item \emph{Request weights (\(W_i=B_i\)).} The shadow price is \(\eta^\star=\rho=2\), so every EV shares a uniform PF target of \(50\%\).
\item \emph{Duration weights (\(W_i=T_i\)).} The shadow price is \(\eta^\star\approx5.879\), capping target work at \(T/\eta^\star\).
\end{itemize}

To benchmark our policies against classical deadline and queueing heuristics, we also simulate Least Laxity First (LLF), Earliest Deadline First (EDF), and First-Come, First-Served (FCFS) on the same arrival streams. LLF orders active EVs by increasing laxity \(\tau_i(t)-\sigma_i(t)\), EDF orders by increasing remaining parking time \(\tau_i(t)\), and FCFS orders by arrival time \(a_i\), each assigning rate one above the cutoff and splitting remaining capacity equally among EVs tied at the cutoff. Because LLF, EDF, and FCFS do not use \(W_i\), each produces the exact same physical schedule across all four columns of Table~\ref{tab:exp-weights}, with only the evaluation weights in \eqref{eq:reg-geometric-metric} changing. Moreover, since LLF and FCFS can leave departing EVs with zero service, which would make \(G\) vanish, we replace \(X_i\) with \(\max\{X_i,10^{-3}\}\) in \eqref{eq:reg-geometric-metric} when reporting \(G\) in Tables~\ref{tab:exp-weights}--\ref{tab:exp-time-varying-intervals}. Across all replications and experiments, no departing EV under TRP, WPS, FIP, or EDF falls below \(10^{-3}\), so this floor leaves their values of \(G\) unchanged and preserves their exact ranking under weighted logarithmic utility.

\begin{table}[!htbp]
\TABLE
{Weighted geometric mean \(G\) (\%) under four illustrative weight rules from Table~\ref{tab:weight-special-cases}
\label{tab:exp-weights}}
{\footnotesize\setlength{\tabcolsep}{7.5pt}
\begin{tabular}{@{}lcccc@{}}
\toprule
Benchmark / policy & \(W=1\) & \(W=B\) & \(W=T\) & \(W=B\Omega\) \\
\midrule
\(G\) at PF targets & 61.90 & 50.00 & 54.42 & 58.66 \\
\midrule
FIP  & 61.52 \([61.38, 61.65]\) & 49.66 \([49.54, 49.77]\) & 54.04 \([53.91, 54.17]\) & 58.29 \([58.15, 58.42]\) \\
WPS  & 61.80 \([61.66, 61.93]\) & 49.91 \([49.79, 50.03]\) & 54.32 \([54.19, 54.45]\) & 58.52 \([58.38, 58.65]\) \\
TRP  & 60.59 \([60.49, 60.70]\) & 48.97 \([48.90, 49.05]\) & 53.39 \([53.29, 53.48]\) & 57.22 \([57.12, 57.31]\) \\
\midrule
LLF  & \phantom{0}4.95 \([\phantom{0}4.88, \phantom{0}5.01]\) & 22.64 \([22.46, 22.83]\) & 12.58 \([12.46, 12.70]\) & 22.61 \([22.42, 22.80]\) \\
EDF  & 61.58 \([61.45, 61.72]\) & 42.98 \([42.86, 43.09]\) & 49.33 \([49.20, 49.45]\) & 42.99 \([42.87, 43.11]\) \\
FCFS & \phantom{0}1.37 \([\phantom{0}1.36, \phantom{0}1.39]\) & \phantom{0}7.18 \([\phantom{0}7.11, \phantom{0}7.24]\) & \phantom{0}5.75 \([\phantom{0}5.69, \phantom{0}5.80]\) & \phantom{0}7.16 \([\phantom{0}7.08, \phantom{0}7.23]\) \\
\bottomrule
\end{tabular}}
{Means and \(95\%\) CIs across 50 replications at \(C=80\) and \(\lambda=160\), evaluated on EVs departing during the 120-hour measurement period with the \(10^{-3}\) floor applied in \(G\). Under \(W=T\), WPS sets \(q_i=1\) and coincides with equal-rate PS. The top row reports the population value of \(G\) at the PF targets.}
\end{table}

Table~\ref{tab:exp-weights} highlights two operational lessons. First, both WPS and FIP adapt reliably across all four fairness objectives. WPS stays within \(0.15\) percentage points of the PF benchmark in every column, FIP stays within \(0.39\) percentage points, and both consistently outperform TRP. Across all four stationary rules, WPS maintains a modest lead of \(0.23\) to \(0.28\) percentage points over FIP. An operator facing stationary overload can therefore achieve virtually the full static benchmark across diverse shortage-sharing rules using fixed arrival-based weights \(q_i=W_i/T_i\) alone.

Second, classical heuristics fail to generalize across weight rules and can inflict substantial zero-service starvation under overload. EDF performs well only under equal weights \(W=1\), where prioritizing imminent departures allocates a roughly uniform block of work per vehicle before departure. Under the remaining rules, EDF ignores requested work and priority multipliers, trailing WPS and FIP by wide margins and capturing none of the gain from introducing priority classes when moving from \(W=B\) to \(W=B\Omega\). Both LLF and FCFS perform poorly in every column because they leave large shares of departing EVs with zero service, specifically \(33.32\%\) under LLF and \(58.46\%\) under FCFS, so their unfloored geometric means are identically zero. The failure of LLF under strict overload is particularly instructive in comparison with FIP. Because LLF ranks by the difference \(\tau_i(t)-\sigma_i(t)\), an EV whose slack turns negative (\(\tau_i<\sigma_i\)) can no longer finish, retains negative laxity even at full power, and permanently outranks every EV with nonnegative slack until physical departure, starving newly arriving EVs. By contrast, FIP ranks by the ratio \((W_i/B_i)(\sigma_i(t)/\tau_i(t))\), which rises rapidly as any waiting EV's own departure approaches and ensures positive service for every departing vehicle.

\subsection{Time-Varying Arrivals}
\label{subsec:exp-time-varying}

\begin{figure}[!htbp]
\FIGURE
{\includegraphics[width=0.86\textwidth]{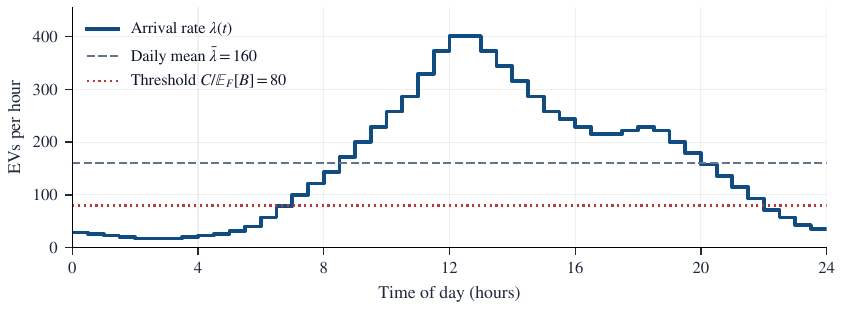}}
{Half-hourly arrival rate over the 24-hour cycle
\label{fig:arrival-schedule}}
{The step function shows the arrival rate \(\lambda(t)\) in each half hour, together with the daily mean \(\bar\lambda=160\) and the overload threshold \(C/\E_F[B]=80\).}
\end{figure}

To evaluate how WPS and FIP behave beyond stationary overload, we keep the baseline station setup and priority weights of Section~\ref{subsec:exp-design} and replace stationary arrivals with a nonhomogeneous Poisson arrival process whose rate \(\lambda(t)\) varies across \(48\) half-hour intervals while maintaining a daily mean of \(\bar\lambda=160\) EVs per hour, as shown in Figure~\ref{fig:arrival-schedule}. Over each 24-hour cycle, \(\lambda(t)\) drops to \(17.19\) EVs per hour during 02:00--03:30 and peaks at \(401.04\) EVs per hour during 12:00--13:00, remaining below the overload threshold \(C/\E_F[B]=80\) from 22:00 to 07:00 and exceeding it from 07:00 to 22:00.

Neither WPS nor FIP observes \(\lambda(t)\), putting the two work-conserving policies on an equal informational footing. For comparison, TRP observes the current arrival rate \(\lambda(t)\) every half hour and updates target charging rates \(v_i(t)\) for all parked EVs. When \(\lambda(t)\E_F[B]>C\), it solves \eqref{eq:eta-capacity-equation} at \(\lambda(t)\) for \(\eta^\star(t)\) and sets \(v_i(t)=(B_i/T_i)\min\{1,\Omega_i/\eta^\star(t)\}\). Otherwise, it sets target fractions to one and \(v_i(t)=B_i/T_i\). 

\begin{table}[!htbp]
\TABLE
{Performance under stationary overload and time-varying arrivals at \(C=80\) with \(W_i=B_i\Omega_i\)
\label{tab:exp-time-varying}}
{\footnotesize\setlength{\tabcolsep}{7pt}
\begin{tabular}{@{}lcccc@{}}
\toprule
Policy & Stationary \(G\) (\%) & Time-varying \(G\) (\%) & Zero service (\%) & Utilization (\%) \\
\midrule
FIP  & 58.29 \([58.15, 58.42]\) & 45.71 \([45.59, 45.84]\) & \phantom{0}0.00 & 90.64 \\
WPS  & 58.52 \([58.38, 58.65]\) & 44.69 \([44.57, 44.82]\) & \phantom{0}0.00 & 87.19 \\
TRP  & 57.22 \([57.12, 57.31]\) & 38.33 \([38.25, 38.42]\) & \phantom{0}0.00 & 74.08 \\
\midrule
LLF  & 22.61 \([22.42, 22.80]\) & 13.82 \([13.74, 13.89]\) & 40.92 & 91.35 \\
EDF  & 42.99 \([42.87, 43.11]\) & 33.87 \([33.76, 33.98]\) & \phantom{0}0.00 & 90.82 \\
FCFS & \phantom{0}7.16 \([\phantom{0}7.08, \phantom{0}7.23]\) & \phantom{0}4.10 \([\phantom{0}4.07, \phantom{0}4.13]\) & 60.35 & 89.25 \\
\bottomrule
\end{tabular}}
{Means and \(95\%\) CIs across 50 replications, evaluated on EVs departing during the 120-hour measurement period with the \(10^{-3}\) floor applied in \(G\). The last two columns report the unfloored zero-service rate and capacity utilization under time-varying arrivals.}
\end{table}

Table~\ref{tab:exp-time-varying} shows a reversal between WPS and FIP once demand alternates between congested daytime peaks and underloaded overnight hours. Whereas WPS edges out FIP under stationary overload, FIP overtakes WPS under time-varying arrivals and achieves the highest \(G\) among all six policies. FIP exceeds WPS by \(1.02\) percentage points and outperforms TRP by \(7.38\) percentage points, even though TRP observes \(\lambda(t)\) every half hour. In these simulations, no EV departed with zero service under WPS or FIP. The zero-service rates under LLF and FCFS rose to \(40.92\%\) and \(60.35\%\), respectively.

The utilization column in Table~\ref{tab:exp-time-varying} uncovers a key driver of FIP's advantage. Even though WPS and FIP are both work-conserving, they maintain different active sets over the day and therefore achieve different capacity utilization, with FIP exceeding WPS by \(3.44\) percentage points. Because WPS shares power immediately with every active arrival, evening arrivals consume scarce power before 22:00 and complete charging earlier, leaving fewer active EVs to absorb the underloaded overnight capacity between 22:00 and 07:00. By contrast, FIP prioritizes EVs with higher fairness indices, deferring long-stay arrivals with ample remaining time while serving nearer departures at full power. That deferral carries residual work into the off-peak hours and converts otherwise idle overnight capacity into delivered energy. At the same time, LLF and EDF reach comparable or slightly higher utilization yet attain much lower \(G\), confirming that high utilization raises weighted geometric performance only when paired with priority-weighted allocation and protection against zero service.

\begin{table}[!htbp]
\TABLE
{Weighted geometric mean \(G\) (\%) by four-hour departure interval under time-varying arrivals
\label{tab:exp-time-varying-intervals}}
{\footnotesize\setlength{\tabcolsep}{4.8pt}
\begin{tabular}{@{}lcccccc@{}}
\toprule
Quantity / policy & 00:00--04:00 & 04:00--08:00 & 08:00--12:00 & 12:00--16:00 & 16:00--20:00 & 20:00--24:00 \\
\midrule
Mean departures & 1{,}365.3 & 536.7 & 2{,}135.1 & 5{,}857.1 & 5{,}587.8 & 3{,}736.9 \\
Departure share (\%) & \phantom{0}7.1 & \phantom{0}2.8 & 11.1 & 30.5 & 29.1 & 19.4 \\
\midrule
FIP  & 72.34 & \phantom{0}99.93 & \phantom{0}98.46 & 47.35 & 30.77 & 42.68 \\
WPS  & 81.51 & 100.00 & \phantom{0}84.17 & 39.16 & 32.46 & 45.15 \\
TRP  & 73.89 & \phantom{0}97.42 & \phantom{0}51.67 & 28.12 & 31.25 & 44.31 \\
\midrule
LLF  & 63.89 & \phantom{0}99.98 & 100.00 & \phantom{0}9.58 & \phantom{0}6.40 & 12.08 \\
EDF  & 59.91 & \phantom{0}99.74 & \phantom{0}99.99 & 32.76 & 21.28 & 30.83 \\
FCFS & 37.53 & \phantom{0}99.96 & \phantom{0}35.99 & \phantom{0}2.16 & \phantom{0}1.82 & \phantom{0}3.10 \\
\midrule
FIP minus WPS (pp) & \(-9.17\) & \(-0.07\) & \(+14.29\) & \(+8.19\) & \(-1.69\) & \(-2.47\) \\
Paired 95\% CI (pp) & \([-9.35, -8.99]\) & \([-0.08, -0.05]\) & \([14.10, 14.48]\) & \([8.07, 8.32]\) & \([-1.75, -1.62]\) & \([-2.59, -2.35]\) \\
\bottomrule
\end{tabular}}
{Means across 50 replications at \(C=80\) and \(W_i=B_i\Omega_i\), pooling physical departures across the five measurement days within each replication. Four-hour intervals include the start and exclude the end. Policy rows report \(G\) in percent (with the \(10^{-3}\) floor), and the bottom two rows give paired differences of FIP minus WPS in percentage points (pp) with \(95\%\) CIs.}
\end{table}

Table~\ref{tab:exp-time-varying-intervals} decomposes the time-varying comparison across six four-hour departure intervals, illustrating how FIP redistributes service across the day. More than \(40\%\) of all departures occur between 08:00 and 16:00, whereas fewer than \(10\%\) occur between 00:00 and 08:00. FIP exceeds WPS by \(14.29\) and \(8.19\) percentage points during 08:00--12:00 and 12:00--16:00, trails modestly during 16:00--24:00, and trails by \(9.17\) percentage points during 00:00--04:00 before both policies approach \(100\%\) in 04:00--08:00. As arrivals ramp up through the morning and peak at midday, WPS immediately splits power with newly arrived EVs departing later in the afternoon, whereas FIP concentrates power on active EVs approaching departure. Conversely, deferring lower-priority evening arrivals carries more residual work past 22:00, keeping more active EVs competing for power past midnight and lowering \(G\) for 00:00--04:00 departures before residual work clears by 04:00--08:00. Across the full day, the large gains on high-volume daytime departures outweigh the smaller evening and post-midnight reductions.

\section{Conclusion}
\label{sec:conclusion}

This study brings weighted PF on terminal service fractions into real-time scheduling for overloaded EV charging and yields three main takeaways. First, fairness objectives and scheduling rules can be decoupled. Because WPS and FIP attain the static PF welfare benchmark at rate \(O(n^{-1/2})\) without estimating arrival rates, type distributions, or the shadow price, an operator can change how shortages are shared simply by adjusting fairness weights rather than redesigning the algorithm. Second, achieving departure fairness under stationary overload is simpler than the contrast between instantaneous and terminal fairness might suggest. Scaling each departure weight by parking duration (\(q_i=W_i/T_i\)) aligns instantaneous rate sharing with departure PF at large scale and reveals that equal-rate Processor Sharing implicitly targets duration-weighted fairness (\(W_i=T_i\)). Third, the value of dynamic state information depends on the demand regime. Fixed arrival-based weights under WPS already achieve smaller finite-scale deviations from PF targets under stationary overload and require no request report when weights do not depend on requested work, whereas FIP's dynamic updates from residual work and remaining parking time add operational value under the tested diurnal demand cycle by shifting flexible charging into off-peak hours and protecting peak departures.

From a methodological perspective, WPS and FIP represent two classical, intuitive instances of rate sharing and dynamic priority control rather than the only effective scheduling rules. Any well-defined work-conserving heuristic whose fixed-threshold reference schedule delivers the target work and satisfies the same monotone capacity comparison can be analyzed with our reference-system framework to obtain finite-scale bounds on target deviations and, together with a lower-tail bound on very small service fractions, on logarithmic welfare.
Beyond EV charging, both the modeling perspective and this comparison framework extend to other overloaded partial-service queues with exogenous deadlines, including anytime cloud computing tasks, resumable wireless transfers, and large language model inference under reasoning budgets.

Three extensions merit further study in EV charging. The first is to incorporate time-varying station capacity and electricity prices arising from renewable generation or demand response. The second is to coordinate stations subject to shared network constraints, such as line limits and voltage bounds. The third is to design pricing and scheduling rules that discourage drivers from misreporting departure times or energy requests, since shorter reported stays raise both initial rate weights and fairness indices.

\bibliography{ref}

\ECSwitch
\ECHead{E-Companion to ``Proportional Fairness at Departure: Asymptotically Optimal Electric Vehicle Charging''}

Section~\ref{sec:ec-proofs-benchmark} derives the PF targets
(Proposition~\ref{prop:pf-solution}) and proves the welfare upper bound
(Theorem~\ref{thm:universal-upper-bound}). Section~\ref{sec:ec-proofs-target-rate}
gives the proofs for TRP (Proposition~\ref{prop:target-rate-feasibility}
and Theorem~\ref{thm:target-rate-optimality}). Section~\ref{sec:ec-comparison}
presents three lemmas used in the proofs for WPS and FIP.
Section~\ref{sec:ec-wps} gives the proofs for WPS
(Proposition~\ref{prop:wps-properties} and Theorem~\ref{thm:wps-optimality}).
Section~\ref{sec:ec-proofs-ualr} establishes the properties of FIP
(Proposition~\ref{prop:fip-properties}), and Section~\ref{sec:ec-proof-fip-optimality}
proves convergence to PF targets and asymptotic welfare optimality for FIP
(Theorem~\ref{thm:ualr-optimality}).

\section{Static Benchmark and Welfare Upper Bound}
\label{sec:ec-proofs-benchmark}

The capacity constraint in \eqref{eq:pf-primal} links the service
fractions of all EV types. Pricing this constraint lets us choose a
fraction for each type separately. We find the price at which mean
target work per unit time equals \(C\), then use the same price to
bound the welfare gain from reallocating work across individual EVs
at the station. Throughout, \(\log 0=-\infty\) and \(y^+=\max\{y,0\}\).

\subsection{Proof of Proposition~\ref{prop:pf-solution}}
\label{sec:ec-proof-pf-solution}

\proof{Proof.}
\emph{Pricing station capacity.}
Write \(J^{\mathrm{static}}(x)=\lambda\E_F[W\log x(Z)]\) for the
objective of the primal problem \eqref{eq:pf-primal}. Assigning a
multiplier \(\eta\ge0\) to its capacity constraint gives the Lagrangian
\begin{align*}
 \mathcal L(x,\eta)
 &=J^{\mathrm{static}}(x)+\eta\bigl(C-\lambda\E_F[Bx(Z)]\bigr)\\
 &=\eta C+\lambda\E_F[W\log x(Z)-\eta Bx(Z)].
\end{align*}
Relaxing the capacity constraint leaves us free to choose any measurable
rule \(x:\mathcal Z\to[0,1]\). The dual function is
\[
 g(\eta)=\sup_x\mathcal L(x,\eta).
\]
For every feasible \(x\), the capacity slack \(C-\lambda\E_F[Bx(Z)]\)
is nonnegative, so \(J^{\mathrm{static}}(x)\le\mathcal L(x,\eta)\le g(\eta)\).
Each price thus gives an upper bound on \(V^{\mathrm{PF}}(C)\).
The dual problem \(\inf_{\eta\ge0}g(\eta)\) seeks the tightest such bound.

\emph{Choosing service fractions at a given price.}
At zero price, full service maximizes utility for every type and
demand exceeds \(C\) under strict overload. Fix \(\eta>0\). Delivering
a fraction \(y\) to an EV of type \(z=(b,\vartheta,w)\) uses \(by\)
units of work, giving net utility \(w\log y-\eta by\). Its derivative
\(w/y-\eta b\) decreases strictly on \((0,1]\). If it vanishes below
one, its zero is the unique maximizer. Otherwise full service is optimal.
Thus
\begin{equation}
 x_\eta(z)=\min\left\{1,\frac{w}{\eta b}\right\}.
 \label{eq:pointwise-maximizer}
\end{equation}
The rule \(x_\eta\) is continuous and positive on the compact type
domain, so it is measurable and its net utility is bounded. For any
measurable rule \(x\), pointwise optimality gives
\[
 w\log x(z)-\eta b x(z)
 \le w\log x_\eta(z)-\eta b x_\eta(z).
\]
Integrating against \(F\) gives \(\mathcal L(x,\eta)\le\mathcal L(x_\eta,\eta)\).
Hence \(g(\eta)=\mathcal L(x_\eta,\eta)\).

\emph{Determining the shadow price.}
At price \(\eta\), mean work per unit time is
\begin{equation}
 \Psi(\eta)=\lambda\E_F[Bx_\eta(Z)]
           =\lambda\E_F[\min\{B,W/\eta\}].
 \label{eq:capacity-demand}
\end{equation}
For every type, the work is continuous and nonincreasing in \(\eta>0\)
and bounded by \(B\le b_{\max}\). Dominated convergence gives continuity
of \(\Psi\) and
\[
 \lim_{\eta\downarrow0}\Psi(\eta)=\lambda\E_F[B]>C,
 \qquad
 \lim_{\eta\uparrow\infty}\Psi(\eta)=0<C.
\]
The first strict inequality is the overload assumption. Hence there
is an \(\eta^\star>0\) with \(\Psi(\eta^\star)=C\). To check uniqueness,
suppose \(\Psi(\eta_1)=C\). Then
\[
 \lambda\E_F[(B-W/\eta_1)^+]=\lambda\E_F[B]-C>0.
\]
Consequently \(W/\eta_1<B\) on a set of positive probability. On this
set increasing the price to any \(\eta_2>\eta_1\) strictly decreases
the work, and elsewhere the work cannot increase. Thus
\(\Psi(\eta_2)<C\), proving uniqueness.

\emph{Primal and dual optimality.}
Set \(x^{\mathrm{PF}}=x_{\eta^\star}\). For every rule \(x\) feasible
in \eqref{eq:pf-primal},
\[
 J^{\mathrm{static}}(x)
 \le \mathcal L(x,\eta^\star)
 \le g(\eta^\star)
 =\mathcal L(x^{\mathrm{PF}},\eta^\star)
 =J^{\mathrm{static}}(x^{\mathrm{PF}}).
\]
The first equality follows from pointwise maximization. The last
holds because \(\Psi(\eta^\star)=C\), so the capacity constraint binds.
The feasible rule \(x^{\mathrm{PF}}\) thus attains the upper bound
\(g(\eta^\star)\). No other price can give a smaller bound, so
\[
 V^{\mathrm{PF}}(C)=J^{\mathrm{static}}(x^{\mathrm{PF}})
                   =g(\eta^\star)=\inf_{\eta\ge0}g(\eta).
\]
If \(x\) differs from \(x^{\mathrm{PF}}\) on a set of positive
\(F\)-measure, the unique pointwise maximizer gives a strict inequality
\(\mathcal L(x,\eta^\star)<g(\eta^\star)\), including when
\(J^{\mathrm{static}}(x)=-\infty\). This proves uniqueness up to
\(F\)-null sets.

\emph{Proportional fairness.}
By Assumption~\ref{ass:primitives} and \eqref{eq:pointwise-maximizer},
\begin{equation}
 x^{\mathrm{PF}}(z)\ge
 \min\{1,w_{\min}/(\eta^\star b_{\max})\}>0
 \qquad (z\in\mathcal Z).
 \label{eq:ec-pf-floor}
\end{equation}
Fix a type \(z\) and write \(x_*=x^{\mathrm{PF}}(z)\). For any fraction
\(x\in[0,1]\), the weighted proportional change in service lies between
the gain in weighted log utility and the change in work valued at
the shadow price,
\begin{equation}
 w\log x-w\log x_*
 \le \frac{w}{x_*}(x-x_*)
 \le \eta^\star b(x-x_*).
 \label{eq:ec-pf-support}
\end{equation}
The first inequality is the tangent bound for the logarithm and is
strict if \(x\ne x_*\), including at zero. For the second, if
\(x_*<1\), then \(w/x_*=\eta^\star b\). If \(x_*=1\), then
\(w/x_*\ge\eta^\star b\) and \(x-x_*\le0\), which gives the indicated
direction.

The lower bound in \eqref{eq:ec-pf-floor} makes the weighted proportional
change integrable. For any feasible rule \(x\), taking expectations
of the second inequality in \eqref{eq:ec-pf-support} gives
\begin{align*}
 \E_F\left[W\frac{x(Z)-x^{\mathrm{PF}}(Z)}{x^{\mathrm{PF}}(Z)}\right]
 &\le \eta^\star\left(\E_F[Bx(Z)]-\E_F[Bx^{\mathrm{PF}}(Z)]\right)\\
 &\le \eta^\star(C/\lambda-C/\lambda)=0.
\end{align*}
This proves \eqref{eq:pf-proportional-change}.
\Halmos
\endproof

\subsection{Proof of Theorem~\ref{thm:universal-upper-bound}}
\label{sec:ec-proof-universal-upper-bound}

\proof{Proof.}
Write \(\mathcal I_H^n=\{i:0<a_i^n\le H\}\) for the EVs arriving in
\((0,H]\) and follow each to physical departure. Two EVs of the same
type may leave with different service fractions. For each
\(i\in\mathcal I_H^n\), applying \eqref{eq:ec-pf-support} to the
realized fraction \(X_i^{n,\pi}\) gives
\[
 W_i^n\log\frac{X_i^{n,\pi}}{x^{\mathrm{PF}}(Z_i^n)}
 \le \eta^\star\bigl(B_i^n X_i^{n,\pi}-B_i^n x^{\mathrm{PF}}(Z_i^n)\bigr).
\]
Since every EV has the same dual price \(\eta^\star\), the sum of the
right-hand sides depends only on the difference between total work
delivered and total target work.

We first compute expected target work and utility. For an integrable
function \(f\) of the type, conditioning on the arrival count gives
\begin{equation}
 \E\sum_{i\in\mathcal I_H^n}f(Z_i^n)
 =\E[A^n(H)\E_F[f(Z)]]
 =n\lambda H\,\E_F[f(Z)].
 \label{eq:ec-type-sum}
\end{equation}
The first equality uses independence of types and arrival times. Taking
\(f(z)=b x^{\mathrm{PF}}(z)\) and then \(f(z)=w\log x^{\mathrm{PF}}(z)\)
gives expected target work \(nCH\) and expected total target utility
\(nH V^{\mathrm{PF}}(C)\), respectively.

Every EV in \(\mathcal I_H^n\) departs by \(H+t_{\max}\). Its rate
vanishes outside its parking interval. Hence
\begin{align*}
 \sum_{i\in\mathcal I_H^n}B_i^n X_i^{n,\pi}
 &=\sum_{i\in\mathcal I_H^n}\int_{a_i^n}^{d_i^n}u_i^{n,\pi}(t)\,dt
 =\int_0^{H+t_{\max}}\sum_{i\in\mathcal I_H^n}u_i^{n,\pi}(t)\,dt\\
 &\le\int_0^{H+t_{\max}}\sum_i u_i^{n,\pi}(t)\,dt
 \le nC(H+t_{\max}).
\end{align*}
Including initially parked EVs and arrivals after \(H\) can only
increase the total rate. The bound therefore holds for every
admissible finite initial population.

Summing the utility bound over \(\mathcal I_H^n\), taking expectations,
and dividing by \(nH\) gives
\begin{align*}
 J_{n,H}(\pi)-V^{\mathrm{PF}}(C)
 &\le\frac{\eta^\star}{nH}
   \left(\E\sum_{i\in\mathcal I_H^n} B_i^nX_i^{n,\pi}-nCH\right)\\
 &\le\frac{\eta^\star}{nH}\bigl(nC(H+t_{\max})-nCH\bigr)
 =\frac{\eta^\star Ct_{\max}}{H}.
\end{align*}
These EVs can receive at most \(nCt_{\max}\) units of work after \(H\).
Valuing this work at \(\eta^\star\) and dividing by \(nH\) accounts
for the correction to the static bound.
The inequality remains valid when \(J_{n,H}(\pi)=-\infty\). Only the
capacity constraint and the timing of service entered the work bound,
so it also applies to feasible schedules chosen with advance knowledge
of arrivals and types.
For each fixed \(n\) and admissible policy,
\[
 J_n(\pi)=\liminf_{H\to\infty}J_{n,H}(\pi)
 \le\limsup_{H\to\infty}J_{n,H}(\pi)\le V^{\mathrm{PF}}(C).
\]
Taking the supremum over policies proves \eqref{eq:universal-upper-bound}.
\Halmos
\endproof

\section{Poisson Arrivals and the Target Rate Policy}
\label{sec:ec-proofs-target-rate}

Under TRP, each EV contributes its target charging rate to the
station's target load throughout its stay. How much of that rate the
EV receives depends on who else is parked. We therefore need two
calculations. At a fixed time, we compute the mean and variance of the
load contributed by the other EVs. Over an entire stay, we bound the
loss in log utility of one arriving EV and use the Mecke equation to
average this loss over arrivals.

\subsection{Two Properties of Marked Poisson Processes}
\label{sec:ec-proof-arrival-sum-identity}

For the policy guarantees below, we impose Assumption~\ref{ass:primitives}
and strict overload and start the station empty. The identities in
this subsection use only the marked Poisson arrival model.

\emph{Arrival times and types conditional on the count.}
For a bounded interval \(\mathcal W\subseteq(0,\infty)\) of positive length, let
\(\mathcal N\) be the counting measure of arrivals and types on
\(\mathcal W\times\mathcal Z\). Its intensity measure is
\(\mu(da,dz)=n\lambda\,da\,F(dz)\). The count \(N\) is Poisson with mean
\(\theta=n\lambda|\mathcal W|\). Conditional on \(N=m\), the unordered
points have the law of \(m\) independent draws from \(\mu/\theta\).
To verify the conditional law, partition \(\mathcal W\) into intervals
\(\mathcal W_j\) of lengths \(l_j\), with arrival counts \(N_j\).
For nonnegative integers \(m_j\) summing to \(m\), independence of
Poisson increments gives
\[
 \pr(N_j=m_j\text{ for all }j\mid N=m)
 =\frac{\prod_j e^{-n\lambda l_j}(n\lambda l_j)^{m_j}/m_j!}
        {e^{-\theta}\theta^m/m!}
 =\frac{m!}{\prod_j m_j!}\prod_j
       \left(\frac{l_j}{|\mathcal W|}\right)^{m_j}.
\]
These are exactly the count probabilities for \(m\) independent
uniform draws on \(\mathcal W\). Such partitions determine the law
of the unordered times. Attaching the independent types of law \(F\)
gives the stated conditional law of the marked points.

\emph{Moments of a Poisson sum.}
Suppose each EV contributes an amount \(g(a,z)\) determined by its own
arrival time and type. For bounded measurable \(g\), let
\(S=\sum_{(a,z)\in\mathcal N}g(a,z)\). If \(V\) is the value of \(g\)
at a point drawn from \(\mu/\theta\), then
\(\E[S\mid N]=N\E V\) and \(\Var(S\mid N)=N\Var(V)\).
Since \(\E N=\Var(N)=\theta\), conditioning on \(N\) yields
\begin{align}
 \E S&=\theta\E V=\int g\,d\mu,\notag\\
 \Var(S)&=\E[N]\Var(V)+\Var(N)(\E V)^2
 =\theta\E[V^2]=\int g^2\,d\mu.
 \label{eq:ec-poisson-moments}
\end{align}
Both the TRP target load and the reference capacities for WPS and FIP
are sums of rates that depend on type and time since arrival. Write
\(\phi_z(s)\) for such a rate, bounded and jointly measurable in \(z,s\),
and zero outside \(0\le s<\vartheta\) for
\(z=(b,\vartheta,w)\). At \(t>0\) set
\(S_\phi^n(t)=\sum_{0<a_i^n\le t}\phi_{Z_i^n}(t-a_i^n)\).
Apply \eqref{eq:ec-poisson-moments} on \((0,t]\) with \(g(a,z)=\phi_z(t-a)\).
Changing variables to \(s=t-a\) gives
\begin{align}
 \E S_\phi^n(t)
 &=n\lambda\E_F\left[\int_0^{\min\{t,T\}}\phi_Z(s)\,ds\right],
 \label{eq:ec-poisson-mean-age}\\
 \Var(S_\phi^n(t))
 &=n\lambda\E_F\left[\int_0^{\min\{t,T\}}\phi_Z(s)^2\,ds\right].
 \label{eq:ec-poisson-var-age}
\end{align}
Both sides of each identity are zero at \(t=0\). Once \(t\ge t_{\max}\),
each integral covers the entire stay. Two schedules that deliver the
same amount of work to each type then give the same mean. Their
variances can differ because the integral of the squared rate depends
on how each schedule spreads that work over time.

\emph{The Mecke equation for marked Poisson processes.}
A terminal service fraction can depend on the entire arrival
configuration up to departure. To account for this dependence, we add
an EV of type \(z\) at time \(a\) and call it the tagged EV. We call
the arrivals in the original configuration the background EVs. We run
the policy with the tagged EV present, allowing its arrival to change
the service of the background EVs.

Let \(f((a,z),\mathcal M)\) be a nonnegative measurable function of
the tagged point and a background configuration. For a measurable
\(I\subseteq\mathcal W\), with \(\delta_{(a,z)}\) the unit mass at
\((a,z)\), the Mecke equation gives
\begin{equation}
 \E\sum_{\substack{(a,z)\in\mathcal N\\a\in I}}
 f((a,z),\mathcal N-\delta_{(a,z)})
 =n\lambda\int_I\int_{\mathcal Z}
       \E[f((a,z),\mathcal N)]\,F(dz)\,da.
 \label{eq:arrival-sum-identity}
\end{equation}
This is the case \(m=1\) of \citet[Theorem~4.5, Eq.~(4.15)]{last2017lectures}.
To see it directly, let \(f_I\) equal \(f\) on \(I\) and zero outside.
Let \(P\) have law \(\mu/\theta\) independently of \(\mathcal N\), and
let \(\mathcal N_j\) consist of \(j\) independent points with this law,
independent of \(P\). Given \(N=m\ge1\), each summand has mean
\(\E[f_I(P,\mathcal N_{m-1})]\) by exchangeability. The identity
\(m\pr(N=m)=\theta\pr(N=m-1)\) then gives
\begin{align*}
 \E\sum_{P'\in\mathcal N} f_I(P',\mathcal N-\delta_{P'})
 &=\sum_{m=1}^\infty m\pr(N=m)\E[f_I(P,\mathcal N_{m-1})]\\
 &=\theta\sum_{j=0}^\infty\pr(N=j)\E[f_I(P,\mathcal N_j)]\\
 &=\theta\E[f_I(P,\mathcal N)].
\end{align*}
Integrating over \(P\) gives \eqref{eq:arrival-sum-identity}.
Nonnegativity justifies the sums and integrals even before we establish
integrability.

For later use, let \(X^{n,\pi;a,z}\) be the tagged EV's terminal service
fraction when all EVs follow the same nonanticipating policy \(\pi\).
The tagged EV is served by the same rule as any other EV.
For \(a\in(0,H]\), all arrivals that can affect this outcome lie in
\(\mathcal W=(0,H+t_{\max}]\). Suppose the outcome is measurable as a
function of the tagged point and the background configuration.
Apply \eqref{eq:arrival-sum-identity} with \(I=(0,H]\) to the function
that adds the tagged EV, runs the policy, and evaluates a nonnegative
measurable \(g\) at the tagged EV's type and outcome. Reinserting
each removed point on the left restores the original system. Hence
\begin{equation}
 \frac1{n\lambda H}\E\sum_{i\in\mathcal I_H^n}g(Z_i^n,X_i^{n,\pi})
 =\frac1H\int_0^H\int_{\mathcal Z}
       \E[g(z,X^{n,\pi;a,z})]\,F(dz)\,da .
 \label{eq:ualr-insertion-identity}
\end{equation}
The left side divides an expected sum by the expected number of
arrivals, as in \eqref{eq:cohort-target-deviation}. A bound for the
tagged EV that holds uniformly in \(a,z\) therefore gives the same
bound per arrival. We verify measurability for each policy below.

\subsection{Proof of Proposition~\ref{prop:target-rate-feasibility}}
\label{sec:ec-proof-target-rate-feasibility}

\proof{Proof.}
\emph{Rate limits.}
For type \(z\), the target charging rate satisfies
\(0<v(z)=b x^{\mathrm{PF}}(z)/\vartheta\le b/\vartheta\le1\).
The observed arrival times and types determine the parked set, the
aggregate target load \(L^n(t)\), and the scaling factor \(h^n(t)\).
On every bounded interval there are almost surely finitely many
arrivals and departures. Updating at those times gives an adapted,
right-continuous rate process, hence a progressively measurable one.
As \(0<h^n(t)\le1\), each rate is in \([0,1]\) and
\[
 \sum_i u_i^{n,\mathrm{TRP}}(t)
 =h^n(t)L^n(t)=\min\{L^n(t),nC\}\le nC .
\]

\emph{Why the parked set suffices.}
TRP computes \(L^n(t)\) using all parked EVs. To verify the stopping
rule, we show that even an EV that always receives its target charging
rate cannot complete early. For \(a_i^n\le t<d_i^n\),
\begin{align*}
 Y_i^{n,\mathrm{TRP}}(t)
 &=v(Z_i^n)\int_{a_i^n}^t h^n(s)\,ds
 \le v(Z_i^n)(t-a_i^n)\\
 &<v(Z_i^n)T_i^n=B_i^n x^{\mathrm{PF}}(Z_i^n)\le B_i^n.
\end{align*}
Thus every parked EV is active and its rate stops at physical departure.
Evaluating the integral at \(d_i^n\) and dividing by
\(B_i^n x^{\mathrm{PF}}(Z_i^n)\) proves
\[
 0<\frac{X_i^{n,\mathrm{TRP}}}{x^{\mathrm{PF}}(Z_i^n)}
   =\frac1{T_i^n}\int_{a_i^n}^{d_i^n}h^n(t)\,dt\le1 .
\]
On a finite input, sorting the arrival and departure times partitions
the stay into finitely many intervals of constant rates. The last
integral is a sum of interval lengths times measurable functions of
the observed records. This also proves the measurability required in
\eqref{eq:ualr-insertion-identity}.
\Halmos
\endproof

\subsection{Proof of Theorem~\ref{thm:target-rate-optimality}}
\label{sec:ec-proof-target-rate-optimality}

\proof{Proof.}
By \eqref{eq:target-outcome-ratio}, the ratio of work delivered to
target work equals the average of \(h^n(t)\) over the EV's stay. We first
bound the excess load that makes \(h^n(t)<1\). We then convert this
bound into a loss in log utility, which also bounds the shortfall in
the terminal service fraction.

\emph{The load from the other EVs.}
We add an EV \(i\) of type \(z=(b,\vartheta,w)\) at time \(a>0\)
and call it the tagged EV. Let \(L_{-i}^n(t)\) be the sum of the
target charging rates of the parked background EVs. By
Proposition~\ref{prop:target-rate-feasibility}, no EV finishes early
under TRP. The contribution of a background EV of type \(Z\) remains
\(v(Z)\) throughout its stay, even if the tagged EV changes its
actual rate. Thus adding the tagged EV leaves \(L_{-i}^n(t)\) unchanged.
Taking \(\phi_z(s)=v(z)\mathbf1_{\{0\le s<\vartheta\}}\) in
\eqref{eq:ec-poisson-mean-age}--\eqref{eq:ec-poisson-var-age} gives
\begin{align*}
 \E L_{-i}^n(t)
 &=n\lambda\E_F[\min\{t,T\}v(Z)]
 \le n\lambda\E_F[Bx^{\mathrm{PF}}(Z)]=nC,\\
 \Var(L_{-i}^n(t))
 &=n\lambda\E_F[\min\{t,T\}v(Z)^2]
 \le n\lambda\E_F[T v(Z)^2]=nM_2 .
\end{align*}
Both inequalities become equalities for \(t\ge t_{\max}\).
The lower mean at startup helps the tagged EV because TRP reduces
rates only when the load exceeds \(nC\). Including the tagged EV's
own contribution \(v(z)\), we obtain
\begin{align}
 \E[(L_{-i}^n(t)+v(z)-nC)^+]
 &\le \E\abs{L_{-i}^n(t)-\E L_{-i}^n(t)}+v(z)\notag\\
 &\le\sqrt{\Var(L_{-i}^n(t))}+v(z)
 \le\sqrt{nM_2}+1 .
 \label{eq:ec-trp-overload}
\end{align}
The second line uses Cauchy--Schwarz and \(v(z)\le1\). These two
terms explain the numerator of \(\varepsilon_n\) in
\eqref{eq:target-error-constant}.

\emph{The tagged EV's loss in log utility.}
Write \(X=X^{n,\mathrm{TRP};a,z}\) and \(x_*=x^{\mathrm{PF}}(z)\).
While the tagged EV is parked the scaling factor is
\(h^n(t)=\min\{1,nC/(L_{-i}^n(t)+v(z))\}\).
Jensen's inequality bounds the loss in log utility over the stay by
the time average of \(-\log h^n(t)\). This lets us use the fixed-time
bound \eqref{eq:ec-trp-overload} even though successive loads share
many of the same EVs. In detail,
\begin{align*}
 0\le\log\frac{x_*}{X}
 &=-\log\left(\frac1\vartheta\int_a^{a+\vartheta}h^n(t)\,dt\right)
 \le\frac1\vartheta\int_a^{a+\vartheta}[-\log h^n(t)]\,dt\\
 &=\frac1\vartheta\int_a^{a+\vartheta}
   \left(\log\frac{L_{-i}^n(t)+v(z)}{nC}\right)^+dt\\
 &\le\frac1{\vartheta nC}\int_a^{a+\vartheta}
    (L_{-i}^n(t)+v(z)-nC)^+\,dt .
\end{align*}
The last step uses \((\log y)^+\le(y-1)^+\) for \(y>0\).
By Tonelli's theorem and \eqref{eq:ec-trp-overload},
\begin{equation}
 \E\left[\log\frac{x_*}{X}\right]
 \le\frac{\vartheta(\sqrt{nM_2}+1)}{\vartheta nC}
 =\varepsilon_n
 \qquad (a>0,\ z\in\mathcal Z).
 \label{eq:target-log-loss}
\end{equation}

\emph{Convergence to PF targets.}
Since \(0<X\le x_*\le1\), putting \(y=X/x_*\) gives
\[
 |X-x_*|=x_*(1-y)\le1-y\le-\log y=\log(x_*/X).
\]
Apply \eqref{eq:ualr-insertion-identity} with
\(g(z,x)=|x-x^{\mathrm{PF}}(z)|\).
The uniform bound \eqref{eq:target-log-loss} implies
\(\mathcal E_{n,H}(\pi^{\mathrm{TRP}})\le\varepsilon_n\) for every \(H>0\).
Taking the limit superior in \(H\) and using
\(\varepsilon_n=\sqrt{M_2}/(C\sqrt n)+1/(nC)\to0\) proves part~\textup{(i)}.

\emph{Asymptotic welfare optimality.}
Apply \eqref{eq:ualr-insertion-identity} again, now to
\(g(z,x)=w(\log(x^{\mathrm{PF}}(z)/x))^+\), with value \(+\infty\)
at zero. Under TRP the positive part equals the full difference in
log utility. By \eqref{eq:target-log-loss} the expected sum divided by
\(n\lambda H\) is at most \(w_{\max}\varepsilon_n\). The target log
utilities are integrable by \eqref{eq:ec-pf-floor}, so the realized
log utilities are integrable as well. Using \eqref{eq:ec-type-sum}
for the target utilities gives
\begin{align*}
 0\le V^{\mathrm{PF}}(C)-J_{n,H}(\pi^{\mathrm{TRP}})
 &=\frac1{nH}\E\sum_{i\in\mathcal I_H^n}
 W_i^n\log\frac{x^{\mathrm{PF}}(Z_i^n)}{X_i^{n,\mathrm{TRP}}}
 \le\lambda w_{\max}\varepsilon_n .
\end{align*}
The factor \(\lambda\) converts the bound per arrival to the welfare
normalization. For fixed \(n\), taking the limit superior of the
difference on the left replaces \(J_{n,H}\) by its limit inferior
\(J_n\). The bound is independent of \(H\) and tends to zero as
\(n\to\infty\). Theorem~\ref{thm:universal-upper-bound} then gives
asymptotic optimality.

\emph{Unused capacity under TRP.}
Without a tagged EV, \(L^n(t)\) has the law of \(L_{-i}^n(t)\).
Since TRP uses \(\min\{L^n(t),nC\}\), for \(t\ge t_{\max}\) the expected
fraction of unused capacity satisfies
\[
 \frac{\E[(nC-L^n(t))^+]}{nC}
 \le \frac{\E\abs{L^n(t)-\E L^n(t)}}{nC}
 \le \frac{\sqrt{nM_2}}{nC}.
\]
The initial \(t_{\max}\) units of time have vanishing weight in the
long-run average.
\Halmos
\endproof

\section{Comparing Charging Systems under Different Capacities}
\label{sec:ec-comparison}

Under WPS and FIP, a change in the service of one EV can affect which
EVs compete for power later. To bound the cumulative effect, we run
the same policy on the same arrivals in two systems. The actual station
has capacity \(nC\). In the reference system we fix the WPS multiplier
at \(1/\eta^\star\) or the FIP cutoff at \(\eta^\star\). Each EV then
follows a schedule determined by its own type and arrival time. We set
the reference capacity at each instant equal to the sum of the rates
these schedules require.

Sections~\ref{sec:ec-wps} and~\ref{sec:ec-proof-fip-optimality} verify
that each reference schedule delivers the target work to every EV.
Lemma~\ref{lem:ualr-capacity-comparison} bounds differences in work
by cumulative differences in capacity. Lemma~\ref{lem:ec-reference-deviation}
uses the fluctuations of the reference capacity to bound the mean
absolute deviation from PF targets. Lemma~\ref{lem:ec-welfare} gives
the welfare bound once we control very small service fractions.

\subsection{A Bound on Differences in Residual Work}
\label{subsec:ec-comparison}

\emph{What to compare.}
Fix locally finite arrival times and EV types. The comparison in this
subsection is deterministic. The two systems have the same labels,
types, arrival times, and physical departure times, and hence the same
parked set \(\mathcal B(t)\). Their active sets may differ.
Allow a common finite initial population with possibly different
amounts of residual work. For an initially parked EV, \(0<\tau_i(0)\le
T_i\), \(a_i=\tau_i(0)-T_i\), \(d_i=\tau_i(0)\), and in each system
\[
 0\le\sigma_i(0)\le B_i,\qquad
 0\le B_i-\sigma_i(0)\le T_i-\tau_i(0).
\]
Each new EV enters both systems with residual work \(B_i\).
Before arrival set its residual work equal to \(B_i\). After departure
hold it at the value at departure. This last convention lets us
compare the service of EVs that leave at different times by evaluating
a single sum at the end of the observation period.

Use tildes for the second system. Write \(c(t),\widetilde c(t)\) for
the nonnegative, measurable, locally integrable capacities and
\(U(t)=\sum_i u_i(t)\), \(\widetilde U(t)=\sum_i\widetilde u_i(t)\)
for the total rates. Suppose residual work is locally absolutely
continuous and follows \eqref{eq:residual-dynamics}. Rates lie in
\([0,1]\), vanish outside each EV's active period, and satisfy
\(U\le c\), \(\widetilde U\le\widetilde c\) almost everywhere.

\emph{How capacity affects an individual rate.}
Suppress \(t\). Write \(p\) for the reciprocal of the WPS multiplier
or the FIP cutoff. With this convention, a larger \(p\) makes service
more restrictive under both policies. Set \(p=0\) when all active
EVs can charge at rate one. For \(0<c<|\mathcal A|\), the two
policies use \(p\) as shown below.
\begin{center}
\smallskip
\renewcommand{\arraystretch}{1.16}
\setlength{\tabcolsep}{9pt}
\begin{tabular}{@{}lll@{}}
\toprule
 & WPS & FIP \\
\midrule
Common parameter \(p\) & \(1/\alpha\) & Index cutoff \(\eta\) \\
Weight or index & \(q_i=W_i/T_i\) & \(I_i=(W_i/B_i)\sigma_i/\tau_i\) \\
Rate of active EV \(i\) & \(\min\{1,q_i/p\}\)
 & \(1\) if \(I_i>p\), \(0\) if \(I_i<p\) \\
At equality & \(1\) if \(q_i=p\) & Tie rule \eqref{eq:ualr-clipped-tie} if \(I_i=p\) \\
\bottomrule
\end{tabular}
\end{center}
Suppose a parked EV \(i\) has received less work in the first system,
so \(\sigma_i>\widetilde\sigma_i\). If it is active in both systems,
its WPS weight is the same in both and its FIP index is higher in
the first. When \(p\le\widetilde p\), either policy therefore gives
this EV at least as high a rate in the first system. If it has already
completed charging in the second, its rate there is zero and the same
comparison holds. This compares the \emph{same} EV across systems.
Other EVs at the station can still have higher priority.

We state the two properties needed for the comparison independently
of the policy. When both capacities are positive, suppose there are
numbers \(p,\widetilde p\ge0\) such that
\begin{align}
 p>0&\ \Longrightarrow\ U=c,\qquad
 \widetilde p>0\ \Longrightarrow\ \widetilde U=\widetilde c,
 \label{eq:ec-binding}\\
 \sigma_i>\widetilde\sigma_i,\quad p\le\widetilde p
 &\ \Longrightarrow\ u_i\ge\widetilde u_i
 \qquad(i\in\mathcal B(t)).
 \label{eq:ec-rate-order}
\end{align}
Require \eqref{eq:ec-rate-order} also with the systems exchanged.
Condition~\eqref{eq:ec-binding} says that a positive \(p\) requires
full use of capacity. Condition~\eqref{eq:ec-rate-order} allows an EV
to have completed charging in just one system. We verify both
conditions for WPS in Section~\ref{subsec:ec-wps-reference} and for
FIP in Section~\ref{subsec:ualr-comparison}.

\begin{lemma}[A bound on differences in residual work]
\label{lem:ualr-capacity-comparison}
Under the preceding conditions, if \eqref{eq:ec-binding} and
\eqref{eq:ec-rate-order} hold almost everywhere when both capacities
are positive, then the sum of absolute differences in residual work
\begin{equation}
 D(t)=\sum_{i:a_i\le t}|\sigma_i(t)-\widetilde\sigma_i(t)|
 \label{eq:ualr-residual-distance}
\end{equation}
satisfies, for \(0\le s\le t\),
\begin{equation}
 D(t)\le D(s)+\int_s^t|c(v)-\widetilde c(v)|\,dv .
 \label{eq:ualr-capacity-comparison}
\end{equation}
\end{lemma}

\proof{Proof.}
\emph{Separating the two directions of the difference.}
At a given time, \eqref{eq:ec-rate-order} controls the rate of each
EV that has received less work in the system with the smaller \(p\).
Which system has the smaller \(p\) can change over time. We therefore
keep separate sums for the EVs that have received less work in the
first system and those that have received less in the second.

On a bounded interval we can sum over a fixed finite set of EVs,
because the difference for each new arrival is zero up to its arrival.
Write \(f_i=\sigma_i-\widetilde\sigma_i\) and define
\[
 D_+=\sum_i f_i^+,\qquad D_-=\sum_i(-f_i)^+,\qquad D=D_++D_-.
\]
These sums are absolutely continuous. For an absolutely continuous
function \(f\), its derivative vanishes almost everywhere on
\(\{f=0\}\). Indeed, each zero where \(f'\) exists and is nonzero is
isolated in the zero set, and there are at most countably many such
points. At a zero with \(f'=0\), the bound \(|f^+|\le|f|\) gives
\((f^+)'=0\). It follows that
\((f^+)'=\mathbf1_{\{f>0\}}f'\) almost everywhere.

Let \(\mathcal I_+(t)\) and \(\mathcal I_-(t)\) consist of the parked
EVs with \(f_i(t)>0\) and \(f_i(t)<0\), respectively. The extensions
before arrival and after departure have zero derivative. Therefore,
for almost every \(t\),
\begin{align}
 \dot D_+&=\sum_{i\in\mathcal I_+(t)}(\widetilde u_i-u_i),
 &\dot D_-&=\sum_{i\in\mathcal I_-(t)}(u_i-\widetilde u_i).
 \label{eq:ec-directional-rates}
\end{align}
The key is that the \emph{signed} difference \(D_+-D_-=\sum_i f_i\)
changes only through the total charging rates. Its derivative is
\(\widetilde U-U\). We can therefore express \(\dot D\) using either
one of the two sums and the total rates,
\begin{equation}
 \dot D=2\dot D_++U-\widetilde U
       =2\dot D_-+\widetilde U-U .
 \label{eq:ec-two-directions}
\end{equation}

\emph{Bounding the rate of change.}
Fix a time when the displayed identities and the allocation conditions
hold. If either capacity is zero, \eqref{eq:ec-directional-rates} gives
\(\dot D\le U+\widetilde U\le c+\widetilde c=|c-\widetilde c|\).
When both capacities are positive, consider three cases.
\begin{itemize}
 \item If \(p<\widetilde p\), each EV in \(\mathcal I_+(t)\) receives
 at least as high a rate in the first system by \eqref{eq:ec-rate-order}.
 Thus \(\dot D_+\le0\). Since \(\widetilde p>0\), the second system
 uses all its capacity. The first expression in \eqref{eq:ec-two-directions}
 gives \(\dot D\le U-\widetilde U\le c-\widetilde c\).
 \item If \(p>\widetilde p\), the exchanged condition gives
 \(\dot D_-\le0\) and \(p>0\) implies \(U=c\). The second expression
 gives \(\dot D\le\widetilde U-U\le\widetilde c-c\).
 \item If \(p=\widetilde p\), both rate comparisons apply, so that
 \(\dot D_+\le0\) and \(\dot D_-\le0\). Thus \(\dot D\le0\).
\end{itemize}
In every case \(\dot D\le|c-\widetilde c|\). Integrating over
\([s,t]\) proves \eqref{eq:ualr-capacity-comparison}.
\Halmos
\endproof

We use the lemma in two ways. At equal capacities, \(D\) cannot
increase. Two candidate solutions starting from the same state must
therefore have identical residual work at every time and, by the
dynamics, identical rates almost everywhere. This gives uniqueness
in the construction of FIP. At different capacities, the integral in
\eqref{eq:ualr-capacity-comparison} bounds the combined effect of
past capacity differences on all EVs, including those already gone.

\subsection{From Capacity Differences to Target Deviations}
\label{subsec:ec-target-deviations}

Return to the initially empty system with arrival rate \(n\lambda\)
and capacity \(nC\). Fix a policy \(\pi\). Our choice of reference
rates must meet two requirements. Each EV must receive its target
work, and the rates must satisfy the comparison conditions when we
give the reference system exactly the capacity they use.

For type \(z=(b,\vartheta,w)\)
let \(u_z^{\mathrm{ref}}(s)\) be a jointly measurable function of \(z\)
and elapsed time \(s\), taking values in \([0,1]\) and zero outside
\([0,\vartheta)\). Suppose
\begin{equation}
 \int_0^\vartheta u_z^{\mathrm{ref}}(s)\,ds=b x^{\mathrm{PF}}(z).
 \label{eq:ec-reference-work}
\end{equation}
The corresponding residual work is \(b-\int_0^s u_z^{\mathrm{ref}}(v)\,dv\)
during the stay, with the extensions of Section~\ref{subsec:ec-comparison}.
Nonnegative rates and \eqref{eq:ec-reference-work} keep it nonnegative.
If it reaches zero early, the integral already equals \(b\), so all
subsequent rates vanish almost everywhere.

Use the same arrivals and types in both systems. Set
\(u_i^{n,\mathrm{ref}}(t)=u_{Z_i^n}^{\mathrm{ref}}(t-a_i^n)\)
and choose the reference capacity to be
\begin{equation}
 L_{\mathrm{ref}}^n(t)=\sum_{i\in\mathcal B^n(t)}
 u_{Z_i^n}^{\mathrm{ref}}(t-a_i^n).
 \label{eq:ualr-reference-load}
\end{equation}
This capacity is locally integrable since each rate is at most one
and there are locally finitely many arrivals. By
\eqref{eq:ec-poisson-mean-age}, the target work in
\eqref{eq:ec-reference-work} determines the mean reference capacity
once \(t\ge t_{\max}\). The timing of service enters the variance
through the integral of the squared rate. Accordingly, define
\begin{equation}
 M_\pi=\lambda\E_F\left[\int_0^T
       (u_Z^{\mathrm{ref}}(s))^2\,ds\right]
 \le\lambda\E_F[Bx^{\mathrm{PF}}(Z)]=C .
 \label{eq:ec-reference-second-moment}
\end{equation}
The inequality uses \(u^2\le u\) on \([0,1]\) and
\eqref{eq:ec-reference-work}.

\begin{lemma}[From capacity differences to target deviations]
\label{lem:ec-reference-deviation}
Suppose the actual and reference systems above satisfy the conditions
of Lemma~\ref{lem:ualr-capacity-comparison} with capacities \(nC\) and
\(L_{\mathrm{ref}}^n(t)\). Then for every \(H>0\),
\begin{equation}
 \sum_{i\in\mathcal I_H^n} B_i^n
       \abs{X_i^{n,\pi}-x^{\mathrm{PF}}(Z_i^n)}
 \le \int_0^{H+t_{\max}}\abs{nC-L_{\mathrm{ref}}^n(t)}\,dt .
 \label{eq:ec-common-path}
\end{equation}
Under the marked Poisson model this gives
\begin{equation}
 \mathcal E_{n,H}(\pi)
 \le \frac{Ct_{\max}}{\lambda b_{\min}H}
 +\frac{1+t_{\max}/H}{\lambda b_{\min}}\sqrt{\frac{M_\pi}{n}} .
 \label{eq:ec-common-deviation}
\end{equation}
\end{lemma}

\proof{Proof.}
\emph{Work delivered by departure.}
For \(i\in\mathcal I_H^n\), the two amounts of residual work at departure
are \(B_i^n(1-X_i^{n,\pi})\) and
\(B_i^n(1-x^{\mathrm{PF}}(Z_i^n))\), respectively. Their absolute
difference is the \(i\)th summand in \eqref{eq:ec-common-path}.
Every such EV has departed by \(H+t_{\max}\), and its difference
remains in \(D(H+t_{\max})\). EVs arriving after \(H\) can contribute
other nonnegative terms to \(D\). Thus
\[
 \sum_{i\in\mathcal I_H^n} B_i^n\abs{X_i^{n,\pi}-x^{\mathrm{PF}}(Z_i^n)}
 \le D(H+t_{\max})
 \le D(0)+\int_0^{H+t_{\max}}\abs{nC-L_{\mathrm{ref}}^n(t)}\,dt.
\]
Both systems start empty, so \(D(0)=0\).

\emph{Fluctuations of the reference capacity.}
The right side of \eqref{eq:ec-common-path} contains only the reference
capacity and the constant \(nC\). Each term in the reference capacity
depends solely on one EV's arrival time and type.
Equations~\eqref{eq:ec-poisson-mean-age} and~\eqref{eq:ec-poisson-var-age}
with \(\phi_z=u_z^{\mathrm{ref}}\) yield
\begin{align}
 \E L_{\mathrm{ref}}^n(t)
 &=n\lambda\E_F\left[\int_0^{\min\{t,T\}}u_Z^{\mathrm{ref}}(s)\,ds\right]
 \le nC,\label{eq:ualr-reference-mean}\\
 \Var(L_{\mathrm{ref}}^n(t))
 &=n\lambda\E_F\left[\int_0^{\min\{t,T\}}
                 (u_Z^{\mathrm{ref}}(s))^2\,ds\right]
 \le nM_\pi .\label{eq:ualr-reference-variance}
\end{align}
Extending each integral to \(T\) gives the indicated upper bounds by
\eqref{eq:ec-reference-work} and \eqref{eq:ec-reference-second-moment}.
For \(t\ge t_{\max}\) both become equalities. For all \(t\), the triangle
inequality and Cauchy--Schwarz give
\begin{align*}
 \E\abs{nC-L_{\mathrm{ref}}^n(t)}
 &\le nC-\E L_{\mathrm{ref}}^n(t)
     +\E\abs{L_{\mathrm{ref}}^n(t)-\E L_{\mathrm{ref}}^n(t)}\\
 &\le nC\mathbf1_{\{t<t_{\max}\}}+\sqrt{nM_\pi}.
\end{align*}
The first term accounts for the empty initial station and contributes
only over the first \(t_{\max}\) units of time. The second bounds
fluctuations around the mean throughout the interval. To pass from
work to service fractions, use \(B_i^n\ge b_{\min}\) in
\eqref{eq:ec-common-path}. Tonelli's theorem then gives
\begin{align*}
 n\lambda H b_{\min}\mathcal E_{n,H}(\pi)
 &\le \int_0^{H+t_{\max}}\E\abs{nC-L_{\mathrm{ref}}^n(t)}\,dt\\
 &\le nCt_{\max}+(H+t_{\max})\sqrt{nM_\pi}.
\end{align*}
Dividing by \(n\lambda H b_{\min}\) proves \eqref{eq:ec-common-deviation}.
For fixed \(n\), the contribution of the initial period vanishes as
\(H\to\infty\). The remaining bound is of order \(n^{-1/2}\) because
the standard deviation grows at most as \(\sqrt n\) and the arrival
rate grows as \(n\).
\Halmos
\endproof

\subsection{From Target Deviations to Welfare}
\label{subsec:ec-welfare}

The previous lemma controls average deviations in service fractions.
Even a few EVs receiving very little service can have a large effect
on log utility. Choose a threshold \(\delta_\pi\) no greater than any
PF target. Replacing a terminal service fraction \(X\) by
\(\max\{X,\delta_\pi\}\) can only reduce its distance from the target
and puts it in the range where the logarithm has bounded slope.
The resulting increase in log utility is exactly
\((\log(\delta_\pi/X))^+\). The next lemma separates
this quantity from the part already controlled by
Lemma~\ref{lem:ec-reference-deviation}.

\begin{lemma}[From target deviations to welfare]
\label{lem:ec-welfare}
Fix \(n\) and an admissible policy \(\pi\) for which the tagged EV's
outcome is measurable as in \eqref{eq:ualr-insertion-identity}.
Suppose there are \(0<\delta_\pi\le\inf_{z\in\mathcal Z}x^{\mathrm{PF}}(z)\)
and \(R_n^\pi<\infty\) such that
\begin{equation}
 \E\left[\left(\log\frac{\delta_\pi}{X^{n,\pi;a,z}}\right)^+\right]
 \le R_n^\pi
 \qquad (a>0,\ z\in\mathcal Z),
 \label{eq:ec-tagged-log}
\end{equation}
where the integrand is \(+\infty\) at zero. For every \(H>0\) the
weighted log utilities of arrivals in \((0,H]\) have an integrable
sum and
\begin{equation}
 \abs{J_{n,H}(\pi)-V^{\mathrm{PF}}(C)}
 \le\frac{\lambda w_{\max}}{\delta_\pi}\mathcal E_{n,H}(\pi)
       +\lambda w_{\max} R_n^\pi .
 \label{eq:ec-common-welfare}
\end{equation}
If \eqref{eq:ec-common-deviation} also holds, then
\begin{equation}
 0\le V^{\mathrm{PF}}(C)-J_n(\pi)
 \le\frac{w_{\max}}{b_{\min}\delta_\pi}\sqrt{\frac{M_\pi}{n}}
     +\lambda w_{\max}R_n^\pi .
 \label{eq:ec-common-gap}
\end{equation}
\end{lemma}

\proof{Proof.}
\emph{Positive service and integrability.}
Apply \eqref{eq:ualr-insertion-identity} to the nonnegative function
\(g(z,x)=(\log(\delta_\pi/x))^+\). The uniform bound in
\eqref{eq:ec-tagged-log} gives
\begin{equation}
 \frac1{n\lambda H}\E\sum_{i\in\mathcal I_H^n}
     \left(\log\frac{\delta_\pi}{X_i^{n,\pi}}\right)^+\le R_n^\pi .
 \label{eq:ec-window-log}
\end{equation}
A zero service fraction would make this sum infinite. Thus all these
EVs receive positive service almost surely. For \(0<x\le1\),
\[
 -\log x=-\log\max\{x,\delta_\pi\}
          +\left(\log\frac{\delta_\pi}{x}\right)^+
 \le -\log\delta_\pi+\left(\log\frac{\delta_\pi}{x}\right)^+ .
\]
Summing and using \(\E A^n(H)=n\lambda H\) bounds the expected sum
of absolute weighted log utilities by
\(n\lambda H w_{\max}(-\log\delta_\pi+R_n^\pi)<\infty\).

\emph{Bounding the difference in welfare.}
For \(x_*=x^{\mathrm{PF}}(z)\) put \(x'=\max\{x,\delta_\pi\}\).
Both \(x'\) and \(x_*\) belong to \([\delta_\pi,1]\), and
\(|x'-x_*|\le|x-x_*|\) because \(x_*\ge\delta_\pi\). The triangle
inequality and the derivative bound \(1/v\le1/\delta_\pi\) on that
interval yield
\begin{align*}
 |\log x-\log x_*|
 &\le |\log x'-\log x_*|+\log x'-\log x\\
 &\le \frac{|x'-x_*|}{\delta_\pi}
        +\left(\log\frac{\delta_\pi}{x}\right)^+
 \le \frac{|x-x_*|}{\delta_\pi}
        +\left(\log\frac{\delta_\pi}{x}\right)^+ .
\end{align*}
By \eqref{eq:ec-type-sum}, the expected sum of weighted target log
utilities is \(nH V^{\mathrm{PF}}(C)\). We can now subtract the two
integrable sums. Taking absolute values and bounding \(W_i^n\) by
\(w_{\max}\) gives
\begin{align*}
 \abs{J_{n,H}(\pi)-V^{\mathrm{PF}}(C)}
 &\le\frac{w_{\max}}{nH}\E\sum_{i\in\mathcal I_H^n}
   \left[\frac{\abs{X_i^{n,\pi}-x^{\mathrm{PF}}(Z_i^n)}}{\delta_\pi}
        +\left(\log\frac{\delta_\pi}{X_i^{n,\pi}}\right)^+\right]\\
 &\le\frac{\lambda w_{\max}}{\delta_\pi}\mathcal E_{n,H}(\pi)
      +\lambda w_{\max} R_n^\pi ,
\end{align*}
where the last line uses \eqref{eq:cohort-target-deviation} and
\eqref{eq:ec-window-log}. The factor \(\lambda\) converts both bounds
per arrival to the welfare normalization. When
\eqref{eq:ec-common-deviation} holds, substitution cancels \(\lambda\)
in the first term, giving
\begin{equation}
 \abs{J_{n,H}(\pi)-V^{\mathrm{PF}}(C)}
 \le\frac{w_{\max}}{b_{\min}\delta_\pi}
 \left[\frac{Ct_{\max}}H+
       \left(1+\frac{t_{\max}}H\right)\sqrt{\frac{M_\pi}{n}}\right]
 +\lambda w_{\max}R_n^\pi .
 \label{eq:ec-window-welfare}
\end{equation}
For fixed \(n\), the limit superior of
\(V^{\mathrm{PF}}(C)-J_{n,H}(\pi)\) equals
\(V^{\mathrm{PF}}(C)-J_n(\pi)\). It is bounded above by the limit of
the right side of \eqref{eq:ec-window-welfare}. Theorem~\ref{thm:universal-upper-bound}
gives the lower bound of zero for the long-run gap. This proves
\eqref{eq:ec-common-gap} without assigning a sign to the finite-window
difference.
\Halmos
\endproof

\section{Weighted Processor Sharing}
\label{sec:ec-wps}

Under WPS, each EV keeps the same rate weight throughout its stay.
At the actual station, the active set determines the multiplier that
allocates the available capacity. In the reference system, we fix the
multiplier to deliver each EV's target work and let capacity vary.
The two systems can have different active sets because the same EV
can finish charging at different times.

\subsection{Proof of Proposition~\ref{prop:wps-properties}}
\label{sec:ec-proof-wps-properties}

\proof{Proof.}
\emph{Allocating capacity for a given active set.}
Fix a capacity \(c=nC>0\), a feasible finite initial population,
and locally finite arrivals. Suppress \(n\) and the policy superscript
on individual quantities. At a given time, write \(\mathcal A\) for
the active set. When \(|\mathcal A|\le c\), every active EV receives
rate one, including the case of equality. When \(|\mathcal A|>c\),
consider
\[
 S(\alpha)=\sum_{i\in\mathcal A}\min\{1,\alpha q_i\},
 \qquad q_i=W_i/T_i>0,\qquad \alpha\ge0 .
\]
This continuous function starts at zero and reaches \(|\mathcal A|\)
at \(\max_{i\in\mathcal A}1/q_i\). Whenever \(S(\alpha)<|\mathcal A|\),
at least one summand is below one and increases strictly for any increase
in \(\alpha\) from this value. Thus there is a unique finite solution of
\(S(\alpha)=c\). It is measurable in the observed records, since it equals
\(\inf\{v\in\mathbb Q:v\ge0,\ S(v)\ge c\}\).
Together the two cases give rates in \([0,1]\) summing to
\(\min\{c,|\mathcal A|\}\).

\emph{Updating the active set.}
Only an arrival, a charging completion, or a physical departure can
change the active set. After processing all events at a time \(t\),
keep the rates fixed until the next event.
An active EV with rate \(u_i>0\) would complete at
\(t+\sigma_i(t)/u_i\) if its rate remained fixed. Take the earliest
such time or physical departure, and update sooner if an arrival is
observed. At an update, remove departed and completed EVs from the
active set, include new arrivals, and recompute the rates. Between
updates the active set and all weights stay fixed, so
\eqref{eq:wps-policy}--\eqref{eq:wps-clearing} require precisely these
constant rates. Stopping at the first completion keeps residual work
nonnegative. Each EV contributes at most one arrival, one completion,
and one departure. On a bounded interval only finitely many updates
are therefore needed. Induction over them gives unique residual work
at every time and unique rates almost everywhere.

\emph{Information used by the policy.}
Scheduled events use only the current records, and new arrivals trigger
updates when observed. The resulting rates are adapted and
right-continuous, hence progressively measurable. Rates vanish outside
the active periods. This proves admissibility and work conservation.
For a fixed number of records on \((0,H+t_{\max}]\), ordering events,
computing rates and completion times, and integrating the constant
rates involve finitely many Borel operations. Partitioning by the record
count and including the tagged EV gives the measurability required in
\eqref{eq:ualr-insertion-identity}.
\Halmos
\endproof

\subsection{Charging Rates in the Reference System}
\label{subsec:ec-wps-reference}

\proof{Proof of Theorem~\ref{thm:wps-optimality}\textup{(i)}.}
\emph{Choosing the reference multiplier.}
For type \(z=(b,\vartheta,w)\), the target work is
\(\min\{b,w/\eta^\star\}\). Temporarily ignore the rate limit and
suppose the EV charges throughout its stay. A constant multiplier
\(\alpha\) and rate weight \(q(z)\) would then deliver
\(\alpha q(z)\vartheta\) units of work. Matching the term
\(w/\eta^\star\) for every type requires
\[
 \alpha q(z)\vartheta=\frac{w}{\eta^\star}
 \quad\Longleftrightarrow\quad
 \alpha q(z)=\frac{1}{\eta^\star}\,\frac{w}{\vartheta}.
\]
Taking the type-dependent factor as the WPS weight \(q(z)=w/\vartheta\)
leaves \(1/\eta^\star\) as the common reference multiplier. Stopping
service at completion enforces the cap \(b\) on delivered work.

\emph{Accounting for the rate limit and early completion.}
With the rate limit, the reference rate while active is
\(r(z)=\min\{1,w/(\eta^\star\vartheta)\}\).
The EV stops charging when its request is met or it departs, whichever
occurs first. Thus the duration of service and the reference rate at
elapsed time \(s\) are
\begin{equation}
 \ell(z)=\min\{\vartheta,b/r(z)\},\qquad
 u_z^{\mathrm{ref}}(s)=r(z)\mathbf1_{\{0\le s<\ell(z)\}} .
 \label{eq:wps-reference-rate}
\end{equation}
These are measurable functions. The delivered work is
\begin{align*}
 r(z)\ell(z)
 &=\min\{\vartheta r(z),b\}
 =\min\{\vartheta,w/\eta^\star,b\}\\
 &=\min\{b,w/\eta^\star\}=b x^{\mathrm{PF}}(z),
\end{align*}
where \(b\le\vartheta\) removes \(\vartheta\) from the minimum. This
proves \eqref{eq:ec-reference-work}, including when the EV finishes
before departure.

\emph{Verifying the WPS allocation.}
To apply Lemma~\ref{lem:ec-reference-deviation}, we must check that
WPS itself would choose these rates if given their sum as capacity.
If some active EV receives less than one,
the capacity is less than the number of active EVs, and \(1/\eta^\star\)
is the unique multiplier solving \eqref{eq:wps-clearing} at that
capacity. If every active EV receives one, the convention
\(\alpha=+\infty\) gives exactly the same rates as the fixed multiplier.
When there are no active EVs, both the rates and the reference capacity
are zero. Thus WPS with this capacity reproduces the reference rates.

\emph{Comparing the rates.}
Consider two WPS systems at a time when both capacities are positive.
In each system take \(p=1/\alpha\), with \(p=0\) when every active
EV receives one. A positive \(p\) entails a finite multiplier and full
use of capacity, giving \eqref{eq:ec-binding}. Suppose
\(\sigma_i>\widetilde\sigma_i\) for a parked EV and \(p\le\widetilde p\).
The EV is active in the first system. If \(\widetilde\sigma_i=0\),
then \(\widetilde u_i=0\le u_i\). Otherwise it is active in both, has
the same weight \(q_i\), and \(\alpha\ge\widetilde\alpha\). Hence
\[
 u_i=\min\{1,\alpha q_i\}\ge
       \min\{1,\widetilde\alpha q_i\}=\widetilde u_i .
\]
Exchanging the systems proves the other direction of
\eqref{eq:ec-rate-order}. Lemma~\ref{lem:ualr-capacity-comparison}
already covers a zero capacity.

\emph{Convergence to PF targets.}
We can now apply Lemma~\ref{lem:ec-reference-deviation}. By
\eqref{eq:wps-reference-rate} the integral of the squared rate is
\(r(z)^2\ell(z)=r(z)b x^{\mathrm{PF}}(z)\). Consequently
\[
 M_{\pi^{\mathrm{WPS}}}
 =\lambda\E_F[r(Z)^2\ell(Z)]
 =\lambda\E_F[r(Z)B x^{\mathrm{PF}}(Z)]=C_r .
\]
Substituting this identity into \eqref{eq:ec-common-deviation} gives
\eqref{eq:wps-error-bound}. In particular,
\[
 \limsup_{H\to\infty}\mathcal E_{n,H}(\pi^{\mathrm{WPS}})
 \le\frac1{\lambda b_{\min}}\sqrt{\frac{C_r}{n}}
 \longrightarrow0\qquad(n\to\infty).
\]
The comparison uses the reference multiplier only to construct the
reference rates. It requires no convergence of the multiplier at the
actual station.
\Halmos
\endproof

\subsection{A Lower Bound on the Terminal Service Fraction}
\label{subsec:ec-wps-welfare}

\proof{Proof of Theorem~\ref{thm:wps-optimality}\textup{(ii)}.}
Lemma~\ref{lem:ec-welfare} requires a bound on the contribution to
log utility from very small service fractions. Under WPS every active
EV receives a positive rate. We bound that rate from below using a
single count of all EVs that could compete with the tagged EV at any
point during its stay.

\emph{From the number of arrivals to a service guarantee.}
We add an EV \(i\) of type \(z=(b,\vartheta,w)\) at time \(a>0\)
and call it the tagged EV.
Let \(M_i\) count all arrivals, including the tagged EV, in
\([a-t_{\max},a+t_{\max}]\cap(0,\infty)\).
Any EV active during the tagged EV's stay must arrive no more than
\(t_{\max}\) before \(a\) and no later than \(a+\vartheta\).
Thus \(M_i\) bounds the number of active EVs throughout this stay.
The count is used only in the proof.

Write \(X=X^{n,\mathrm{WPS};a,z}\) and \(q_i=w/\vartheta\).
Set \(q_{\max}=w_{\max}/b_{\min}\). Since \(T_j\ge B_j\ge b_{\min}\), every
rate weight satisfies \(q_j\le q_{\max}\). At any time while \(i\) is active, either
all active EVs receive rate one or
\[
 nC=\sum_{j\in\mathcal A^{n,\mathrm{WPS}}(t)}
            \min\{1,\alpha^n(t)q_j\}
 \le \alpha^n(t)q_{\max}M_i .
\]
In the latter case \(\alpha^n(t)\ge nC/(q_{\max}M_i)\).
Both cases therefore give
\(u_i(t)\ge\min\{1,nCq_i/(q_{\max}M_i)\}\).
If the tagged EV completes early, \(X=1\).
Otherwise it remains active throughout its stay, and integrating yields
\[
 X\ge\frac{\vartheta}{b}
 \min\left\{1,\frac{nCq_i}{q_{\max}M_i}\right\}
 =\min\left\{\frac{\vartheta}{b},\frac{nCw}{b q_{\max}M_i}\right\}.
\]
Since \(\vartheta/b\ge1\), in either case
\begin{equation}
 X\ge\min\left\{1,\frac{nCw}{b q_{\max}M_i}\right\}>0 .
 \label{eq:wps-service-floor}
\end{equation}

\emph{When can service fall below \(\delta\)?}
The count \(M_i=1+N\) includes the tagged EV and a Poisson number
\(N\) of background EVs with mean \(\theta\le2n\lambda t_{\max}\).
Set \(K=2+2(e-1)\lambda t_{\max}\) to control the exponential moment
of \(M_i-nK\). By \eqref{eq:wps-constants}, \(\delta\le1\) and
\(\delta b q_{\max}/(Cw)\le 1/K\), so \(M_i\le nK\) guarantees
\(X\ge\delta\) for every type. Dividing \(\delta\) by the lower
bound in \eqref{eq:wps-service-floor} gives
\[
 \frac{\delta}{X}
 \le\max\left\{\delta,\frac{\delta b q_{\max}M_i}{nCw}\right\}
 \le\max\{1,M_i/(nK)\}.
\]
If \(M_i\le nK\), the positive part of \(\log(\delta/X)\) vanishes.
For \(M_i>nK\), use \(\log y\le y-1\), \(nK\ge1\), and \(v\le e^v\)
for \(v\ge0\) to get
\[
 \log\frac{M_i}{nK}\le\frac{M_i-nK}{nK}
 \le M_i-nK\le\exp(M_i-nK).
\]
In both cases \((\log(\delta/X))^+\le\exp(M_i-nK)\). Since
\(M_i=1+N\) and the Poisson exponential moment is
\(\E[e^N]=\exp\{\theta(e-1)\}\), we obtain
\begin{align*}
 \E\left[\left(\log\frac{\delta}{X}\right)^+\right]
 &\le \exp\{1-nK+\theta(e-1)\}\\
 &\le \exp\{1-nK+2n\lambda t_{\max}(e-1)\}
 =e^{1-2n}\le e^{-n}.
\end{align*}
The equality uses the definition of \(K\).
This estimate holds for every \(a,z\) and every \(n\ge1\).

\emph{Asymptotic welfare optimality.}
By \eqref{eq:ec-pf-floor} and \eqref{eq:wps-constants}, every PF
target is at least \(\delta\). Proposition~\ref{prop:wps-properties}
and its proof give admissibility and measurability. We have verified
\eqref{eq:ec-tagged-log} with \(\delta_\pi=\delta\) and \(R_n^\pi=e^{-n}\).
With \(M_\pi=C_r\) from part~\textup{(i)}, \eqref{eq:ec-window-welfare}
gives \eqref{eq:wps-window-welfare} and \eqref{eq:ec-common-gap} gives
\eqref{eq:wps-welfare-gap}. The constants are independent of \(n,H\),
and \(e^{-n}=O(n^{-1/2})\). Thus the long-run welfare gap vanishes
at the stated rate, proving asymptotic optimality by
\eqref{eq:policy-optimality-gap}.
\Halmos
\endproof

\section{Properties of the Fairness Index Policy}
\label{sec:ec-proofs-ualr}

Under FIP the indices can change order even while the active set
stays fixed. To construct a schedule without having to locate every
index crossing, we update priorities on a time grid and at station
events, then let the grid spacing tend to zero.

Two results support the construction in Proposition~\ref{prop:fip-properties}.
A linear program expresses priority through an inequality that we
can preserve in the limit. The capacity comparison in
Section~\ref{subsec:ec-comparison} then gives uniqueness.

\subsection{A Linear Programming Characterization of FIP Priorities}
\label{subsec:ec-fip-priorities}

At a fixed time, consider the linear program that maximizes the sum
of charging rates weighted by the EVs' current indices. An exchange
of power from a lower index to a higher one increases this objective
whenever the exchange is feasible.

Different update intervals may produce different completion times.
To compare allocations on the same feasible set, we include every
parked EV in the linear program and give a completed EV an index of
zero. Suppress the system and policy superscripts. For the parked
set \(\mathcal B\) and capacity \(c\ge0\), write
\begin{equation}
 I_i=\frac{W_i}{B_i}\frac{\sigma_i}{\tau_i},\quad i\in\mathcal B,
 \qquad
 \mathcal K_{\mathcal B}(c)
 =\left\{r\in[0,1]^{\mathcal B}:\sum_{i\in\mathcal B}r_i\le c\right\}.
 \label{eq:ualr-index-feasible}
\end{equation}
Each parked EV has \(\tau_i>0\). Its index is positive precisely when
it is active. We impose the stopping rule on the actual allocation \(u\).
Allowing a comparison vector \(r\) to give power to a completed EV
cannot improve the objective, since setting that rate to zero leaves
the objective unchanged and frees capacity.

\begin{lemma}[A linear programming characterization of FIP priorities]
\label{lem:ualr-variational}
For a feasible \(u\) with zero rates for completed EVs, the FIP priority
rule is equivalent to
\begin{equation}
 \sum_{i\in\mathcal B}I_i(u_i-r_i)\ge0
 \qquad\text{for all }r\in\mathcal K_{\mathcal B}(c).
 \label{eq:ualr-variational}
\end{equation}
In particular there is a cutoff \(\eta\ge0\) such that
\begin{equation}
 I_i>\eta\ \Longrightarrow\ u_i=1,\qquad
 I_i<\eta\ \Longrightarrow\ u_i=0,\qquad
 \eta\left(c-\sum_{i\in\mathcal B}u_i\right)=0.
 \label{eq:ualr-index-cutoff}
\end{equation}
\end{lemma}

\proof{Proof.}
\emph{The cutoff certifies optimality.}
Under the priority rule take \(\eta=0\) when all active EVs can
charge at rate one. If \(c=0\), all rates vanish and one can take
\(\eta=\max_{i\in\mathcal B}I_i\), with empty maximum zero.
In the remaining case the cutoff in \eqref{eq:ualr-priority-constraints}
satisfies \eqref{eq:ualr-index-cutoff}. To compare \(u\) with a
feasible \(r\), value station capacity at the cutoff \(\eta\).
The change in the objective separates into a sum over EVs and a
term for total capacity use,
\begin{align*}
 \sum_i I_i(r_i-u_i)
 &=\sum_i(I_i-\eta)(r_i-u_i)+\eta\left(\sum_i r_i-\sum_i u_i\right)\\
 &=\sum_i(I_i-\eta)(r_i-u_i)+\eta\left(\sum_i r_i-c\right)\le0 .
\end{align*}
Above the cutoff \(r_i-u_i\le0\), below it \(r_i-u_i\ge0\), and at
the cutoff the coefficient is zero. The last term is nonpositive by
feasibility. This proves \eqref{eq:ualr-variational}.

\emph{An improving exchange rules out a priority violation.}
Conversely, \eqref{eq:ualr-variational} says that \(u\) maximizes
\(\sum_i I_i r_i\) on \(\mathcal K_{\mathcal B}(c)\). Any unused
capacity could increase the objective if an active EV received less
than one. Thus all active EVs receive one if \(|\mathcal A|\le c\),
and otherwise the total rate is \(c\). If \(I_i>I_j\), \(u_i<1\), and
\(u_j>0\), shifting \(\min\{1-u_i,u_j\}>0\) units of rate from \(j\)
to \(i\) would strictly improve the objective. This rules out every
such pair.

For \(0<c<|\mathcal A|\), take \(\eta\) to be the \(\lceil c\rceil\)-th
largest active index. Fewer than \(c\) EVs have index strictly above
\(\eta\), so some EV at or below it must receive positive power. The
exchange argument forces every EV above it to receive one. At least
\(c\) EVs have index at or above \(\eta\). Giving power to an EV below
it would leave one of those EVs below full power, again contradicting
the exchange argument. This proves priority. At \(c=0\), feasibility
alone forces all rates to zero.
\Halmos
\endproof

Redistributing a fixed amount of power among EVs tied at the cutoff
leaves the linear objective unchanged. The linear program determines
how much power they share, and the tie rule \eqref{eq:ualr-clipped-tie}
determines how to divide it. Equivalently, for \(0<c<|\mathcal A|\),
the tie set \(G=\{i\in\mathcal A:I_i=\eta\}\), and remaining capacity
\(R=c-|\{i\in\mathcal A:I_i>\eta\}|\), the rates in
\eqref{eq:ualr-clipped-tie} are the unique solution to the strictly
convex weighted least-squares problem
\begin{equation}
 \min_{\substack{0\le r_i\le1,\ i\in G\\
                 \sum_{i\in G}r_i=R}}
 \sum_{i\in G}\frac{W_i}{2B_i\tau_i}
 \left(r_i-\frac{\sigma_i}{\tau_i}\right)^2.
 \label{eq:ualr-tie-selection}
\end{equation}
For each \(i\in G\), the partial derivative of this objective with
respect to \(r_i\) is \((1/\tau_i)\bigl((W_i/B_i)r_i-\eta\bigr)\),
the negative of the index derivative in \eqref{eq:ualr-index-drift}.
As verified in Step~1 of the proof of Proposition~\ref{prop:fip-properties}
below, the optimality conditions of \eqref{eq:ualr-tie-selection}
yield \eqref{eq:ualr-clipped-tie}, where the scalar \(s\) equals
the common index derivative for tied EVs with interior rates, whereas
EVs pinned at rate zero have index derivatives at most \(s\) and those
pinned at rate one have index derivatives at least \(s\).
When \(0<c<|\mathcal A|\) and no index equals the cutoff, every
positive rate is one. Taking the lowest index served in full as the
cutoff gives the same allocation.

\subsection{Comparing FIP under Different Capacities}
\label{subsec:ualr-comparison}

The comparison hinges on how the index of a given EV changes with
its own residual work. Consider any two candidate solutions satisfying
the dynamics, stopping conventions, and priority rule of FIP, with the data of
Section~\ref{subsec:ec-comparison}. Choose \(p=\eta\) and
\(\widetilde p=\widetilde\eta\) from \eqref{eq:ualr-index-cutoff}.
The last equality there gives \eqref{eq:ec-binding}. For a parked EV,
the remaining parking time is the same in both systems, so
\[
 I_i-\widetilde I_i
 =\frac{W_i}{B_i\tau_i}(\sigma_i-\widetilde\sigma_i).
\]
Suppose \(\sigma_i>\widetilde\sigma_i\) and \(\eta\le\widetilde\eta\).
If \(\widetilde u_i=0\), nonnegativity gives \(u_i\ge\widetilde u_i\),
including when the EV has completed charging in the second system.
If \(\widetilde u_i>0\), then
\[
 I_i>\widetilde I_i\ge\widetilde\eta\ge\eta .
\]
Priority in the first system forces \(u_i=1\ge\widetilde u_i\).
Even if the EV shares power at the cutoff in the second system,
it lies strictly above the cutoff in the first. Thus we need no
comparison between the two sets of tied EVs.
Exchanging the systems gives the reverse comparison.
Thus Lemma~\ref{lem:ualr-capacity-comparison} applies to any two such
solutions, regardless of how the rates at a tie were obtained.
We use this fact first at equal capacities for uniqueness, then at
different capacities in the proof of Theorem~\ref{thm:ualr-optimality}.

\subsection{Proof of Proposition~\ref{prop:fip-properties}}
\label{sec:ec-proof-fip-properties}

\proof{Proof.}
Fix a constant capacity \(c\ge0\), a feasible finite initial population
as in Section~\ref{subsec:ec-comparison}, locally finite arrivals, and
types in \(\mathcal Z\). For \(c=0\) all rates are zero and residual
work stays constant, so take \(c>0\). Throughout the construction the
station size is fixed. Only the update interval \(\Delta\) tends to zero.

Steps~1--2 construct feasible schedules and take a limit of the work
delivered to each EV. Steps~3--4 show that the limiting rates satisfy
both parts of FIP. We recover priority from the linear program and
the division of power at ties from the index derivatives. Step~5
proves uniqueness for the given inputs. Step~6 shows that the operator
can implement the schedule using only the information available at
each time.

\emph{Step 1. A measurable construction with finitely many updates.}
For \(\Delta>0\) update the rates at times \(0,\Delta,2\Delta,\ldots\)
and at every arrival, charging completion, and physical departure.
Process simultaneous events together. Apply the priority and tie rules
to the updated state, then keep the rates fixed until the next update.
At an update time \(t_k\) an active EV with positive rate would finish
at \(t_k+\sigma_i(t_k)/u_i(t_k)\) if its rate stayed fixed. Schedule
the earliest of these candidate times, known physical departures, and
the next grid point. An earlier arrival triggers an immediate update.
For a horizon \(H_0>0\), let \(\mathcal J\) contain the initial EVs
and those arriving by \(H_0\). There are at most
\(1+\lfloor H_0/\Delta\rfloor+3|\mathcal J|\) updates on \([0,H_0]\).
Between updates, rates satisfy both power limits. Updating at the first
completion keeps residual work nonnegative. The order of the indices
may change between updates, so priority is guaranteed at the updates
and must still be verified in the limit.

We verify that the rates at an update are Borel functions of the state.
If \(|\mathcal A|\le c\), all active EVs receive one. Otherwise the
\(\lceil c\rceil\)-th largest index, the EVs \(G\) tied at that cutoff
\(\eta\), and the remaining capacity \(R\) are measurable by finite
comparisons. It remains to choose the rates on \(G\) measurably.
We do so by finding a single multiplier for the remaining capacity.
Write \(\Phi(r)\) for the objective of
\eqref{eq:ualr-tie-selection}. On \(G\), \(W_i\sigma_i/(B_i\tau_i)=\eta\).
For a scalar \(s\), the derivative in coordinate \(r_i\) of
\(\Phi(r)+s(\sum_{j\in G}r_j-R)\) is
\[
 \frac{1}{\tau_i}\left(\frac{W_i}{B_i}r_i-\eta\right)+s.
\]
Its zero, clipped to \([0,1]\), minimizes the corresponding strictly
convex quadratic on that interval. Thus define
\[
 r_i(s)=\min\left\{1,\max\left\{0,
       \frac{B_i}{W_i}(\eta-\tau_i s)\right\}\right\},
 \qquad S_G(s)=\sum_{i\in G}r_i(s).
\]
If \(S_G(s)=R\), the multiplier term vanishes at \(r(s)\) and at every
other feasible allocation. Hence \(r(s)\) uniquely minimizes \(\Phi\)
subject to the sum constraint. For \(R=0\) or \(R=|G|\) feasibility
already fixes every rate. For \(0<R<|G|\), \(S_G\) is continuous
and nonincreasing with limits \(|G|\) and zero at the two ends of the
real line. Consequently
\[
 s_*=\inf\{v\in\mathbb Q:S_G(v)\le R\}
\]
is finite and satisfies \(S_G(s_*)=R\). For each real \(x\),
\(\{s_*<x\}=\bigcup_{v\in\mathbb Q,\,v<x}\{S_G(v)\le R\}\),
a countable union of Borel sets. This proves the claimed measurability
and confirms that \eqref{eq:ualr-clipped-tie} uniquely solves
\eqref{eq:ualr-tie-selection}.

\emph{Step 2. Compactness, dynamics, and feasibility.}
Even a small change in an index can switch an EV's rate from zero
to one. The work it can receive in an interval, however, never
exceeds the length of that interval. This gives a uniform bound on
changes in residual work for every choice of \(\Delta\).

Write \((\sigma^\Delta,u^\Delta)\) for residual work and rates in the
approximation, with the extensions in Section~\ref{subsec:ec-comparison}.
Each \(\sigma_i^\Delta\) is nonincreasing and satisfies
\[
 0\le\sigma_i^\Delta(t)\le B_i,\qquad
 |\sigma_i^\Delta(t)-\sigma_i^\Delta(s)|\le|t-s|.
\]
These uniform bounds and the finiteness of \(\mathcal J\) allow us
to apply the Arzel\`a--Ascoli theorem to any sequence
\(\Delta_m\downarrow0\). Along a common subsequence the residual work
of every EV converges uniformly on \([0,H_0]\) to a nonnegative,
nonincreasing, 1-Lipschitz function \(\sigma_i\). Keep the index
\(m\) for this subsequence. Each limit is absolutely continuous, so
\(u_i=-\dot\sigma_i\) exists almost everywhere and lies in \([0,1]\).

For rates we need convergence of the work delivered on each interval
and, in Step~3, of integrals weighted by the indices. Both follow
from uniform convergence of residual work. For \(0\le s\le t\le H_0\),
\begin{equation}
 \int_s^t u_i^{\Delta_m}(v)\,dv
 =\sigma_i^{\Delta_m}(s)-\sigma_i^{\Delta_m}(t)
 \longrightarrow \sigma_i(s)-\sigma_i(t)=\int_s^t u_i(v)\,dv.
 \label{eq:ualr-grid-integral-limit}
\end{equation}
By linearity the integrals converge against every interval step
function \(h\). For \(g\in L^1(0,H_0)\),
\[
 \left|\int_0^{H_0} g(u_i^{\Delta_m}-u_i)\,dt\right|
 \le\|g-h\|_1+
       \left|\int_0^{H_0} h(u_i^{\Delta_m}-u_i)\,dt\right|
\]
since \(|u_i^{\Delta_m}-u_i|\le1\). First let \(m\to\infty\) and then
approximate \(g\) by such \(h\) in \(L^1\). This proves weak-star
convergence in \(L^\infty(0,H_0)\) along the subsequence. For every
nonnegative \(g\in L^1\), we therefore have
\[
 \int_0^{H_0}g(t)\sum_{i\in\mathcal J}u_i(t)\,dt
 =\lim_m\int_0^{H_0}g(t)\sum_{i\in\mathcal J}u_i^{\Delta_m}(t)\,dt
 \le c\int_0^{H_0}g(t)\,dt .
\]
Taking \(g\) to be the indicator of the set where the sum exceeds \(c\)
gives the station constraint almost everywhere. The uniform limits
retain the initial values and remain constant before arrival and after
departure. A nonnegative nonincreasing limit remains zero once it
reaches zero. Its rate thus vanishes almost everywhere after completion.

\emph{Step 3. The priority property in the limit.}
The rates maximize the linear objective at the most recent update.
By the next update, another allocation may have become preferable.
We bound the possible improvement by the change in the objective
coefficients. Since each index contains \(1/\tau_i(t)\), we first
work on intervals bounded away from physical departures.

Partition \([0,H_0]\) at arrivals and physical departures. The parked
set \(\mathcal B\) is constant on each open interval. Fix a compact
subinterval \(\mathcal T\) of one such interval with nonempty parked
set. There is an \(\epsilon>0\) such that \(\tau_i(t)\ge\epsilon\)
for every parked EV throughout \(\mathcal T\). Let \(t_\Delta(t)\)
be the most recent update at or before \(t\). For sufficiently small
\(\Delta\), \(t_\Delta(t)\) lies in the same open interval for all
\(t\in\mathcal T\), since \(0\le t-t_\Delta(t)\le\Delta\).
For \(t_\Delta(t)\le v\le t\) we have \(\tau_i(v)\ge\tau_i(t)\).
Differentiating the extended index gives, almost everywhere,
\begin{align*}
 |\dot I_i^\Delta(v)|
 &=\frac{W_i}{B_i}\left|
       \frac{\sigma_i^\Delta(v)}{\tau_i(v)^2}
       -\frac{u_i^\Delta(v)}{\tau_i(v)}\right|\\
 &\le\frac{w_{\max}}{b_{\min}}
       \left(\frac{b_{\max}}{\epsilon^2}+\frac1\epsilon\right)
 =:K_\epsilon .
\end{align*}
The index is absolutely continuous across a completion and stays zero
thereafter while the EV is parked. Integration thus gives
\(|I_i^\Delta(t)-I_i^\Delta(t_\Delta(t))|\le K_\epsilon\Delta\).

The same comparison vector \(r\in\mathcal K_{\mathcal B}(c)\) is
feasible at both times because the parked set is unchanged. The
rates at \(t\) are those chosen at \(t_\Delta(t)\). By
Lemma~\ref{lem:ualr-variational},
\begin{align}
 \sum_i I_i^\Delta(t)(u_i^\Delta(t)-r_i)
 &=\sum_i I_i^\Delta(t_\Delta(t))(u_i^\Delta(t)-r_i)\notag\\
 &\quad+\sum_i\bigl(I_i^\Delta(t)-I_i^\Delta(t_\Delta(t))\bigr)
                              (u_i^\Delta(t)-r_i)\notag\\
 &\ge-|\mathcal B|K_\epsilon\Delta .
 \label{eq:ualr-grid-optimality-error}
\end{align}
The first sum is nonnegative by optimality at the update, and
\(|u_i^\Delta(t)-r_i|\le1\) bounds the second.

The maximum possible improvement thus tends to zero uniformly on
\(\mathcal T\). To use weak-star convergence of the rates, multiply
\eqref{eq:ualr-grid-optimality-error} by any bounded
nonnegative measurable \(\psi\) on \(\mathcal T\) and integrate.
The indices converge uniformly there because residual work converges
uniformly and \(\tau_i\ge\epsilon\). For each coordinate, the difference
between the approximate and limiting integrals is
\[
 \int_{\mathcal T}\psi(I_i^{\Delta_m}-I_i)(u_i^{\Delta_m}-r_i)\,dt
 +\int_{\mathcal T}\psi I_i(u_i^{\Delta_m}-u_i)\,dt.
\]
The first term vanishes by uniform convergence and bounded rates.
The second vanishes by weak-star convergence, since
\(\psi I_i\mathbf1_{\mathcal T}\in L^1(0,H_0)\).
The integrated error bound tends to zero, giving
\(\int_{\mathcal T}\psi\sum_i I_i(u_i-r_i)\,dt\ge0\).
Choosing \(\psi\) as the indicator of the set where the sum is negative
shows that \eqref{eq:ualr-variational} holds almost everywhere for
this \(r\).

The exceptional times so far can depend on \(r\). To obtain a
single set of exceptional times, take a countable dense subset of
\(\mathcal K_{\mathcal B}(c)\).
Outside the union of the corresponding null sets the inequality holds
for every vector in this subset, hence for every feasible \(r\) by
continuity. A countable collection of compact subintervals covers each
partition interior. The finitely many partition endpoints have measure
zero, and empty parked sets require no allocation. Lemma~\ref{lem:ualr-variational}
therefore gives priority almost everywhere on \([0,H_0]\).

\emph{Step 4. The quadratic tie rule in the limit.}
Two EVs can have different indices in the approximations and equal
indices in the limit. Hence the groups sharing power at the updates
need not coincide with the group at the limiting cutoff. We identify
the limiting allocation directly. As in Example~\ref{ex:ualr-tie},
the key is that EVs whose indices move together must have the same
index derivative, even when they receive different charging rates.

On a compact subinterval of the common parking period of EVs \(i,j\),
both remaining parking times are bounded away from zero. The difference
\(I_i-I_j\) is absolutely continuous there. The zero-set argument in
the proof of Lemma~\ref{lem:ualr-capacity-comparison} gives
\[
 \dot I_i(t)=\dot I_j(t)
 \quad\text{for almost every }t\text{ in }\{t:I_i(t)=I_j(t)\}.
\]
Cover the interior of each common parking period by countably many
such subintervals. There are only finitely many pairs in \(\mathcal J\),
so a single null set suffices for all pairs and the index derivative
formula \eqref{eq:ualr-index-drift}. The argument applies to the
entire set of tie times, even if it contains no interval.

Fix a time outside this set when the priority rule holds and
\(|\mathcal A|>c\). Use the cutoff from Step~1. For all \(i\) tied at
this cutoff the index derivative has a common value \(s\), with
\[
 \dot I_i=\frac1{\tau_i}\left(\eta-\frac{W_i}{B_i}u_i\right)=s,
 \qquad \sum_{i\in G}u_i=R.
\]
The sum follows from Step~3. The partial derivative of the quadratic
objective at \(u\) is \(-\dot I_i=-s\) for each \(i\in G\).
Every feasible redistribution of the remaining capacity \(R\)
therefore has zero first-order effect. To see the full effect, take
any feasible \(r\) on \(G\) and expand around \(u\), using
\((W_i/B_i)(\sigma_i/\tau_i)=\eta\). This gives
\begin{align*}
 \Phi(r)-\Phi(u)
 &=\sum_{i\in G}\frac1{\tau_i}
      \left(\frac{W_i}{B_i}u_i-\eta\right)(r_i-u_i)
   +\sum_{i\in G}\frac{W_i}{2B_i\tau_i}(r_i-u_i)^2\\
 &=-s\left(\sum_{i\in G}r_i-\sum_{i\in G}u_i\right)
   +\sum_{i\in G}\frac{W_i}{2B_i\tau_i}(r_i-u_i)^2\\
 &=\sum_{i\in G}\frac{W_i}{2B_i\tau_i}(r_i-u_i)^2\ge0 .
\end{align*}
Both sums of rates equal \(R\), and every quadratic coefficient is
positive. Equality therefore requires \(r=u\). By the equivalence in Step~1,
\(u\) satisfies the tie rule \eqref{eq:ualr-clipped-tie} almost
everywhere, including ties with a rate at a charger limit.

\emph{Step 5. Uniqueness and convergence of the full sequence.}
Steps~1--4 construct a solution on \([0,H_0]\) along a subsequence.
To see why the choice of subsequence cannot affect the schedule,
compare any two solutions at the \emph{same} capacity. By
Section~\ref{subsec:ualr-comparison}, two solutions with the same
inputs and initial state satisfy \eqref{eq:ualr-capacity-comparison}.
Their capacities agree, so \(0\le D(t)\le D(0)=0\). It follows that
every EV's residual work agrees at each time. The derivatives, and
thus the rates, agree almost everywhere.

If uniform convergence of residual work failed, some sequence of
update intervals tending to zero would keep the maximum uniform
distance from this solution bounded away from zero. Step~2 gives a
convergent subsequence, and Steps~3--4 make its limit a solution.
Uniqueness rules out the positive distance. Hence, as \(\Delta\downarrow0\),
\begin{align}
 \max_{i\in\mathcal J}\sup_{0\le t\le H_0}
       |\sigma_i^\Delta(t)-\sigma_i(t)|&\longrightarrow0,
 \label{eq:ualr-grid-state-limit}\\
 u_i^\Delta&\rightharpoonup^*u_i
 \quad\text{in }L^\infty(0,H_0),\quad i\in\mathcal J .
 \label{eq:ualr-grid-rate-limit}
\end{align}
The empty maximum is zero. The second line follows by applying the
interval argument of Step~2 to the entire family in the first line.
Solutions on horizons \(H_0=1,2,\ldots\) agree on their overlaps by
uniqueness and hence define a solution for all \(t\ge0\).

\emph{Step 6. Admissibility under random inputs.}
We first obtain progressively measurable rates for the actual station.
We then verify a separate requirement for the performance analysis,
namely that inserting a tagged EV gives a measurable terminal outcome
as a function of the arrival records.

For each \(\Delta\), the update times in Step~1 are stopping times.
At an update the next scheduled time is a measurable function of
the current records and the grid, and the next observed arrival can
only advance that update. The allocation map is Borel measurable.
Using the new rates immediately at each update gives right-continuous
adapted rate processes and hence progressively measurable ones.

The convergence of rates in Step~5 is weak-star. To construct rates
from the observed state, we use the uniform convergence of cumulative
work delivered. For an EV arriving after zero, \(Y_i^\Delta\) stays
zero until arrival. This representation uses no information about
\(B_i\) before it is revealed.
For an initially parked EV, \(Y_i^\Delta(0)=B_i-\sigma_i(0)\) is known.
The processes \(Y_i^\Delta\) are continuous and adapted. By
\eqref{eq:ualr-grid-state-limit} they converge locally uniformly along
\(\Delta=1/m\), so their limits \(Y_i\) are continuous and adapted.
The revealed type process \(\mathbf1_{\{a_i\le t\}}Z_i\) and the
indicator of physical presence are right-continuous and adapted.
Together with \(Y_i\) they determine the active state by measurable
operations, using \(\sigma_i=B_i-Y_i\) after arrival.

Apply the Borel allocation map from Step~1 to that state at each
time, assigning zero rate to inactive EVs. This gives progressively
measurable rates. By Steps~3--4 they agree with \(-\dot\sigma_i\)
almost everywhere and so preserve the integral dynamics. They satisfy
the power limits, and their sum is one unit per active EV if
\(|\mathcal A(t)|\le c\) and \(c\) otherwise. Taking \(c=nC\)
proves admissibility and work conservation in system \(n\).

Finally, \eqref{eq:ualr-insertion-identity} requires terminal service
fractions to be measurable functions of the input configuration.
On \([0,H+t_{\max}]\), partition the configurations by the number of
records. For each count and fixed \(\Delta\), Step~1 bounds the number
of updates. Inserting a labeled EV, sorting the records, processing
simultaneous events, and selecting the next rates and update time
are Borel operations. Thus the work delivered by departure to a
tagged EV arriving in \((0,H]\) is measurable for each approximation.
Every such EV has departed by \(H+t_{\max}\). Taking the limit of the
delivered work at that fixed horizon along \(\Delta=1/m\) and dividing
by the positive requested work proves the required measurability.
\Halmos
\endproof

\section{Asymptotic Optimality of the Fairness Index Policy}
\label{sec:ec-proof-fip-optimality}

Under the assumptions of Theorem~\ref{thm:ualr-optimality}, we apply
the results of Section~\ref{sec:ec-comparison}. For part~\textup{(i)}
we construct a schedule that delivers the target work to every EV
and verify that FIP would implement it at the corresponding reference
capacity. For part~\textup{(ii)} we must also control very small
service fractions at the actual station. An active EV can wait at rate
zero under FIP. The key to the welfare bound is the priority it gains
if most of its request remains unmet near departure.

\subsection{Charging Rates and Residual Work in the Reference System}
\label{subsec:ualr-reference}

Fix the cutoff at \(\eta^\star\) and consider a single EV of type
\(z=(b,\vartheta,w)\). Let \(r_z=w/(\eta^\star b)\), so its PF
target is \(\min\{1,r_z\}\). At elapsed time \(s\) write
\(\tau=\vartheta-s\). In Figure~\ref{fig:fip-fixed-cutoff} the line
\(\sigma=\tau/r_z\) consists of states with index \(\eta^\star\).
Following this line requires rate \(1/r_z\). Thus the same ratio
that determines whether the PF target is one also determines whether
the EV can stay at the cutoff.

For \(0\le s<\vartheta\), define \(g(s)=r_z\sigma(s)-\tau\).
Its sign indicates which side of the line the EV is on, and its
derivative follows from the residual dynamics. In particular,
\[
 \frac{I(s)}{\eta^\star}-1=\frac{g(s)}{\tau},\qquad
 \dot g(s)=1-r_z u(s).
\]
If \(r_z<1\), then \(g(0)=r_z b-\vartheta<0\). The EV waits until
\(\tau=r_z b\) and then charges at full power. Even at that rate
\(\dot g=1-r_z>0\), so the EV spends the last \(r_z b\) units of
its stay above the cutoff.

If \(r_z\ge1\), the EV can follow the line once it reaches it.
By time \(s\) the EV could have received anywhere from zero to
\(\min\{b,s\}\) units of work. Thus the feasible range of residual
work is \([\max\{0,b-s\},b]\). When \(\tau/r_z\) lies outside this
range, the EV waits or charges at full power until the line becomes
attainable. This gives the following residual work for
\(0\le s\le\vartheta\),
\begin{equation}
 \sigma_z^{\mathrm{ref}}(s)=
 \begin{cases}
  b-(s-\vartheta+r_z b)^+,&r_z<1,\\[1mm]
  \displaystyle\min\left\{b,\max\left\{b-s,\frac{\vartheta-s}{r_z}\right\}\right\},
      &r_z\ge1 .
 \end{cases}
 \label{eq:ualr-reference-residual}
\end{equation}
Take \(u_z^{\mathrm{ref}}(s)\) to be the negative right derivative of
this function for \(0\le s<\vartheta\), and zero elsewhere.
Each formula is continuous and piecewise linear in \(s\). The right
derivative on the parking interval is measurable in \((z,s)\), since
it is the limit of right difference quotients with step
\(\min\{1/m,(\vartheta-s)/2\}\) as \(m\to\infty\).

\begin{lemma}[Charging rates and residual work in the reference system]
\label{lem:ualr-reference}
For every type, the residual work in \eqref{eq:ualr-reference-residual}
starts at \(b\), remains positive before physical departure, and has
rate of decrease in \([0,1]\). At departure,
\begin{equation}
 \sigma_z^{\mathrm{ref}}(\vartheta)=b(1-x^{\mathrm{PF}}(z)),\qquad
 \int_0^\vartheta u_z^{\mathrm{ref}}(s)\,ds=b x^{\mathrm{PF}}(z).
 \label{eq:ualr-reference-endpoints}
\end{equation}
With capacity \(L_{\mathrm{ref}}^n(t)\) from \eqref{eq:ualr-reference-load},
the reference rates satisfy the FIP priority and tie rules almost everywhere.
\end{lemma}

\proof{Proof.}
We first check the work and priority of one EV. We then show that
combining the individual schedules also gives the correct allocation
when several EVs share the cutoff. Suppress the type subscript and
reference superscript on \(\sigma,u,I\).

\emph{Partial service, \(r_z<1\).}
Since \(r_z b<b\le\vartheta\), the time
\(s_0=\vartheta-r_z b\) is positive. For \(0\le s<s_0\),
\(\sigma=b\), \(u=0\), and \(\tau>r_z b\), so \(I<\eta^\star\).
For \(s_0<s<\vartheta\), \eqref{eq:ualr-reference-residual} gives
\(\sigma=(1-r_z)b+\tau\) and \(u=1\). Since \(\tau<r_z b\),
\[
 r_z\sigma-\tau=(1-r_z)(r_z b-\tau)>0 .
\]
Thus \(I>\eta^\star\) while the EV charges. Its residual work at
departure is \((1-r_z)b\), so it receives \(r_z b=w/\eta^\star\).

\emph{Full service, \(r_z\ge1\).}
The second line of \eqref{eq:ualr-reference-residual} selects the
feasible residual work closest to \(\tau/r_z\). At \(s=0\) the only
feasible value is \(b\). At \(s=\vartheta\) both
\(b-\vartheta\le0\) and \(\tau=0\), giving residual work zero.
For \(s<\vartheta\) the expression is at least
\(\min\{b,\tau/r_z\}>0\).

On each open linear segment the formula determines the rate as follows.
\begin{itemize}
 \item If \(\tau/r_z>b\), then \(\sigma=b\), so \(u=0\) and
 \(r_z\sigma<\tau\). The EV waits below the cutoff.
 \item If \(\tau/r_z<b-s\), then \(\sigma=b-s\), so \(u=1\) and
 \(r_z\sigma>\tau\). The EV charges at full power above the cutoff.
 \item Otherwise \(\sigma=\tau/r_z\), so \(I=\eta^\star\) and the
 rate is \(1/r_z\in(0,1]\). This also covers \(r_z=1\).
\end{itemize}
If \(\vartheta=b\) and \(r_z>1\), then \(\tau/r_z<b-s\) throughout
the stay and the EV reaches the line only at departure.
Coincident linear pieces give the same derivative. In both service
cases \(\sigma\) is absolutely continuous, with slopes in \([-1,0]\).
Integrating \(-\dot\sigma\) gives \(b-\sigma(\vartheta)\), proving
\eqref{eq:ualr-reference-endpoints}.

\emph{Allocation across EVs.}
The remaining question is whether FIP at a single station would
select these rates when given their sum as capacity.
On a bounded horizon there are only finitely many arrivals, departures,
and breakpoints of the individual reference rates. Outside those times,
the preceding calculations give rate one above \(\eta^\star\) and zero
below it. The rates sum to \(L_{\mathrm{ref}}^n(t)\) by construction.
When this sum is zero every rate is zero. When it equals the number
of active EVs, every active EV receives one. In the remaining case
\(\eta^\star\) satisfies the priority constraints. If it lies strictly
between indices, the priority rule fixes all rates.

For an EV tied at \(\eta^\star\) on a linear segment we have
\(r_{Z_i^n}\ge1\) and
\[
 u_i^{n,\mathrm{ref}}(t)=\frac{1}{r_{Z_i^n}}
 =\frac{\eta^\star B_i^n}{W_i^n}
 =\frac{\sigma_i^{n,\mathrm{ref}}(t)}{\tau_i^n(t)} .
\]
These rates sum to the capacity left after the EVs above the cutoff
receive one. Taking \(s_t^n=0\) in \eqref{eq:ualr-clipped-tie} recovers
these rates directly (equivalently, each squared term in
\eqref{eq:ualr-tie-selection} vanishes). This proves the tie rule as
well as priority.
\Halmos
\endproof

\subsection{Proof of Theorem~\ref{thm:ualr-optimality}\textup{(i)}}
\label{subsec:ualr-departure-proof}

\proof{Proof.}
\emph{Comparing work delivered by departure.}
Proposition~\ref{prop:fip-properties} gives the actual schedule at
capacity \(nC\). Lemma~\ref{lem:ualr-reference} constructs a second
schedule explicitly at capacity \(L_{\mathrm{ref}}^n(t)\) using the
same arrivals and types. Section~\ref{subsec:ualr-comparison} verifies
the conditions of Lemma~\ref{lem:ualr-capacity-comparison} for this
pair. Since the reference schedule delivers the target work,
\eqref{eq:ec-common-path} proves \eqref{eq:ualr-pathwise-cohort-bound}.
The cutoff \(\eta^\star\) enters only through the reference schedule.
The comparison allows the actual cutoff to vary with the state of
the station.

\emph{Convergence to PF targets.}
For the variance bound it suffices that each reference rate lies
in \([0,1]\). Its square integrates to at most the target work,
so \(M_{\pi^{\mathrm{FIP}}}\le C\) by
\eqref{eq:ec-reference-second-moment}. Lemma~\ref{lem:ec-reference-deviation}
now gives, for every \(n\ge1\) and \(H>0\),
\[
 \mathcal E_{n,H}(\pi^{\mathrm{FIP}})
 \le \frac{Ct_{\max}}{\lambda b_{\min}H}
 +\frac{1+t_{\max}/H}{\lambda b_{\min}}\sqrt{\frac Cn}.
\]
For fixed \(n\) the limit superior in \(H\) is at most
\(\sqrt{C/n}/(\lambda b_{\min})\), which tends to zero as \(n\to\infty\).
This proves part~\textup{(i)}. The condition \(nC\ge1\) will enter
only in the argument for log utility.
\Halmos
\endproof

\subsection{A Lower-Tail Bound for the Terminal Service Fraction}
\label{subsec:ualr-log-welfare}

We add an EV \(i\) of type \(z=(b,\vartheta,w)\) at time \(a>0\)
and call it the tagged EV.
Write \(d=a+\vartheta\) for its physical departure time and
\(X=X^{n,\mathrm{FIP};a,z}\) for its terminal service fraction. The
station starts empty and all EVs follow FIP. Suppress \(n,\mathrm{FIP}\)
on the individual rates and states.

Suppose \(X<x\) for \(0<x\le b_{\min}/(2b_{\max})\). The tagged EV
received less than \(bx\) units of work over its entire stay, so it could
not have charged at full power throughout the last \(2b_{\max}x\)
units of time. Yet during that interval it still has most of its
request outstanding and little time left. Only EVs that are also
close to physical departure can match its index.

We show that when \(nC\ge1\), the event \(X<x\) requires at least
\(nC/2\) background EVs to depart within a window of length
proportional to \(x\) around \(d\). The number of physical departures
in that window depends only on arrival times and parking durations.
Its Poisson distribution lets us bound \(\pr(X<x)\) without computing
the joint distribution of charging rates. For the bound, define
\begin{equation}
 R_W=\frac{w_{\max}}{w_{\min}},\qquad
 K_{\mathrm{tail}}=\frac{4e\lambda b_{\max}(1+2R_W)}{C},\qquad
 x_{\mathrm{tail}}=\min\left\{\frac{b_{\min}}{2b_{\max}},
                                \frac1{K_{\mathrm{tail}}}\right\}.
 \label{eq:ec-fip-tail-constants}
\end{equation}
The first restriction in \(x_{\mathrm{tail}}\) ensures that the
last \(2b_{\max}x\) units of time lie within every possible stay.
The second makes the Poisson probability bound below at most one.

\begin{lemma}[A lower-tail bound for the terminal service fraction]
\label{lem:ualr-lower-tail}
For every \(n\) with \(nC\ge1\), every \(a>0\), \(z\in\mathcal Z\), and
\(0<x\le x_{\mathrm{tail}}\),
\begin{equation}
 \pr(X<x)\le(K_{\mathrm{tail}}x)^{nC/2}.
 \label{eq:ualr-lower-tail}
\end{equation}
\end{lemma}

\proof{Proof.}
\emph{Which EVs can compete near departure?}
Let \(h_x=2b_{\max}x\). Because \(x\le b_{\min}/(2b_{\max})\),
we have \(h_x\le b_{\min}\le b\le\vartheta\), so
\([d-h_x,d)\) lies within the tagged EV's stay. Full power over
this interval alone would deliver a fraction \(h_x/b\ge2x\).
On \(\{X<x\}\), for every \(t\) in this interval,
\[
 \frac{\sigma_i(t)}b\ge\frac{\sigma_i(d)}b=1-X>1-x\ge\frac12,
 \qquad I_i(t)=\frac{w\sigma_i(t)}{b(d-t)}
                  >\frac{w_{\min}}{2h_x}.
\]
The first inequality uses nonincreasing residual work. In particular,
the tagged EV remains active throughout the interval. For a background
EV \(j\) to have at least as high an index at such a time, it must satisfy
\[
 \frac{w_{\max}}{\tau_j(t)}
 \ge\frac{W_j}{B_j}\frac{\sigma_j(t)}{\tau_j(t)}
 =I_j(t)\ge I_i(t)>\frac{w_{\min}}{2h_x}.
\]
Here \(\sigma_j(t)\le B_j\). Rearranging yields
\(\tau_j(t)<2R_W h_x\). Since \(d-h_x\le t<d\), the physical departure
\(d_j=t+\tau_j(t)\) must belong to
\[
 \mathcal D_x=[d-h_x,d+2R_W h_x].
\]

\emph{How many departures are necessary?}
Let \(N_{a,z}(x)\) count all background EVs with physical departures in
\(\mathcal D_x\), even if they never compete with the tagged EV.
Suppose \(N_{a,z}(x)<nC/2\). The station then has enough capacity
to charge the tagged EV and all these potential competitors at full
power. That is, \(1+N_{a,z}(x)\le nC\), even for nonintegral \(nC\).
Indeed, for a zero count this is the assumption \(nC\ge1\).
For a positive integer count, \(1+N_{a,z}(x)\le2N_{a,z}(x)<nC\).

On \(\{X<x\}\), fix a time in \([d-h_x,d)\) at which the FIP rules
hold. If \(u_i<1\), work conservation requires full use of the station
capacity, since otherwise all active EVs would receive one. Priority
also requires every EV with index strictly below \(I_i\) to receive
zero. At most \(N_{a,z}(x)\) background EVs can therefore receive
positive power. The individual rate limit would give
\[
 nC=u_i+\sum_{j\ne i}u_j
 \le u_i+N_{a,z}(x)<1+N_{a,z}(x)\le nC ,
\]
a contradiction. Thus \(u_i=1\) almost everywhere on the last
\(h_x\) units of the stay, which implies \(X\ge h_x/b\ge2x\).
This contradicts \(X<x\) and proves the inclusion
\begin{equation}
 \{X<x\}\subseteq\{N_{a,z}(x)\ge nC/2\}.
 \label{eq:ualr-tail-congestion-event}
\end{equation}

\emph{Probability of these departures.}
Adding the tagged EV leaves the background arrival times and types
unchanged. For a background type \(z'=(b',\vartheta',w')\), an arrival
at \(a'>0\) has \(a'+\vartheta'\in\mathcal D_x\) precisely when
\(a'\in(\mathcal D_x-\vartheta')\cap(0,\infty)\). The count of these
points of the marked Poisson process is Poisson with mean
\begin{align*}
 \theta_{a,z}(x)
 &=n\lambda\int_{\mathcal Z}
      \lvert(\mathcal D_x-\vartheta')\cap(0,\infty)\rvert\,F(dz')\\
 &\le n\lambda(1+2R_W)h_x
 =2n\lambda b_{\max}(1+2R_W)x .
\end{align*}
The absolute value here denotes interval length. Intersecting with
positive arrival times can only reduce it. To see the Poisson law
directly, take \(t_+=d+2R_W h_x\). All counted EVs arrive by \(t_+\).
Conditional on the number of background arrivals in \((0,t_+]\),
each point independently satisfies the departure condition with
probability \(p_x=\theta_{a,z}(x)/(n\lambda t_+)\) by
Section~\ref{sec:ec-proof-arrival-sum-identity}. For \(0\le v\le1\),
averaging the resulting binomial generating function gives
\[
 \E[v^{N_{a,z}(x)}]
 =\sum_{m=0}^\infty e^{-n\lambda t_+}
    \frac{(n\lambda t_+)^m}{m!}(1-p_x+p_x v)^m
 =\exp\{\theta_{a,z}(x)(v-1)\}.
\]
This is the generating function of a Poisson count with the claimed
mean. Counting all such departures only enlarges the set of possible
competitors. The tagged EV's service is still determined by the
arrivals up to \(d\).

\emph{Comparing the count with its mean.}
The required count grows in proportion to \(n\), while the mean
is at most a constant times \(nx\). Set \(k=nC/2\) and
\(\theta=\theta_{a,z}(x)\). If \(\theta=0\), the
probability in \eqref{eq:ualr-tail-congestion-event} is zero. Otherwise
\[
 \frac{\theta}{k}\le\frac{4\lambda b_{\max}(1+2R_W)x}{C}
 =\frac{K_{\mathrm{tail}}x}{e}\le\frac1e .
\]
For \(s=\log(k/\theta)>0\), the Poisson exponential moment gives
\(\E[\exp(sN_{a,z}(x))]=\exp(\theta(e^s-1))\).
Markov's inequality, valid also for nonintegral \(k\), yields
\begin{align*}
 \pr(N_{a,z}(x)\ge k)
 &\le\exp\{-sk+\theta(e^s-1)\}\\
 &=\exp\{-k\log(k/\theta)+k-\theta\}\\
 &\le(e\theta/k)^k\le(K_{\mathrm{tail}}x)^k .
\end{align*}
Combining this bound with \eqref{eq:ualr-tail-congestion-event}
proves \eqref{eq:ualr-lower-tail}.
\Halmos
\endproof

\subsection{Integrability and Bounds for Log Utility}
\label{subsec:ec-fip-integrability}

We need a threshold that serves two purposes. Above it, the slope
of the logarithm must be bounded on the range containing all PF
targets. Below it, Lemma~\ref{lem:ualr-lower-tail} must give a
bound that decays with station capacity. The choice of \(x_0\) in
\eqref{eq:ualr-log-cutoff} has both properties. Indeed,
\(2x_0\le\min\{1,w_{\min}/(\eta^\star b_{\max})\}\), so
\eqref{eq:ec-pf-floor} gives \(x^{\mathrm{PF}}(z)\ge2x_0\) for every
type. Also, \(x_0\le b_{\min}/(2b_{\max})\) and
\(K_{\mathrm{tail}}x_0\le1/2\), so \(x_0\le x_{\mathrm{tail}}\).

\begin{lemma}[Integrability and bounds for log utility]
\label{lem:ualr-log-integrability}
For \(nC\ge1\), the tagged EV receives positive service almost surely.
Uniformly in its arrival time and type,
\begin{align}
 \E[(-\log X)\mathbf1_{\{X<x_0\}}]&\le R_n^{\log},
 \label{eq:ualr-insertion-log-tail}\\
 \E[-\log X]&\le-\log x_0+R_n^{\log}.
 \label{eq:ualr-insertion-log-integrability}
\end{align}
For every \(H>0\), the expected contribution per arrival satisfies
\begin{equation}
 \frac1{n\lambda H}\E\sum_{i\in\mathcal I_H^n}
 (-\log X_i^{n,\mathrm{FIP}})\mathbf1_{\{X_i^{n,\mathrm{FIP}}<x_0\}}
 \le R_n^{\log}.
 \label{eq:ualr-cohort-log-tail}
\end{equation}
\end{lemma}

\proof{Proof.}
\emph{From a small service fraction to a large log loss.}
As \(x\downarrow0\), the events \(\{X<x\}\) decrease to \(\{X=0\}\).
The bound \eqref{eq:ualr-lower-tail} tends to zero, giving
\(\pr(X=0)=0\). Let \(L=-\log X\), \(\ell_0=-\log x_0\), and \(k=nC/2\).
For \(\ell\ge\ell_0\), we have \(e^{-\ell}\le x_0\le x_{\mathrm{tail}}\).
Lemma~\ref{lem:ualr-lower-tail} therefore gives
\[
 \pr(L>\ell)=\pr(X<e^{-\ell})\le K_{\mathrm{tail}}^k e^{-k\ell}.
\]
\emph{Expected contribution below the threshold.}
Integrating this bound from \(\ell_0\) gives the expected excess of
\(L\) over \(\ell_0\). Each EV with \(X<x_0\) also contributes the
amount \(\ell_0\) itself. Accordingly, write
\(L\mathbf1_{\{L>\ell_0\}}=\ell_0\mathbf1_{\{L>\ell_0\}}+(L-\ell_0)^+\).
The last term equals \(\int_{\ell_0}^\infty\mathbf1_{\{L>\ell\}}\,d\ell\).
By Tonelli's theorem,
\begin{align*}
 \E[L\mathbf1_{\{L>\ell_0\}}]
 &=\ell_0\pr(L>\ell_0)+\int_{\ell_0}^\infty\pr(L>\ell)\,d\ell\\
 &\le\ell_0(K_{\mathrm{tail}}x_0)^k+
        K_{\mathrm{tail}}^k\frac{e^{-k\ell_0}}{k}\\
 &=\left(\ell_0+\frac1k\right)(K_{\mathrm{tail}}x_0)^k
 \le\left(-\log x_0+\frac2{nC}\right)2^{-nC/2}=R_n^{\log}.
\end{align*}
This proves \eqref{eq:ualr-insertion-log-tail}. On the complementary
event \(L\le\ell_0\), so adding at most \(\ell_0\) gives
\eqref{eq:ualr-insertion-log-integrability}.

\emph{Averaging over arrivals.}
Step~6 of the proof of Proposition~\ref{prop:fip-properties}
establishes the measurability needed for the Mecke equation
\eqref{eq:ualr-insertion-identity}. Apply it to
\(g(z,x)=(-\log x)\mathbf1_{\{x<x_0\}}\). The bound just proved is
uniform in the tagged point, giving \eqref{eq:ualr-cohort-log-tail}.
\Halmos
\endproof

\begin{samepage}
\proof{Proof of Theorem~\ref{thm:ualr-optimality}\textup{(ii)}.}
Fix \(n\) with \(nC\ge1\). To apply Lemma~\ref{lem:ec-welfare},
we need only the increase in log utility from raising service
fractions below \(x_0\) to \(x_0\). Since \(x_0\le1\), for \(0<X\le1\)
\[
 \left(\log\frac{x_0}{X}\right)^+
 =(\log x_0-\log X)\mathbf1_{\{X<x_0\}}
 \le(-\log X)\mathbf1_{\{X<x_0\}} .
\]
Thus Lemma~\ref{lem:ualr-log-integrability} verifies
\eqref{eq:ec-tagged-log} with \(\delta_\pi=x_0\) and \(R_n^\pi=R_n^{\log}\).
FIP is admissible by Proposition~\ref{prop:fip-properties}. With these
substitutions in \eqref{eq:ec-window-welfare}, the coefficient of the
capacity terms is \(w_{\max}/(b_{\min}x_0)\) and the remaining term is
\(\lambda w_{\max}R_n^{\log}\). Using \(\sqrt{M_\pi/n}\le\sqrt{C/n}\)
from part~\textup{(i)} gives the stated absolute difference bound for
every \(H>0\). The same substitutions in \eqref{eq:ec-common-gap}
give \eqref{eq:ualr-welfare-gap}. Since \(nC\ge1\),
\(R_n^{\log}\le(-\log x_0+2)2^{-nC/2}\), and the term
\(1/(H\sqrt n)\) is at most \(1/H\). The finite-window bound is
therefore \(O(n^{-1/2}+H^{-1})\), and the long-run welfare gap is
\(O(n^{-1/2})\). By \eqref{eq:policy-optimality-gap}, the gain in
long-run welfare from switching policies vanishes.
\Halmos
\endproof
\end{samepage}

\end{document}